\documentclass[a4paper,11pt,reqno]{amsart}
\usepackage[margin=2.5cm]{geometry}

\usepackage{amsmath,amssymb,amsthm}
\usepackage{mathrsfs}
\usepackage{indentfirst,color}
\usepackage[colorlinks,citecolor=red,linkcolor=blue,urlcolor=cyan]{hyperref}
\usepackage{graphicx}
\usepackage{tikz,tikz-cd}
\usepackage{bm}

\theoremstyle{plain}
\newtheorem{theorem}{Theorem}[section]

\newtheorem{proposition}[theorem]{Proposition}
\newtheorem{lemma}[theorem]{Lemma}

\newtheorem{corollary}[theorem]{Corollary}

\theoremstyle{definition}
\newtheorem{definition}[theorem]{Definition}
\newtheorem{remark}[theorem]{Remark}
\newtheorem*{definition*}{Definition}
\newtheorem*{remark*}{Remark}

\makeatletter
\newsavebox{\@brx}
\newcommand{\llangle}[1][]{\savebox{\@brx}{\(\m@th{#1\langle}\)}
    \mathopen{\copy\@brx\kern-0.5\wd\@brx\usebox{\@brx}}}
\newcommand{\rrangle}[1][]{\savebox{\@brx}{\(\m@th{#1\rangle}\)}
    \mathclose{\copy\@brx\kern-0.5\wd\@brx\usebox{\@brx}}}
\makeatother

\newcommand{\Id}{{\operatorname{Id}}}
\newcommand{\Vol}{{\operatorname{Vol}}}
\newcommand{\supp}{\operatorname{supp}}

\newcommand{\loc}{\textup{loc}}

\newcommand{\Hom}{\textup{Hom}}

\newcommand{\rk}{\textup{rk}}
\newcommand{\reg}{\textup{reg}}
\newcommand{\GL}{\textup{GL}}
\newcommand{\Tr}{\textup{Tr}}
\newcommand{\rel}{\textup{rel}}
\newcommand{\ver}{\textup{ver}}
\newcommand{\linearspace}{\textup{Span}}

\newcommand{\inner}[1]{\langle#1\rangle}
\renewcommand{\bar}[1]{\overline{#1}}
\newcommand{\ddbar}{i\partial\bar{\partial}}

\renewcommand{\leq}{\leqslant}
\renewcommand{\geq}{\geqslant}

\numberwithin{equation}{section}

\begin{document}

\title[Optimal $L^2$ extension and higher direct images]{Optimal $L^2$ extension of cohomology classes and positivity of higher direct images}

\author[Shin-ichi Matsumura]{Shin-ichi Matsumura}
\address{Shin-ichi Matsumura: Mathematical Institute \& Division for the Establishment of Frontier Science of Organization for Advanced Studies, Tohoku University, 6-3, Aramaki Aza-Aoba, Aoba-ku, Sendai 980-8578, Japan}
\email{mshinichi-math@tohoku.ac.jp}
\email{mshinichi0@gmail.com}

\author[Chenghao Qing]{Chenghao Qing}
\address{Chenghao Qing: Yau Mathematical Sciences Center, Tsinghua University, Beijing 100084, China.}
\email{qingchenghao@amss.ac.cn}

\author[Xiangyu Zhou]{Xiangyu Zhou}
\address{Xiangyu Zhou: Institute of Mathematics, Academy of Mathematics and Systems Science, Chinese Academy of Sciences, Beijing 100190, China.}
\email{xyzhou@math.ac.cn}

\author[Langfeng Zhu]{Langfeng Zhu}
\address{Langfeng Zhu: School of Mathematics and Statistics, Wuhan University, Wuhan 430072, China}
\email{zhulangfeng@amss.ac.cn}

\date{}

\thanks{The first author was partially supported by the JST FOREST Program, Grant Number JPMJFR2368.
The second author was supported by the China Postdoctoral Science Foundation (No. 2025M773087).
The third author was supported by National Key R\&D Program of China (No. 2021YFA1003100) and by the National Natural Science Foundation of China (No. 12288201). 
The fourth author was supported by the National Natural Science Foundation of China (No. 12371080).}

\begin{abstract}
    In this paper, we obtain an optimal $L^2$ extension theorem for cohomology classes on holomorphically convex K\"ahler manifolds, 
    which gives an answer to Demailly's question on the quantitative extension of cohomology classes.
    The theorem allows singular Hermitian metrics and variable factors in the $L^2$ estimates, and applies to extensions from possibly nonreduced analytic subspaces.
    As an application, we show that each higher direct image of the relative canonical line bundle twisted with a pseudoeffective line bundle with its multiplier ideal sheaf for proper K\"ahler fibrations admits a canonical singular Hermitian metric, which is singular Griffiths semi-positive and satisfies the geometric property of the optimal $L^2$ extension.
    The metric coincides almost everywhere with the singular Hodge metric constructed by using the harmonic theory for pseudo-effective line bundles.
    Moreover, this metric is also singular Nakano semi-positive in the sense of optimal $L^2$ estimates.
    These results solve affirmatively a question posed by Takayama and extend the results of Hacon-Popa-Schnell and Inayama-Matsumura-Watanabe.
\end{abstract}



\maketitle

\section{Introduction}

In this paper, we establish a connection between optimal $L^2$ extension of cohomology classes in several complex variables and  positivity of higher direct images in algebraic geometry and complex geometry, by solving a question about optimal $L^2$ extension of cohomology classes posed by Demailly and finding some applications to positivity of higher direct images including a solution of Takayama's question. 
	
\subsection{Optimal $L^2$ extension of cohomology classes}
Let $X$ be a complex manifold and $Y\subset X$ a closed analytic subset. 
A basic problem in complex analysis is to extend holomorphic functions on $Y$ to $X$. 
It is known from Cartan's celebrated Theorem B that the extension problem is always solvable if $X$ is Stein.
This provides a qualitative result.
Ohsawa and Takegoshi established a quantitative extension theorem with an $L^2$ estimate in \cite{OT87}, which has become a fundamental tool in several complex variables and complex geometry.\\

The optimal estimates problem in $L^2$ extension theory was widely discussed in recent years (\cite{GZZ11},\cite{ZGZ12},\cite{Blo13},\cite{GZ12}, see also the survey paper \cite{Zho15}, the book \cite{Ohs18} and the references therein). 
A general optimal $L^2$ extension theory has begun to take shape in \cite{GZZ11,ZGZ12,GZ12,GZ15-b,ZZ18,ZZ20-a,ZZ22}, etc.

On almost Stein manifolds, a general optimal $L^2$ extension theorem is established in \cite{GZ15-b}, which allows admissible variable gain factors and yields sharp forms of a range of classical $L^2$ extension theorems.

In \cite{ZZ18,ZZ20-a,ZZ22}, a general optimal $L^2$ extension theorem with singular metrics on weakly pseudoconvex K\"ahler manifolds is proved. The essential difficulty in dealing with singular metrics in the K\"ahler case is the control of the uniform upper bound for solving $\bar\partial$-equations after the regularization process of the singular weights. 
This was overcome by an integral limit property established in \cite{ZZ18}, which was further developed in \cite{ZZ20-b} and called general Siu's lemma there, together with the use of the strong openness theorem \cite{GZ15-a}.\\

Now we turn to the study of extension of cohomology classes. 
Koziarz \cite{Koz11} obtained an $L^2$ extension theorem with smooth metrics for cohomology classes from smooth compact hypersurfaces in weakly pseudoconvex K\"ahler manifolds.
In the setting of singular metrics and possibly non reduced analytic subspaces, Cao-Demailly-Matsumura \cite{CDM17} established a qualitative extension theorem for cohomology classes under a neat analytic singularities assumption in the definition of the subvariety. 
This assumption was subsequently removed by Zhou-Zhu \cite{ZZ22}, where a qualitative extension theorem for cohomology classes and an optimal $L^2$ extension theorem for holomorphic sections are obtained.

Based on \cite{ZZ22}, our first main result (Theorem~\ref{MainThm1: Optimal extension}) provides a quantitative extension theorem with optimal $L^2$ estimates with singular metrics for cohomology classes on holomorphically convex K\"ahler manifolds.\\

Let us first recall some notions.
Let $X$ be a complex manifold. 
For a quasi-plurisubharmonic (quasi-psh for short) function $\varphi$ on $X$, the multiplier ideal sheaf $\mathcal{I}(e^{-\varphi})$ is defined by
$$\mathcal{I}(e^{-\varphi})_x=\{f\in \mathcal{O}_{X,x}~|~\,\exists\, U\ni x\text{ such that }\int_U|f|^2e^{-\varphi}d\lambda<+\infty\},$$
where $U$ is an open coordinate neighborhood of $x$, and $d\lambda$ is the Lebesgue measure with respect to the coordinates on $U$. 
This sheaf is coherent by \cite{Nad90}.

Let $L$ be a holomorphic line bundle over $X$. 
A singular Hermitian metric $h$ on $L$ is a Hermitian metric which can be expressed locally as $e^{-\varphi_U}$ on $U$ such that $\varphi_U$ is a measurable function which is finite almost everywhere, where $U\subset X$ is a small coordinate chart such that $L$ has a holomorphic trivialization on it.
When $\varphi_U\in L^1_\loc(U)$, it has a well-defined curvature current $i\Theta_{L,h}:=i\partial\bar\partial\varphi_U$ on $X$.

Let $h$ be a singular Hermitian metric on $L$ with locally quasi-psh weights. 
Let $\psi\in L^1_\loc(X)$ be locally bounded above, and assume that $he^{-\psi}$ has locally quasi-psh weights.
Denote by
$$p_X:H^q(X,K_X\otimes L\otimes\mathcal{I}(h))\rightarrow H^q(X,K_X\otimes L\otimes\mathcal{I}(h)/\mathcal{I}(he^{-\psi}))$$ 
the natural homomorphism induced by the quotient map $p:\mathcal{I}(h)\rightarrow\mathcal{I}(h)/\mathcal{I}(he^{-\psi})$.

Let $\mathscr{E}^{p,q}$ be the sheaf of germs of smooth $(p,q)$-forms on $X$.
For $f\in H^q(X,K_X\otimes L\otimes\mathcal{I}(h)/\mathcal{I}(he^{-\psi}))$, 
we say that $\widehat{f}$ is a smooth representation of $f$ if
\begin{align*}
    \widehat{f}\in\Gamma(X,\mathscr{E}^{n,q}\otimes L\otimes\mathcal{I}(h)), \quad
    \bar\partial\widehat{f}\in\Gamma(X,\mathscr{E}^{n,q+1}\otimes L\otimes\mathcal{I}(he^{-\psi})),
    \quad [p(\widehat{f})]=f.
\end{align*}
Define 
\begin{align*}
    M^q_\psi(\widehat{f})&:=\sup_{K\Subset X}\varlimsup_{t\rightarrow-\infty}\int_{K\cap\{t<\psi<t+1\}}|\widehat{f}|^2_{h,\omega}e^{-\psi}dV_\omega,    \\
    \mathcal{R}^q_\psi(f)&:=\inf\{M^q_\psi(\widehat{f})~|~\widehat{f} \text{ is a smooth representation of } f\}.
\end{align*}

We now recall the notation of variable factors in $L^2$ estimates.
\begin{definition*}[\cite{GZ15-b,ZZ22}]
    Let $\alpha_0\in(-\infty,+\infty]$ and $\alpha\in(0,+\infty]$. If $\alpha=+\infty$, $\frac{1}{\alpha}$ is defined to be $0$.
    When $\alpha_0\neq+\infty$, let $\mathfrak{R}_{\alpha_0,\alpha}$ be the class of functions defined by
    \begin{align*}
        \bigg\{&R\in
        C^{\infty}(-\infty,\alpha_0]~|~R>0,~R\text{ is decreasing near }-\infty,
        \\&\varlimsup\limits_{t\rightarrow-\infty} e^tR(t)<+\infty,
        \text{ }C_R:=\int_{-\infty}^{\alpha_0}\frac{1}{R(t)}dt<+\infty\text{ and}
        \\&\int_t^{\alpha_0}\bigg(\frac{1}{\alpha R(\alpha_0)}+\int_{t_2}^{\alpha_0}\frac{dt_1}{R(t_1)}\bigg)dt_2+\frac{1}{\alpha^2R(\alpha_0)}
        <R(t)\bigg(\frac{1}{\alpha R(\alpha_0)}+\int_t^{\alpha_0}\frac{dt_1}{R(t_1)}\bigg)^2
        \\&\text{for all }t\in(-\infty,\alpha_0)\bigg\}.
    \end{align*}
    When $\alpha_0=+\infty$, we replace $R\in C^\infty(-\infty,\alpha_0]$ with the assumptions
    $$R\in C^\infty(-\infty,+\infty),\quad R(+\infty):=\lim\limits_{t\rightarrow+\infty} R(t)=+\infty\quad\text{and} \quad
    \lim\limits_{t\rightarrow+\infty}\frac{R(t)}{R'(t)}\geq\frac{1}{\alpha}$$
    in the above definition of $\mathfrak{R}_{\alpha_0,\alpha}$.
\end{definition*}

Our first main result is the following extension theorem, 
which gives an answer to Demailly's question \cite[Question~1.8]{Dem18} by providing an optimal $L^2$ estimate for the extension of cohomology classes $f$ satisfying $\mathcal{R}^q_\psi(f)<+\infty$.

\begin{theorem}\label{MainThm1: Optimal extension}
    Let $\alpha_0\in(-\infty,+\infty]$, $\alpha\in(0,+\infty]$, and $R\in\mathfrak{R}_{\alpha_0,\alpha}$. 
    Let $(X,\omega)$ be a holomorphically convex K\"ahler manifold of dimension $n$ and $\psi$ an $L^1_{\mathrm{loc}}$ function on $X$ satisfying $\sup_\Omega\psi<\alpha_0$ for every relatively compact set $\Omega\Subset X$. 
    Let $(L,h)$ be a holomorphic line bundle over $X$ equipped with a singular Hermitian metric $h$ with locally quasi-psh weights. 
    Assume that the following two inequalities hold on $X$ in the sense of currents:
    \begin{enumerate}
        \item[$(1)$] $\sqrt{-1}\Theta_{L,h}+\sqrt{-1}\partial\bar\partial\psi\geq0$,
        \item[$(2)$] $\frac{1}{1+\alpha}\sqrt{-1}\Theta_{L,h}+\sqrt{-1}\partial\bar\partial\psi\geq0$.
    \end{enumerate}
    Then for every $f\in H^q\big(X,K_X\otimes L\otimes\mathcal{I}(h)/\mathcal{I}(he^{-\psi})\big)$ satisfying
    $\mathcal{R}^q_\psi(f)<+\infty,$
    there exists a $\bar\partial$-closed $L$-valued $(n,q)$-form $F\in L^{n,q}_{(2,\loc)}(X,L)_{h,\omega}$ such that $p_X([F])=f$ and
    \begin{equation}\label{formula:optimal extension general estimate}
        \int_X\frac{|F|^2_{h,\omega}}{e^{\psi}R(\psi)} dV_\omega
        \leq \bigg(\frac{1}{\alpha R(\alpha_0)}+C_R\bigg)\mathcal{R}^q_\psi(f).
    \end{equation}
    
\end{theorem}
\begin{remark*}
    Let $\widehat{f}$ be a smooth representation of $f$.
    If a positive measure $\mu_{\widehat{f}}$ satisfies
    $$\varlimsup_{t\rightarrow-\infty}\int_{\{t<\psi<t+1\}}g|\widehat{f}|^2_{h,\omega}e^{-\psi}dV_\omega
    \leq\int_Xgd\mu_{\widehat{f}}$$
    for any nonnegative function $g\in C_c(X)$, 
    then $M^q_\psi(\widehat{f})\leq\mu_{\widehat{f}}(X)$.
    Therefore, (\ref{formula:optimal extension general estimate}) gives the corresponding estimate with
    the measure used in \cite{Dem16,GZ15-b,Ohs01,ZZ22}.
\end{remark*}

\begin{remark*}
    In a forthcoming paper \cite{QZZ-form}, Qing, Zhou, and Zhu establish an optimal $L^2$ extension theorem for smooth $\bar\partial$-closed forms on weakly pseudoconvex K\"ahler manifolds, which proves Demailly's conjecture \cite[Conjecture~4.2]{Dem00}.
\end{remark*}

When $\psi$ is psh, by taking $\alpha_0=0$, $\alpha=+\infty$ and $R(s)=e^{-s}$ in Theorem \ref{MainThm1: Optimal extension}, we get the following corollary, which will be used to prove the positivity of higher direct images with multiplier ideal sheaves in Theorem \ref{MainThm2: Positivity of higher direct images}.

\begin{corollary}\label{Corollary: Optimal extension}
    Let $(X,\omega)$ be a holomorphically convex K\"ahler manifold of dimension $n$ and $\psi$ a psh function on $X$ satisfying $\sup_\Omega\psi<0$ for every relatively compact set $\Omega\Subset X$.
    Let $(L,h)$ be a pseudo-effective line bundle on $X$.
    Suppose that $f\in H^q\big(X,K_X\otimes L\otimes\mathcal{I}(h)/\mathcal{I}(he^{-\psi})\big)$ and there is a representation $\widehat{f}$ satisfying
    $M^q_\psi(\widehat{f})<+\infty$.
    Then there exists a $\bar\partial$-closed $L$-valued $(n,q)$-form $F\in L^{n,q}_{(2)}(X,L)_{h,\omega}$ such that $p_X([F])=f$ and 
    $\|F\|^2_{h,\omega}\leq M^q_\psi(\widehat{f}).$
\end{corollary}

\subsection{Positivity of higher direct images}

The positivity of direct image sheaves for both smooth and singular metrics in degree zero, including weak positivity, has been extensively studied (see, for example, \cite{Fuj78,Vie83,Ber09,BP08,PT18,HPS18} and the references therein).

The optimal $L^2$ extension has an interesting geometric property found in \cite{GZ15-b,GZ17,ZZ18}, which is called the minimal extension property in \cite{HPS18,Tak24}.

In \cite{GZ15-b,GZ17}, Guan-Zhou give a method to derive log-plurisubharmonicity of the Bergman kernels and the positivity of direct images from optimal $L^2$ extension theorems for holomorphic sections, which provide optimal $L^2$ extension approach to the study of the positivity of direct image sheaves (see \cite{GZ15-b,GZ17,HPS18,ZZ20-b}). 
These ideas are also applied to the study of algebraic fiber spaces \cite{HPS18}.

The converse viewpoint strengthens this connection.
Suitable extension conditions characterize plurisubharmonicity and Griffiths positivity \cite{DWZZ24}, while the optimal $L^2$ estimates of solving $\bar\partial$-equations characterize Nakano semi-positivity \cite{DNWZ23}.

In view of the positivity results for higher direct images without multiplier ideal sheaves (see also \cite{Gri70,MT08,GS17,Nau21,BPW22,CS24,Tak24}, etc.),
it is natural to consider singular metrics and multiplier ideal sheaves in the study of higher direct images.\\

In our second main result (Theorem \ref{MainThm2: Positivity of higher direct images}), we will apply the optimal $L^2$ extension theorem for cohomology classes (Corollary \ref{Corollary: Optimal extension}) to obtain the positivity of higher direct images with multiplier ideal sheaves.

\begin{theorem}\label{MainThm2: Positivity of higher direct images}
    Let $f:X\rightarrow Y$ be a surjective proper holomorphic map with connected fibers from a K\"ahler manifold $(X,\omega)$ of dimension $n$ to a connected complex manifold $Y$ of dimension $m$.
    Let $(L,h)$ be a pseudo-effective line bundle on $X$. 
    Let $\mathcal{E}^q:=R^qf_*(K_{X/Y}\otimes L\otimes\mathcal{I}(h))$ for every $0\leq q\leq n-m$. 
    Then $\mathcal{E}^q$ admits a canonical singular Hermitian metric $\widetilde{H}$ with the following properties.
    \begin{enumerate}
        \item[$(1)$] The metric $\widetilde{H}$ is singular Griffiths semi-positive (Definition \ref{def:Griffiths semi-positive}).
        \item[$(2)$] The metric $\widetilde{H}$ satisfies the minimal extension property (Definition \ref{def:MEP}).
        \item[$(3)$] The metric $\widetilde{H}$ is singular Nakano semi-positive (Definition \ref{def:Nakano positivity}).
    \end{enumerate}
\end{theorem}
\begin{remark*}
    When $f$ is a submersion and $h$ is a smooth metric on $L$, the canonical metric $\widetilde{H}$ is exactly the Hodge metric defined by Mourougane-Takayama in \cite{MT08}. 
    Hence Theorem~\ref{MainThm2: Positivity of higher direct images}(3) gives a new proof of the result in \cite{MT08} for line bundles and extends it to the singular metric case.
    Theorem~\ref{MainThm2: Positivity of higher direct images} also extends the results of Hacon-Popa-Schnell \cite{HPS18} and Inayama-Matsumura-Watanabe \cite{IMW24} for direct images to higher direct images.
\end{remark*}

\begin{remark*}
    The metric $\widetilde{H}$ agrees with a singular Hodge metric almost everywhere, whose construction relies on the harmonic theory for pseudo-effective line bundles in \cite{QZ26}. 
    
    The proof of the singular Griffiths semi-positivity and the minimal extension property of $\widetilde{H}$ is based on Corollary \ref{Corollary: Optimal extension} and the idea in \cite{HPS18}. 
    This gives an affirmative answer to Question~1.3(2) in \cite{Tak24}, which asks whether $\mathcal{E}^q$ admits a canonical singular Hermitian metric which is singular Griffiths semi-positive and satisfies the minimal extension property.
        
       The difficulty in the proof of the singular Nakano semi-positivity of $\widetilde{H}$ is to descend a solution of the $\bar\partial$-equation on the total space $X$ to an $\mathcal{E}^q$-valued solution of the corresponding $\bar\partial$-equation on the base $Y$, while preserving the optimal $L^2$ estimate.
    However, we cannot directly take the fiberwise cohomology classes of the solution on $X$, since its component of vertical degree $q$ need not be $\bar\partial$-closed along the fibers.
    Even after obtaining fiberwise closed forms, one must verify that their classes satisfy the corresponding $\bar\partial$-equation on $Y$ and that the optimal $L^2$ estimate is preserved.
        
    We overcome this difficulty in Lemma \ref{lemma sec 5:solution on Y} by combining the construction of dual forms representing holomorphic functionals on $\mathcal{E}^q$ (Lemma \ref{lemma sec 5:construct beta-lambda}) with the fiberwise minimality of the singular Hodge metric (Proposition \ref{prop:fiberwise harmonicity of Hodge metric}), which is proved by using the generalized Siu's lemma \cite{ZZ20-b} and the strong openness theorem \cite{GZ15-a}. 
\end{remark*}

\begin{remark*}
    For completeness, we also discuss here Question~1.3(1) in \cite{Tak24}.
    In the setting of \cite[Theorem~1.1]{Tak24}, $(L,h)$ is a vector bundle with smooth Nakano semi-positive metric. 
    Denote by $\widetilde{g}$ the singular metric of $\mathcal{E}^q:=R^qf_*(K_{X/Y}\otimes L)$ constructed there. 
    Let $\Delta\subset Y$ be an analytic subset such that $f$ is smooth over $Y\setminus \Delta$. 
    Then \cite[Theorem~1.1]{Tak24} proves that $\widetilde{g}$ is singular Griffiths semi-positive on $Y$, smooth Nakano semi-positive on $Y\setminus\Delta$, and $\widetilde{g}$ has the minimal extension property. 
    Question~1.3(1) in \cite{Tak24} asks whether $\widetilde{g}$ is singular Nakano semi-positive in some sense. 
    
    If one uses the definition of singular Nakano semi-positivity in the sense of optimal $L^2$ estimates (Definition \ref{def:Nakano positivity}), then, by applying Proposition \ref{prop sec 5:extension across YE-Y0}, it follows from \cite[Theorem~1.1]{Tak24} that $\widetilde{g}$ is actually singular Nakano semi-positive over $Y_{\mathcal{E}^q}$ (the maximum analytic Zariski open subset such that $\mathcal{E}^q$ is locally free on it), i.e., $\widetilde{g}$ is a singular Nakano semi-positive metric of $\mathcal{E}^q$.
\end{remark*}

The remaining parts of this paper are organized as follows. In Section \ref{Section:Preliminary}, we briefly recall some basic preparatory results, especially the harmonic theory developed in \cite{QZ26} and the basic properties of Hodge metrics.
In Section \ref{Section:Optimal extension}, combining arguments in \cite[Theorems~1.1 and 1.2]{ZZ22}, we prove Theorem \ref{MainThm1: Optimal extension}. In Section \ref{Section:Griffiths positivity and MEP},
we apply Theorem \ref{MainThm1: Optimal extension} and the method of \cite{HPS18} to prove Theorem \ref{MainThm2: Positivity of higher direct images} (1) and (2), i.e., the singular Griffiths semi-positivity and the minimal extension property.
In Section \ref{Section:Nakano positivity}, by descending solutions of $\bar\partial$-equations with optimal $L^2$ estimates on the total space $X$ to the base $Y$, we prove Theorem \ref{MainThm2: Positivity of higher direct images} (3), i.e., the singular Nakano semi-positivity.

\vspace{20pt}

\section{Preliminaries} \label{Section:Preliminary}

In this section, we recall and obtain some basic results used in the proofs of the main results in the present paper.

\subsection{$L^2$ spaces of differential forms and $L^2$ estimates}

Let $(X,\omega)$ be a Hermitian manifold of dimension $n$,
and let $(L,h)$ be a Hermitian holomorphic line bundle over $X$.
Let $D$ be the Chern connection of $(L,h)$.
It decomposes uniquely as $D=D_h'+\bar\partial$.

For $L$-valued $(p,q)$-forms $u$ and $v$, the global inner product
$\llangle u,v\rrangle_{h,\omega}$ is defined by
$$\llangle u,v\rrangle_{h,\omega}:=\int_X\langle u,v\rangle_{h,\omega} dV_\omega,$$
where $\inner{u,v}_{h,\omega}$ denotes the pointwise inner product induced by $h$ and $\omega$, and $dV_\omega=\omega^n/n!$ is the volume form associated with $\omega$.
The $L^2$ space of $L$-valued $(p,q)$-forms with respect to $h$ and $\omega$ is defined by
$$L^{p,q}_{(2)}(X,L)_{h,\omega}:= \{u\ |\ u\ \text{is an $L$-valued $(p,q)$-form with}\  \|u\|_{h,\omega}<+\infty\}.$$
Then $\bar{\partial}$ can be viewed as a densely defined closed operator on $L^{p,q}_{(2)}(X,L)_{h,\omega}$ with the domain
$$\operatorname{Dom}\bar\partial:=\{u\in L^{p,q}_{(2)}(X,L)_{h,\omega}|\ \bar\partial u\in L^{p,q+1}_{(2)}(X,L)_{h,\omega} \}.$$
We always have the orthogonal decomposition even if $\omega$ is not complete (see \cite{DemBig})
$$L^{p,q}_{(2)}(X,L)_{h,\omega}=\overline{\operatorname{Im}\bar\partial}
\oplus\mathscr{H}^{p,q}_{h,\omega}(X,L)
\oplus\overline{\operatorname{Im}\bar\partial^\ast_{h,\omega}},$$
where $\bar\partial^\ast_{h,\omega}$ is the Hilbert adjoint of $\bar\partial$,
and $\mathscr{H}^{p,q}_{h,\omega}(X,L)$ is the set of harmonic forms with respect to $h$ and $\omega$, that is,
$$\mathscr{H}^{p,q}_{h,\omega}(X,L):=\{u\in L^{p,q}_{(2)}(X,L)_{h,\omega}|\ \bar\partial u=0\quad\text{and} \quad
\bar\partial^\ast_{h,\omega}u=0\}.$$
In general, the above decomposition is also true when $h$ is a singular metric such that $i\Theta_{L,h}\geq\gamma$ for some smooth $(1,1)$-form $\gamma$.

We consider the Hodge star operator $\ast$ with respect to $\omega$ $$\ast=\ast_\omega:\Lambda^{p,q}T^*_X \longrightarrow \Lambda^{n-q,n-p}T^*_X$$
given by $u\wedge*\bar{v}=\langle u,v \rangle_\omega dV_\omega$.
If $\omega$ is complete and $h$ is smooth, the Hilbert adjoints of $\bar\partial$ and $D'_h$ coincide with their formal adjoints (see \cite[Chapter~VIII, Theorem~(3.2)]{DemBig}), that is,
$$D'^\ast_{h,\omega}=-\ast\bar\partial\ast\ \text{and}\
\bar\partial^\ast_{h,\omega}=-\ast D'_h\ast.$$

We use the following conventions often. For any non-negative integer $p$, we set $c_p=\sqrt{-1}^{p^2}=\sqrt{-1}^p(-1)^{p(p-1)/2}$.
For an $L$-valued $(p,q)$-form $u$ and an $L$-valued $(s,t)$-form $v$, one can obtain a $\mathbb{C}$-valued $(p+t,q+s)$-form $\{u,v\}_h$ given by (see \cite[Chapter V]{DemBig})
$$\{u, v\}_h=u_L\wedge \bar{v}_L|e|^2_h,$$
where $u=u_L\otimes e$ and $v=v_L\otimes e$ for a local frame $\{e\}$ of $L$.

Next, a differential $(s,t)$-form $\theta$ can be seen as an operator acting on $C^{p,q}(X,L)$ by left exterior product.
Its adjoint operator is defined by
$$\theta^\ast=(-1)^{(p+q)(s+t+1)}\ast\bar\theta\ast.$$

We shall also need a variant of the $*$ operator, namely the conjugate-linear operator (see \cite[Chapter~VI]{DemBig})
$$\sharp:\Lambda^{p,q}T^*_X\otimes L \longrightarrow \Lambda^{n-p,n-q}T^*_X\otimes L^*$$
defined by $u\wedge\sharp v=\langle u,v \rangle_{h,\omega}dV_\omega$, where the wedge product $\wedge$ is combined with the canonical pairing $L\times L^*\rightarrow\mathbb{C}$.

\begin{proposition}\label{prop:computation}
    Let $X$ be a complex manifold of dimension $n$ with a Hermitian metric $\omega$, and let $L$
    be a holomorphic line bundle on $X$ with a Hermitian metric $h$. Let $u$ and $v$ be $L$-valued $(n,q)$-forms on $X$. Then we have 
    \begin{enumerate}
        \item[$(1)$] $u=(c_{n-q}/q!)\omega^q\wedge *u$, 
        \item[$(2)$] $\llangle u,v \rrangle_{h,\omega}=\int_{X}(c_{n-q}/{q!})\omega^q\wedge\{ *u, *v\}_h=\int_{X}u\wedge\sharp v$,
        \item[$(3)$] $\Lambda_\omega:=\omega^*=(-1)^{(n+q)}*\omega*$ acting on $(n,q)$-forms.
    \end{enumerate}
\end{proposition}

Let us recall some techniques to solve $\bar\partial$-equations.
\begin{lemma}[{\cite[Proposition 3.12]{Dem16}}] \label{lemma:solve equation}
    Let $X$ be a complete K\"ahler manifold equipped with a
    (not necessarily complete) K\"ahler metric $\omega$ of dimension $n$, and let $(E,h)$
    be a holomorphic vector bundle over $X$ equipped with a smooth Hermitian metric $h$. Assume that $\tau$ and $A$
    are smooth and bounded positive functions on $ X $ and let
    $$B:=[\tau\sqrt{-1}\Theta_{E,h}-\sqrt{-1}
    \partial\bar\partial\tau
    -\sqrt{-1}A^{-1}\partial\tau\wedge\bar\partial\tau,\Lambda_\omega].$$
    Assume that $\delta\geq0$ is a number such that $B+\delta\Id$ is semi-positive definite everywhere on
    $\Lambda^{n,q}T^*_X\otimes E$ for some $q\geq 1$. Then given a form
    $g\in L^{n,q}_{(2)}(X,E)_{h,\omega}$ such that $\bar\partial
    g=0$ and
    $$\int_ X \langle {(B+\delta\Id)}^{-1}g,g\rangle_{h,\omega} dV_\omega<+\infty,$$
    there exist an
    approximate solution $u\in L^{n,q-1}_{(2)}(X,E)_{h,\omega}$
    and a correcting term $v\in L^{n,q}_{(2)}(X,E)_{h,\omega}$
    such that $\bar\partial u+\sqrt{\delta}v=g$ and
    $$\int_ X \frac{|u|^2_{h,\omega}}{\tau+A} dV_\omega+\int_X|v|^2_{h,\omega} dV_\omega\leq \int_ X
    \langle {(B+\delta\Id)}^{-1}g,g\rangle_{h,\omega} dV_\omega.$$
\end{lemma}

\begin{lemma}[{\cite[Theorem 1.5]{Dem82}}] \label{lemma:complete metric on relative compact set}
    Let $X$ be a K\"{a}hler
    manifold and $Z$ an analytic subset of $X$. Assume that $\Omega$
    is a relatively compact open subset of $X$ possessing a complete
    K\"{a}hler metric. Then $\Omega\setminus Z$ carries a complete
    K\"{a}hler metric.
\end{lemma}

\begin{lemma}[{\cite[Lemma 6.9]{Dem82}}] \label{lemma:extension across analytic subset}
    Let $\Omega$ be an open subset of
    $\mathbb{C}^n$ and $Z$ a complex analytic subset of $\Omega$.
    Assume that $u$ is a $(p,q-1)$-form with $L^2_{\loc}$
    coefficients and $g$ is a $(p,q)$-form with $L^1_{\loc}$
    coefficients such that $\bar\partial u=g$ on $\Omega\setminus Z$ (in the sense of currents). Then $\bar\partial u=g$ on
    $\Omega$.
\end{lemma}

By Lemmas \ref{lemma:solve equation}, \ref{lemma:complete metric on relative compact set} and \ref{lemma:extension across analytic subset},
it suffices to solve the $\bar\partial$-equation on the complement of an analytic subset with respect to a not necessarily complete K\"ahler metric, when the goal is to solve it on a relatively compact open subset.

\begin{lemma}[{\cite[Lemma~3.2]{Dem82}}] \label{lemma:comparison between two Hermitian forms}
    Let $X$ be a complex manifold of dimension $n$ and $\omega_1,\omega_2$ be Hermitian metrics on $X$ with $\omega_1\geq\omega_2$. 
    Let $(E,h)$ be a vector bundle on $X$ with a smooth
    Hermitian metric $h$ and $\theta_E\in C^\infty(X,\Lambda^{1,1}T^*_X\otimes \Hom(E,E))$ be a smooth operator with $\theta_E^*=-\theta_E$. 
    Assume that $i\theta_E$ is Nakano semi-positive.
    Then the operator $B_{\theta_E,\omega_2}:=[i\theta_E,\Lambda_{\omega_2}]$ is semi-positive definite on $\Lambda^{n,q}T^*_X\otimes E$, which we simply write as $B_{\theta_E,\omega_2}\geq 0$.
    Moreover, for any $E$-valued $(n,q)$-form $u$, we have
    $$B_{\theta_E,\omega_1}\geq 0\quad\text{and}\quad
    \langle B_{\theta_E,\omega_1}^{-1}u,u \rangle_{h,\omega_1}dV_{\omega_1}\leq 
    \langle B_{\theta_E,\omega_2}^{-1}u,u \rangle_{h,\omega_2}dV_{\omega_2}.$$
    
\end{lemma}

At the end of this subsection, we recall the regularization theorem in \cite{DPS01} for the reader's convenience and the later use.
\begin{theorem}[{\cite[Theorem 2.3]{DPS01}}] \label{thm:equisingular approximation}
    Let $(X,\omega)$ be a Hermitian manifold, $\varphi$ a quasi-psh function on $X$ and $\gamma$ a continuous real $(1,1)$-form such that $\ddbar\varphi\geq\gamma$ on $X$.
    Then on any relatively compact open subset $\Omega$, there is a sequence of quasi-psh functions $\{\varphi_k\}_{k=1}^{+\infty}$ such that
    \begin{itemize}
        \item[$(1)$] $\varphi_k$ is smooth in the complement $\Omega\setminus Z_k$ of an analytic subset $Z_k$, and $Z_k\subset Z_{k+1}$ for all $k$,
        \item[$(2)$] $\varphi_k$ decreases to $\varphi$ as $k\to\infty$,
        \item[$(3)$] $\mathcal{I}(e^{-\varphi_k})=\mathcal{I}(e^{-\varphi})$ for all $k$,
        \item[$(4)$] $\ddbar\varphi_k\geq\gamma-\varepsilon_k\omega$, where $\{\varepsilon_k\}$ is a sequence of positive numbers decreasing to $0$.
    \end{itemize}
\end{theorem}

\subsection{Topological structure and harmonic representatives}

We briefly recall the topological structures of cohomology groups which are well explained in \cite{ZZ22} (cf. \cite{GR:Stein,Mat18,Mat22,MZ19,QZ26}).

Let $X$ be a complex manifold of dimension $n$ and let $\mathscr{F}$ be a Hermitian holomorphic vector bundle. 
We need to consider the topological structures on cohomology groups valued in $\mathscr{F}$.
Let $\mathfrak{U}=\{U_i\}$ be a sufficiently small Stein covering of $X$. 
Then one can define the topology of the space 
$$C^q(\mathfrak{U},\mathscr{F})=\prod_{i_0,\ldots,i_q}\Gamma(U_{i_0,\ldots,i_q},\mathscr{F})$$
via the uniform convergence on compact subsets. 
This topology is called the ``canonical'' topology of cohomology groups in \cite{GR:Stein}, 
and the complex $C^\bullet(\mathfrak{U},\mathscr{F})$ can be equipped with a structure of Fr\'echet complex under this Fr\'echet topology.

Let $L$ be a holomorphic line bundle on $X$ equipped with a singular metric $h$ with locally quasi-psh weights.
We can define the topology on cohomology groups valued in the coherent sheaf $\mathscr{F}=K_X\otimes L\otimes\mathcal{I}(h)$ 
via local $L^2$ convergence with respect to the metrics associated with $h$ and $\omega$.

Let $\mathscr{L}_h^q$ be the sheaf over $X$ whose stalk at $x$ consists of germs of measurable $L$-valued $(n,q)$-forms $u$ such that
$$p_K^2(u):=\int_{K\Subset X}|u|_{h,\omega}^2dV_\omega+\int_{K\Subset X}|\bar\partial u|_{h,\omega}^2dV_\omega<+\infty.$$
Then 
$$0\rightarrow K_X\otimes L\otimes \mathcal{I}(h)\rightarrow\mathscr{L}_h^0
\xrightarrow{ \bar\partial }\mathscr{L}_h^1\xrightarrow{ \bar\partial }\mathscr{L}_h^2\xrightarrow{ \bar\partial }\cdots$$
is an acyclic resolution of $\mathscr{F}$.
Under the topology induced by the semi-norms $p_K$, the $L^2$ Dolbeault complex $(\mathscr{L}_h^\bullet,\bar\partial)$ is also a Fr\'echet space.
Then the open mapping theorem implies that the cohomology groups of $(\mathscr{L}_h^\bullet,\bar\partial)$ and the corresponding \v{C}ech cohomology groups are isomorphic as topological spaces.
Indeed, we have the following result in general.
\begin{lemma}[{\cite[Chapter~IX, Remark~(1.10)]{DemBig}}]
    \label{lemma:topological isomorphism between complexes}
    Let $(E^\bullet,d)$ and $(F^\bullet,\delta)$ be complexes of Fr\'echet spaces with continuous differentials, and let $\rho^\bullet:E^\bullet\rightarrow F^\bullet$ be a continuous complex morphism. 
    Consider the map
    $$g:Z^q(E^\bullet)\oplus F^{q-1}\rightarrow Z^q(F^\bullet), \quad g(x\oplus y)=\rho^q(x)+\delta^{q-1}(y).$$
    If $H^q(\rho^\bullet):H^q(E^\bullet)\rightarrow H^q(F^\bullet)$ is surjective, then $H^q(\rho^\bullet)$ is in fact open, since the map $g$ is open by the open mapping theorem. 
    If $H^q(\rho^\bullet)$ is bijective, then $H^q(\rho^\bullet)$ is a topological isomorphism.
\end{lemma}
We can also explain the topology of uniform convergence on compact subsets via the smooth Dolbeault complex.
\begin{lemma}[{\cite[Chapter VII, \S 4.(b)]{BS76}}]
    \label{lemma:compute group by smooth forms}
    Let $\mathscr{E}^{p,q}$ be the sheaf of smooth $(p,q)$-forms on $X$ and $\mathscr{F}$ a coherent analytic sheaf on $X$.
    Then the complex
    \begin{align*}
        0\rightarrow\mathscr{F}\rightarrow\mathscr{E}^{0,0}\otimes_{\mathcal{O}_X}\mathscr{F}
        \xrightarrow{ \bar\partial }\mathscr{E}^{0,1}\otimes_{\mathcal{O}_X}\mathscr{F}
        \xrightarrow{ \bar\partial }\mathscr{E}^{0,2}\otimes_{\mathcal{O}_X}\mathscr{F} \xrightarrow{ \bar\partial }\cdots 
    \end{align*}
    is an acyclic resolution of $\mathscr{F}$.
\end{lemma}
Therefore, for $\mathscr{F}=K_X\otimes L\otimes\mathcal{I}(h)$, Lemma \ref{lemma:topological isomorphism between complexes} induces the desired topological isomorphism.
Consider the local $L^2$ space
$$L^{p,q}_{(2,\loc)}(X,L)_{h,\omega}:= \{u\ |\ u\ \text{is an $L$-valued $(p,q)$-form with }\|u\|_{K,h,\omega}<+\infty,\ \forall K\Subset X\},$$
where $\|u\|^2_{K,h,\omega}=\int_K |u|^2_{h,\omega} dV_\omega$.
Then we can write the topological isomorphism as follows.

\begin{lemma}[{\cite[Proposition 2.16]{Mat22}}, cf. {\cite[Lemma 3.12]{ZZ22}}]  \label{lemma:topological isomorphism 1}
    The group isomorphism
    $$H^q(X,K_X\otimes L\otimes\mathcal{I}(h))\cong H^{n,q}_{(2),\rm{loc}}(X,L,h):=\frac{\operatorname{Ker}\bar\partial}{\operatorname{Im}\bar\partial}\ \text{of}\ L^{n,q}_{(2,\rm{loc})}(X,L)_{h,\omega}$$
    is a topological isomorphism for every $0\leq q\leq n$.
\end{lemma}
Roughly speaking, let $\{\xi_i\}_{i\in I}$ be a partition of unity subordinate to $\mathfrak{U}$. 
Then the following morphism is a topological isomorphism
\begin{align*}
    \check{H}^q(\mathfrak{U},K_X\otimes L\otimes\mathcal{I}(h))&\rightarrow H^{n,q}_{(2),\loc}(X,L,h) \\
    [\{c_{i_0\cdots i_q}\}]&\mapsto [\sum c_{i_0\cdots i_q}\xi_{i_q}\bar\partial\xi_{i_0}\wedge\cdots\wedge\bar\partial\xi_{i_{q-1}}].
\end{align*}  

Let $\psi\in L^1_\loc(X)$ be locally bounded above such that $he^{-\psi}$ admits locally quasi-psh weights.
Similarly, we can define topologies on the $L^2_\loc$ Dolbeault cohomology groups with respect to the quotient sheaf $\mathcal{I}(h)/\mathcal{I}(he^{-\psi})$.
In fact, 
$$0\rightarrow K_X\otimes L\otimes \mathcal{I}(h)/\mathcal{I}(he^{-\psi})\rightarrow\mathscr{L}_h^0/\mathscr{L}_{he^{-\psi}}^0
\xrightarrow{ \bar\partial }\mathscr{L}_h^1/\mathscr{L}_{he^{-\psi}}^1
\xrightarrow{ \bar\partial }\mathscr{L}_h^2/\mathscr{L}_{he^{-\psi}}^2\xrightarrow{ \bar\partial }\cdots$$
is an acyclic resolution of $K_X\otimes L\otimes\mathcal{I}(h)/\mathcal{I}(he^{-\psi})$.

Let $\mathscr{K}_{h,\psi}^q$ be the sheaf over $X$ whose stalk at $x$ consists of germs of measurable $L$-valued $(n,q)$-forms $u$ such that
$$p_{K,h,\psi}^2(u):=\int_{K\Subset X}|u|_{h,\omega}^2dV_\omega+\int_{K\Subset X}|\bar\partial u|_{he^{-\psi},\omega}^2dV_\omega<+\infty.$$

Let $\pi^q:\mathscr{L}_h^q\rightarrow\mathscr{L}_h^q/\mathscr{L}_{he^{-\psi}}^q$ be the quotient map.
Then 
$$\mathscr{K}_{h,\psi}^q=(\pi^q)^{-1}(\operatorname{Ker}[\bar\partial:\mathscr{L}_h^q/\mathscr{L}_{he^{-\psi}}^q
\longrightarrow\mathscr{L}_h^{q+1}/\mathscr{L}_{he^{-\psi}}^{q+1}]).$$
\begin{lemma}\label{lemma:topological isomorphism 2}
    Under the topology induced by the semi-norms $p_{K,h,\psi}$ and the quotient topology, the natural isomorphism
    $$H^q(X,K_X\otimes L\otimes\mathcal{I}(h)/\mathcal{I}(he^{-\psi}))\cong\frac{\Gamma(X,\mathscr{K}^q_{h,\psi})}
    {\Gamma(X,\mathscr{L}^q_{he^{-\psi}})+\bar\partial \Gamma(X,\mathscr{L}^{q-1}_{h})}$$
    is a topological isomorphism for every $0\leq q\leq n$.
    Here $\Gamma(X,\mathscr{L}^{-1}_{h})=0$.
\end{lemma}
\begin{proof}
    Since $\psi$ is locally bounded above, we have a continuous inclusion between two Fr\'echet complexes $$i_{(2)}:\Gamma(X,\mathscr{L}^\bullet_{he^{-\psi}})\hookrightarrow \Gamma(X,\mathscr{L}^\bullet_h).$$
    
    Consider the Fr\'echet complex
    $$C^q:=\Gamma(X,\mathscr{L}^q_h)\oplus\Gamma(X,\mathscr{L}^{q+1}_{he^{-\psi}}),
    \quad d_C(b,a)=(\bar\partial b-a,-\bar\partial a)$$
    with $C^{-1}=\Gamma(X,\mathscr{L}^{0}_{he^{-\psi}})$ and $d_C^{-1}(a)=(-a,-\bar\partial a)$.
    Write $\mathscr{F}=K_X\otimes L\otimes\mathcal{I}(h)$ and $\mathscr{F}_\psi=K_X\otimes L\otimes\mathcal{I}(he^{-\psi})$.
    
    Let $\mathfrak{U}=\{U_i\}$ be a countable locally finite Stein covering of $X$ and $\{\xi_i\}_{i\in I}$ a partition of unity subordinate to $\mathfrak{U}$.
    For any $p$-cochain $c=\{c_{i_0\cdots i_p}\}$, the morphism 
    $$r^p(c)=\sum \xi_{i_0}\bar\partial\xi_{i_1}\wedge\cdots\wedge\bar\partial\xi_{i_{p}}\wedge c_{i_0\cdots i_p}$$
    induces continuous quasi-isomorphisms
    $$r_{h,\psi}:\check{C}^\bullet(\mathfrak{U},\mathscr{F}_\psi)\rightarrow \Gamma(X,\mathscr{L}^\bullet_{he^{-\psi}}) \quad\text{and}\quad
    r_h:\check{C}^\bullet(\mathfrak{U},\mathscr{F})\rightarrow \Gamma(X,\mathscr{L}^\bullet_{h}).$$
       
    It is easy to see $\bar\partial r^p=r^{p+1}\delta$.
    We also have a continuous inclusion
    $$i_{(\infty)}:\check{C}^\bullet(\mathfrak{U},\mathscr{F}_\psi)\hookrightarrow
    \check{C}^\bullet(\mathfrak{U},\mathscr{F}).$$
   
    Consider the Fr\'echet complex
    $$E^q:=\check{C}^q(\mathfrak{U},\mathscr{F})\oplus\check{C}^{q+1}(\mathfrak{U},\mathscr{F}_\psi), \quad
    d_E(b,a)=(\delta b-i_{(\infty)}(a),-\delta a)$$
    with $E^{-1}=\check{C}^0(\mathfrak{U},\mathscr{F}_\psi)$ and $d_E^{-1}(a)=(-i_{(\infty)}(a),-\delta a)$.
   
    We then have a continuous complex morphism, which is a quasi-isomorphism,
    $$T^q:E^q\longrightarrow C^q, \quad T^q(b,a)=(r^q_h(b),r^{q+1}_{h,\psi}(a)).$$
    On the other hand, the natural morphism
    $$E^\bullet\longrightarrow\check{C}^\bullet(\mathfrak{U},\mathscr{F}/\mathscr{F}_\psi), \quad (b,a)\longmapsto b\mod \mathscr{F}_\psi$$
    is also a continuous quasi-isomorphism by Cartan's theorem B.
    
    By Lemma \ref{lemma:topological isomorphism between complexes}, these quasi-isomorphisms give a topological isomorphism 
    $$H^q(C^\bullet)\cong H^q(\check{C}^\bullet(\mathfrak{U},\mathscr{F}/\mathscr{F}_\psi))
    =H^q(X,K_X\otimes L\otimes\mathcal{I}(h)/\mathcal{I}(he^{-\psi})).$$
    
    We now compute the left hand side.
    By the definition,
    $$Z^q(C^\bullet)=\{(u,\bar\partial u)~|~u\in\Gamma(X,\mathscr{L}^q_h), \bar\partial u\in \Gamma(X,\mathscr{L}^{q+1}_{he^{-\psi}})\}.$$
    Note that 
    $u\in\Gamma(X,\mathscr{L}^q_h)$ and $\bar\partial u\in \Gamma(X,\mathscr{L}^{q+1}_{he^{-\psi}})$ 
    if and only if $u\in\Gamma(X,\mathscr{K}_{h,\psi}^q).$
    Therefore, we obtain a linear topological isomorphism
    $$S:\Gamma(X,\mathscr{K}_{h,\psi}^q)\longrightarrow Z^q(C^\bullet), \quad u\longmapsto(u,\bar\partial u).$$
    Since $d_C(b,a)=(\bar\partial b-a,-\bar\partial a)=S(\bar\partial b-a)$, we have 
    $$B^q(C^\bullet)=S\left(\Gamma(X,\mathscr{L}^q_{he^{-\psi}})+\bar\partial \Gamma(X,\mathscr{L}^{q-1}_{h})\right).$$
    This yields the desired topological isomorphism
    $$H^q(X,K_X\otimes L\otimes\mathcal{I}(h)/\mathcal{I}(he^{-\psi}))\cong
    H^q(C^\bullet)\cong\frac{\Gamma(X,\mathscr{K}^q_{h,\psi})}
    {\Gamma(X,\mathscr{L}^q_{he^{-\psi}})+\bar\partial \Gamma(X,\mathscr{L}^{q-1}_{h})}.$$
    
\end{proof}
\begin{remark}
    In general, $\Gamma(U,\mathcal{L}^{n,q}_{(2),h}/\mathcal{L}^{n,q}_{(2),he^{-\psi}})$ together with the family of semi-norms $\|\cdot\|'_{h,K}$ is not a Fr\'echet space in \cite[Section~3, p.155]{ZZ22}.
    The proof of \cite[Theorem~1.1]{ZZ22}, especially Section~4.5 there, still holds after replacing \cite[Lemma~3.13]{ZZ22} by our Lemma \ref{lemma:topological isomorphism 2}.
    Actually, using the convention there, $$p_{K,h,\psi}(s_t)^2=\|s_t\|^2_{h,K}+\|\bar\partial s_t\|^2_{he^{-\psi},K}\rightarrow 0.$$
\end{remark}

It should be noted that these topologies are not Hausdorff in general.
It follows from the following Remmert's reduction theorem and Prill's lemma that the cohomology groups of coherent sheaves on holomorphically convex manifolds are Hausdorff.
This is essential in harmonic representatives \cite{QZ26} and extension of cohomology classes \cite{ZZ22}.
\begin{theorem}[Remmert reduction theorem \cite{GR:Coh}] \label{thm:Remmert reduction theorem}
    For every holomorphically convex complex space $X$, there exist a Stein space $Y$ and a proper holomorphic surjection $\rho:X\to Y$ such that the sheaf homomorphism $\mathcal{O}_Y\to\rho_\ast\mathcal{O}_X$ is an isomorphism.
    The space $Y$ and the map $\rho$ are uniquely determined up to an isomorphism, and all fibers of $\rho$ are connected.
\end{theorem}
\begin{lemma}[Prill {\cite[Lemma II.1]{Pri71}}] \label{lemma:Prill's lemma}
    Let $X$ and $Y$ be complex spaces, and let $f:X\to Y$ be a proper holomorphic map. Let $\mathscr{F}$ be a coherent analytic sheaf on $X$, and suppose $Y$ is a Stein space.
    Then the direct limit map $f_\ast:H^q(X,\mathscr{F})\to H^0(Y,R^qf_\ast\mathscr{F})$ is an isomorphism of topological vector spaces for every $q\geq 0.$
    In particular, each $H^q(X,\mathscr{F})$ is Hausdorff.
\end{lemma}
In particular, we have the following lemma.
\begin{lemma}[{\cite[Proposition 2.19]{Mat22}}] \label{lemma:compact operator}
    When $X$ is holomorphically convex, the following composite map is a compact operator from a Hilbert space to a Fr\'echet space which is the inverse limit of Hilbert spaces:
    $$\operatorname{Ker}\bar\partial\ \text{in}\ L^{n,q}_{(2)}(X,L)_{h,\omega} \to
    \frac{\operatorname{Ker}\bar\partial}{\operatorname{Im}\bar\partial}\ \text{of}\ L^{n,q}_{(2,\loc)}(X,L)_{h,\omega}.$$
\end{lemma}

We now recall the harmonic representatives obtained in \cite{QZ26}.
\begin{theorem}[{\cite[Theorem~1.1 and Corollary 3.7]{QZ26}}]
    \label{thm:harmonic representative in Qing-Zhou}
    Let $(X,\omega)$ be a connected holomorphically convex K\"ahler manifold of dimension $n$ and $(L,h)$ a pseudo-effective line bundle on $X$.
    For any smooth psh exhaustion function $\Phi$ on $X$, define $X_c=\{\Phi<c\}$ and
    $$\mathcal{H}^{n,q}(X,L,h,\Phi):=\{u\in L^{n,q}_{(2,\loc)}(X,L)_{h,\omega}|~
    u|_{X_c}\in\mathscr{H}^{n,q}_{h,\omega}(X_c,L) \text{ for every } c\in\mathbb{R}\}.$$
    The natural quotient map 
    $$\iota:\mathcal{H}^{n,q}(X,L,h,\Phi)\longrightarrow H^q(X,K_X\otimes L\otimes\mathcal{I}(h))$$
    is an isomorphism.
    Then the following assertions hold.
    \begin{enumerate}
        \item[$(1)$] For any $u\in\mathcal{H}^{n,q}(X,L,h,\Phi)$, $*u\in H^0(X,\Omega_X^{n-q}\otimes L\otimes\mathcal{I}(h))$ and $(\bar\partial\Phi)^*u=0$.
        \item[$(2)$] For any smooth psh exhaustion function $\Phi'$, $\mathcal{H}^{n,q}(X,L,h,\Phi)=\mathcal{H}^{n,q}(X,L,h,\Phi').$
        Thus, denote $\mathcal{H}^{n,q}(X,L,h)=\mathcal{H}^{n,q}(X,L,h,\Phi)$ for the harmonic space.
    \end{enumerate}
    Moreover, let $f:X\rightarrow S$ be a proper surjective holomorphic map to a Stein space $S$ of dimension $m$.
    Then the following assertions hold:
    \begin{itemize}
        \item[$(3)$] $\mathcal{H}^{n,q}(X,L,h)$ represents $H^q(X, K_X\otimes L\otimes \mathcal{I}(h))$ as a torsion free $\mathcal{O}(S)$-module
        and the Hodge star operator $\ast$ relative to $\omega$ yields an injective homomorphism from
        $\mathcal{H}^{n,q}(X,L,h)$ into $H^0(X,\Omega_X^{n-q}\otimes L\otimes \mathcal{I}(h))$
        which induces a splitting homomorphism
        $$\delta^q:=*\circ\iota^{-1}:H^q(X, K_X\otimes L\otimes \mathcal{I}(h))\to H^0(X,\Omega_X^{n-q}\otimes L\otimes \mathcal{I}(h))$$
        with $c_{n-q}/{q!}\,L^q\circ\delta^q=\operatorname{Id}$ for the homomorphism
        $$L^q=\omega^q\wedge:H^0(X,\Omega_X^{n-q}\otimes L\otimes \mathcal{I}(h))\to H^q(X, K_X\otimes L\otimes \mathcal{I}(h)).$$
        \item[$(4)$] Let $\varSigma$ be the union of the set of singular points of $S$ and the image of the degeneracy set of $df$ by $f$.
        If there is a non-vanishing holomorphic $m$-form $\theta$ on $S_0:=S\setminus\varSigma$ and $0\leq q\leq n-m$,
        then the restriction of any form $u$ of $\mathcal{H}^{n,q}(X,L,h)$ onto $f^{-1}(S_0)$ can be written as
        $$u=\frac{c_{n-q}}{q!}\omega^q\wedge\sigma_u\wedge f^\ast\theta \quad \text{for a unique} [\sigma_u]\in H^0(f^{-1}(S_0),\Omega^{n-m-q}_{X/{S_0}}\otimes L\otimes\mathcal{I}(h)),$$
        where
        $\Omega^p_{X/{S_0}}$ is the bundle of relative holomorphic $p$-forms.
        In particular, this induces a map 
        $$S^q:\mathcal{H}^{n,q}(X,L,h)\rightarrow H^0(f^{-1}(S_0),\Omega^{n-m-q}_{X/{S_0}}\otimes L\otimes\mathcal{I}(h))\quad
        u\mapsto[\sigma_u].$$
        \item[$(5)$] $H^q(X, K_X\otimes L\otimes \mathcal{I}(h))=0$  for any $q>n-m$.
        \item[$(6)$] If $V$ is a Stein open subset of $S$ provided with a smooth strictly psh exhaustion function $\psi$,
        then the restriction homomorphism $r_V:\mathcal{H}^{n,q}(X,L,h,\Phi)\to\mathcal{H}^{n,q}(f^{-1}(V),L,h,f^\ast\psi)$ is well-defined
        and the following diagram is commutative:
        \begin{equation*}
            \begin{tikzcd}
                H^q(X, K_X\otimes L\otimes \mathcal{I}(h))\ar[r,"\delta^q"]\ar[d,"r_V"]
                &H^0(X,\Omega_X^{n-q}\otimes L\otimes \mathcal{I}(h))\ar[d,"r_V"]
                \\
                H^q(f^{-1}(V), K_X\otimes L\otimes \mathcal{I}(h))\ar[r,"\delta^q"]
                &H^0(f^{-1}(V),\Omega_X^{n-q}\otimes L\otimes \mathcal{I}(h)).
            \end{tikzcd}
        \end{equation*}
    \end{itemize}
\end{theorem}
\begin{proof}
    The proof is contained in \cite{QZ26,Tak95}. 
    We give the proof of (4) here since it is important in the definition of Hodge metrics.
    
    Fix $s\in S_{\reg}$. 
    Choose $t_1,\ldots,t_m\in\mathcal{O}(S)$ such that $\{dt_j\}$ is a basis of $T^*_sS$.
    Put $G_j:=f^*t_j\in\mathcal{O}(X)$.
    Define a smooth psh exhaustion function on $X$ by
    $$\Phi_{j,a}:=\Phi+|G_j-a|^2  \quad\text{for any } a\in\mathbb{C}.$$
    By (1) and (2), $\partial \Phi_{j,a}\wedge*_\omega u=0,$
    that is, 
    $$(\partial\Phi+\overline{G_j-a}\partial G_j)\wedge* u=0.$$
    By taking $a=0$ and $a=1$, we obtain
    $$\partial G_j\wedge* u=0 \quad \text{for any } j=1,\ldots,m.$$
    Thus in any local submersion coordinates $(z_1,\ldots,z_{n-m},t_1,\ldots,t_m)$, we have 
    $$f^*dt_j\wedge*u=0 \quad\text{for } j=1,\ldots,m.$$
    This implies that $*u$ can be divided by $f^*\theta$ on $f^{-1}(S_0)$ by the hypothesis. 
    Hence $u$ can be written as 
    $$u=\frac{c_{n-q}}{q!}\omega^q\wedge\sigma_u\wedge f^\ast\theta.$$

\end{proof}

Moreover, we have the following result.
\begin{lemma} \label{lemma:harmonic represent for different metrics}
    Let $\psi$ be a smooth psh function on $S$.
    Then for $u\in \mathcal{H}^{n,q}(X,L,h)$,
    we have $u\in \mathcal{H}^{n,q}(X,L,he^{-f^*\psi})$.
\end{lemma} 
\begin{proof}
    Note that $\Phi+e^{f^*\psi}$ is also a smooth psh exhaustion function on $X$.
    By Theorem \ref{thm:harmonic representative in Qing-Zhou} (1), we have 
    $(\bar\partial e^{f^*\psi})^*u=0.$
    This gives $(\bar\partial f^*\psi)^*u=0$.
    Since $\psi$ is smooth on $S$, one can see that $L^{n,q}_{(2)}(X_c,L)_{h,\omega}=L^{n,q}_{(2)}(X_c,L)_{he^{-f^*\psi},\omega}$.
    
    For any $v\in\operatorname{Dom}\bar\partial\subset L^{n,q-1}_{(2)}(X_c,L)_{he^{-f^*\psi},\omega}$,
    \begin{align*}
        \llangle\bar\partial v,u\rrangle_{he^{-f^*\psi},\omega}
        =\llangle\bar\partial(e^{-f^*\psi}v) ,u\rrangle_{h,\omega}   
        +\llangle e^{-f^*\psi}\bar\partial f^*\psi\wedge v,u\rrangle_{h,\omega}=0.
    \end{align*}
    This means that $u\in\mathcal{H}^{n,q}(X,L,he^{-f^*\psi})$.
    
\end{proof}

We need the following lemma to determine whether a given $(n,q)$-form $u$ is harmonic.
\begin{lemma} \label{lemma:test harmonicity by smooth form}
    Let $(X,\omega)$ be a compact K\"ahler manifold of dimension $n$ and $(L,h)$ a pseudo-effective line bundle on $X$. 
    Suppose that $u$ is a smooth $L\otimes\mathcal{I}(h)$-valued $(n,q)$-form, i.e. $u\in\Gamma(X,\mathscr{E}^{n,q}\otimes L\otimes\mathcal{I}(h))$, with $\bar\partial u=0$.
    Assume that for any smooth $L\otimes\mathcal{I}(h)$-valued $(n,q-1)$-form $\zeta$, $\llangle u,\bar\partial\zeta\rrangle_{h,\omega}=0$. Then $u\in\mathscr{H}^{n,q}_{h,\omega}(X,L)$.
\end{lemma}
\begin{proof}
    Let $\iota$ be the natural isomorphism in Theorem \ref{thm:harmonic representative in Qing-Zhou}.
    Then $$[u-\iota^{-1}([u])]=[u]-[u]=0\in H^q(X,K_X\otimes L\otimes\mathcal{I}(h)).$$
    Note that $\iota^{-1}([u])$ is a smooth $L\otimes\mathcal{I}(h)$-valued $(n,q)$-form since it is harmonic.
    By Lemma \ref{lemma:compute group by smooth forms}, there exists a smooth $L\otimes\mathcal{I}(h)$-valued $(n,q-1)$-form $\zeta$ such that
    $$u-\iota^{-1}([u])=\bar\partial\zeta.$$
    Then 
    \begin{equation*}
        \llangle u,u-\iota^{-1}([u])\rrangle_{h,\omega}=\llangle u,\bar\partial\zeta\rrangle_{h,\omega}=0.
    \end{equation*}
    Therefore, 
    $$\llangle u-\iota^{-1}([u]),u-\iota^{-1}([u])\rrangle_{h,\omega}
    =\llangle u,u-\iota^{-1}([u])\rrangle_{h,\omega}
    -\llangle \iota^{-1}([u]),\bar\partial\zeta\rrangle_{h,\omega}=0.$$
    Hence $u=\iota^{-1}([u])\in\mathscr{H}^{n,q}_{h,\omega}(X,L)$.
\end{proof}

\subsection{Definition and basic properties of Hodge metrics} \label{subsection:Definition of Hodge metrics}

Let $(X,\omega)$ be a connected K\"ahler manifold of dimension $n$ and $f:X\rightarrow Y$ a proper surjective holomorphic map with connected fibers to a complex manifold $Y$ of dimension $m$.
Let $(L,h)$ be a pseudo-effective line bundle on $X$. 
Put $\mathcal{E}^q:=R^qf_*(K_{X/Y}\otimes L\otimes\mathcal{I}(h))$ for every $0\leq q\leq n-m$.
Then $\mathcal{E}^q$ is torsion free by Theorem \ref{thm:harmonic representative in Qing-Zhou} (also by the injectivity theorems of Matsumura~\cite{Mat22} and Zhou-Zhu~\cite{ZZ22}).

Set $X_y=f^{-1}(y)$ for $y\in Y$ and $X_U=f^{-1}(U)$ for $U\subset Y$.
Denote $\omega_y=\omega|_{X_y},h_y=h|_{X_y}$ and $L_y=L|_{X_y}$.
\begin{definition}
    A regular locus $Y^0\subset Y$ is a non-empty analytic Zariski open subset satisfying the following properties.
    \begin{enumerate}
        \item[$(1)$] $f:X^0:=f^{-1}(Y^0)\rightarrow Y^0$ is a submersion.
        \item[$(2)$] $\mathcal{O}_X/\mathcal{I}(h)$ is flat over $Y^0$ and $\mathcal{E}^q$ is locally free on $Y^0$ for $0\leq q\leq n-m$. 
        Moreover, for $y\in Y^0$, the natural base change map gives an isomorphism
        $$\mathcal{E}^q_y\xrightarrow{ \cong } H^q(X_y,K_{X/Y}\otimes L\otimes\mathcal{I}(h)\otimes\mathcal{O}_{X_y}).$$
        \item[$(3)$] For $y\in Y^0$, the Hodge star operator $*$ induces a map 
        $$\mathcal{E}^q_y\hookrightarrow H^0(X_y,\Omega_{X/Y}^{n-m-q}\otimes L\otimes\mathcal{I}(h)\otimes\mathcal{O}_{X_y}).$$
        \item[$(4)$] For almost every $y\in Y^0$, the following restriction condition holds:
        \begin{align}\label{condition:restriction condition}
            \mathcal{I}(h)\otimes\mathcal{O}_{X_y}=\mathcal{I}(h)\cdot\mathcal{O}_{X_y}=\mathcal{I}(h_y),   \tag{R}
        \end{align}
        where $\mathcal{I}(h)\otimes\mathcal{O}_{X_y}=\frac{\mathcal{I}(h)}{\mathcal{I}_{X_y}\cdot\mathcal{I}(h)}$ 
        and $\mathcal{I}(h)\cdot\mathcal{O}_{X_y}=\mathcal{I}(h)|_{X_y}=\frac{\mathcal{I}(h)}{\mathcal{I}_{X_y}\cap\mathcal{I}(h)}$.
        Consequently, for almost every $y\in Y^0$ and every $0\leq q\leq n-m$,
        $$\mathcal{E}^q_y\cong H^q(X_y,K_{X_y}\otimes L_y\otimes\mathcal{I}(h_y)).$$
    \end{enumerate}
\end{definition}

\begin{remark}
    The assertion (4) holds by a Bertini-type theorem and the Ohsawa-Takegoshi extension theorem. 
    We refer to \cite{FM21,GZ20,MZ23} for related discussion about the restriction formula of multiplier ideal sheaves.
\end{remark}

We now recall the construction of the Hodge metric on $\mathcal{E}^q=R^qf_*(K_{X/Y}\otimes L\otimes\mathcal{I}(h))$ given by Mourougane-Takayama \cite[Section 4, Definition 5.1]{MT08}.

Let $U\subset Y^0$ be a small Stein open subset with coordinates $(t_1,\ldots,t_m)$.
By Theorem \ref{thm:harmonic representative in Qing-Zhou} (4), we have an injective homomorphism
$$S^q:\mathcal{H}^{n,q}(X_U,L,h)\rightarrow H^0(X_U,\Omega_{X/Y}^{n-m-q}\otimes L\otimes\mathcal{I}(h)),
\quad u\longmapsto [\sigma_u].$$
We take a trivialization $\mathcal{O}_Y\cong K_Y$ given by $1\mapsto dt:=dt_1\wedge\cdots\wedge dt_m$,
which induces isomorphisms of sheaves $K_{X/Y}\cong K_X$, and hence of cohomology groups
$$\alpha^q:H^q(X_U,K_{X/Y}\otimes L\otimes\mathcal{I}(h))\xrightarrow{ \cong }H^q(X_U,K_X\otimes L\otimes\mathcal{I}(h)).$$
We also have an injection 
$\Omega_{X/Y}^{n-m-q}\mapsto\Omega_X^{n-q}$ by $[\sigma]\rightarrow\sigma\wedge f^*dt$,
and hence an injection
$$\beta^q:H^0(X_U,\Omega_{X/Y}^{n-m-q}\otimes L\otimes\mathcal{I}(h))\rightarrow H^0(X_U,\Omega_X^{n-q}\otimes L\otimes\mathcal{I}(h)).$$
Combining these maps with Theorem~\ref{thm:harmonic representative in Qing-Zhou}, we have homomorphisms
\begin{align*}
    S^q_U&:=S^q\circ\iota^{-1}\circ\alpha^q:H^q(X_U,K_{X/Y}\otimes L\otimes\mathcal{I}(h))\rightarrow H^0(X_U,\Omega_{X/Y}^{n-m-q}\otimes L\otimes\mathcal{I}(h)),  \\
    L^q_U&:=(\alpha^q)^{-1}\circ L^q\circ\beta^q:H^0(X_U,\Omega_{X/Y}^{n-m-q}\otimes L\otimes\mathcal{I}(h))\rightarrow H^q(X_U,K_{X/Y}\otimes L\otimes\mathcal{I}(h)) 
\end{align*}
satisfying $c_{n-q}/q!\,L^q_U\circ S^q_U=\Id$ on $H^q(X_U,K_{X/Y}\otimes L\otimes\mathcal{I}(h))$.

We can also see, thanks to Theorem \ref{thm:harmonic representative in Qing-Zhou} (6), that 
these constructions can be localized on $Y^0$, and induce homomorphisms of direct image sheaves.

We have homomorphisms
\begin{align*}
    S^q_f:&R^qf_*(K_{X/Y}\otimes L\otimes\mathcal{I}(h))\longrightarrow f_*(\Omega_{X/Y}^{n-m-q}\otimes L\otimes\mathcal{I}(h)),  \\
    L^q_f:&f_*(\Omega_{X/Y}^{n-m-q}\otimes L\otimes\mathcal{I}(h))\longrightarrow R^qf_*(K_{X/Y}\otimes L\otimes\mathcal{I}(h))
\end{align*}
satisfying $c_{n-q}/q!\,L^q_f\circ S^q_f=\Id$ on $R^qf_*(K_{X/Y}\otimes L\otimes\mathcal{I}(h))$.
\begin{definition}[{\cite[Definition 5.1]{MT08}}]
    For every $y\in Y^0$ and $u_y\in R^qf_*(K_{X/Y}\otimes L\otimes\mathcal{I}(h))_y$, define
    \begin{equation}\label{equation:definition of Hodge metric 1}
        H_y(u_y,u_y):=\int_{X_y}\frac{c_{n-m-q}}{q!}\omega_y^q\wedge\{S^q_f(u_y),S^q_f(u_y)\}_{h_y}=\|S^q_f(u_y)\|^2_{h_y,\omega_y}.
    \end{equation}
    Here we use the natural morphism (cf. \cite[Section 3.3]{MT08})
    $$f_*(\Omega_{X/Y}^{n-m-q}\otimes L\otimes\mathcal{I}(h))_y\rightarrow H^0(X_y,\Omega_{X_y}^{n-m-q}\otimes L_y\otimes\mathcal{I}(h)\otimes\mathcal{O}_{X_y}).$$
\end{definition}

\quad

We now explain the definition more precisely and  give some basic properties of $H$ on $\mathcal{E}^q|_{Y^0}$. 

The morphism $\alpha^q$ induces a map
$$\iota^{-1}\circ\alpha^q\circ (f_*)^{-1}:H^0(U,\mathcal{E}^q)\cong H^q(X_U,K_{X/Y}\otimes L\otimes\mathcal{I}(h))
\longrightarrow \mathcal{H}^{n,q}(X_U,L,h).$$
Let $u\in H^0(U,\mathcal{E}^q)$ and 
$\widetilde{u}:=\iota^{-1}\circ\alpha^q\circ (f_*)^{-1}(u)$.
Moreover, for $[\sigma_u]:=S^q(\widetilde{u})=S^q_U\circ (f_*)^{-1}(u)$, we have
$$\widetilde{u}=\frac{c_{n-q}}{q!}\omega^q\wedge\sigma_u\wedge f^*dt
\quad\text{and}\quad
*_\omega\widetilde{u}=\sigma_u\wedge f^*dt.$$
By Theorem \ref{thm:harmonic representative in Qing-Zhou} (6), the restriction homomorphism associated to smaller $U'\Subset U$ is well-behaved. 
Thus
\begin{equation}\label{equation:definition of Hodge metric 2}
    \begin{aligned}
        H_y(u,u)&=\|\sigma_u|_{X_y}\|^2_{h_y,\omega_y}=\int_{X_y}\frac{c_{n-m-q}}{q!}\omega_y^q\wedge\{\sigma_u|_{X_y},\sigma_u|_{X_y}\}_{h_y}      \\
        &=\|\frac{c_{n-q}}{q!}\omega_y^q\wedge\sigma_u|_{X_y}\|^2_{h_y,\omega_y}.
    \end{aligned}
\end{equation}

\begin{proposition} \label{prop:semi-continuity of Hodge metric}
    The fiber integrals \eqref{equation:definition of Hodge metric 1} define a singular Hermitian metric $H$ on the vector bundle $\mathcal{E}^q|_{Y^0}$ 
    in the sense of Definition \ref{def:singular metric}.
    
    Let $U$ be a small Stein open set in $Y^0$ and $u\in H^0(U,\mathcal{E}^q)$ a section.
    The following properties hold.
    \begin{enumerate}
        \item[$(1)$] Let $\{e_\alpha^q\}_{\alpha=1}^{\rk\mathcal{E}^q}$ be a local frame of $\mathcal{E}^q$ on $U$.
        For every $U'\Subset U$, there exists a constant $C_{U'}>0$ such that 
        $$H_y(\sum_{\alpha=1}^{\rk\mathcal{E}^q}a_\alpha e_\alpha^q(y),\sum_{\alpha=1}^{\rk\mathcal{E}^q}a_\alpha e_\alpha^q(y))
        \geq C_{U'}\sum_{\alpha=1}^{\rk\mathcal{E}^q}|a_\alpha|^2$$
        for all $y\in U'$ and $a_\alpha\in\mathbb{C}$.
        The function $|u|^2_H$ is locally integrable.
        \item[$(2)$] The function
        $$\mathcal{E}^q|_{Y^0}\longrightarrow[0,+\infty], \quad (y,v)\longmapsto H_y(v,v)$$
        is lower semi-continuous. 
        In particular, the function 
        $|u|_H:U\rightarrow[0,+\infty]$ is lower semi-continuous.
    \end{enumerate}
\end{proposition}
\begin{proof}
    (1) Write $u'=\sum_{\alpha}a_\alpha e_\alpha^q$.
    Consider $$[\sigma_\alpha]=S^q_U\circ(f_*)^{-1}(e_\alpha^q)\in H^0(X_U,\Omega_{X/Y}^{n-m-q}\otimes L\otimes\mathcal{I}(h))
    \quad\text{and}\quad\sigma_{u'}=\sum_{\alpha}a_\alpha\sigma_\alpha.$$ 
   
    We have 
    $$H_y(u',u')=\int_{X_y}|\sigma_{u'}|_{X_y}|^2_{h_y,\omega_y}dV_{\omega_y}.$$
    Let $h=h_0e^{-\phi}$ for some smooth metric $h_0$ and quasi-psh function $\phi$.
    Then $h\geq C_1h_0$ for some constant $C_1$ on $X_{U'}$.
    Therefore, 
    $H_y(u',u')\geq C_1\int_{X_y}|\sigma_{u'}|_{X_y}|^2_{h_0,\omega_y}dV_{\omega_y}.$
    
    Since the right hand side is a continuous strictly positive function on $\overline{U'}\times S^{2\rk\mathcal{E}^q-1}$, 
    where $S^{2\rk\mathcal{E}^q-1}$ is the unit sphere in $\mathbb{C}^{\rk\mathcal{E}^q}$,
    there is a constant $C_{U'}$ such that
    $$H_y(u',u')\geq C_1\int_{X_y}|\sigma_{u'}|_{X_y}|^2_{h_0,\omega_y}dV_{\omega_y}
    \geq C_{U'}\sum_{\alpha=1}^{\rk\mathcal{E}^q}|a_\alpha|^2.$$
    
    Let $dV_t=c_mdt\wedge d\bar{t}=\bigwedge_{j=1}^midt_j\wedge d\bar{t}_j$ be the volume form given by the coordinates $(t_1,\cdots,t_m)$. 
   
    By \eqref{equation:definition of Hodge metric 2}, we have
    \begin{align*}
        \int_{U'} H_y(e_\alpha^q,e_\alpha^q)dV_t(y)&=\int_{U'}\int_{X_y}|\sigma_\alpha|_{X_y}|^2_{h_y,\omega_y}dV_{\omega_y}dV_t(y)    \\
        &=\int_{X_{U'}}|\sigma_\alpha\wedge f^*dt|^2_{h,\omega}dV_\omega   \\
        &=\int_{X_{U'}}|\widetilde{e}_\alpha^q|^2_{h,\omega}dV_\omega<+\infty.
    \end{align*}
    By Fubini’s theorem, the function $y\mapsto H_y(e_\alpha^q,e_\alpha^q)$ is measurable and $H_y(e_\alpha^q,e_\alpha^q)<+\infty$ for almost every $y\in U$.
    Since $\{e_\alpha^q\}$ is a frame, for almost every $y\in U$,
    $$H_y(u',u')\leq\rk\mathcal{E}^q\sum_{\alpha}|a_\alpha|^2 H_y(e_\alpha^q,e_\alpha^q)<+\infty.$$
   
    This implies that $0<H<+\infty$ almost everywhere and $|u|^2_H$ is locally integrable for any section $u$.
    Therefore, $H$ is a singular Hermitian metric on $\mathcal{E}^q|_{Y^0}$.
    
    (2) Fix $y_0\in U$. After shrinking $U$, by Ehresmann’s fibration theorem, we may assume that $X_{U}$ is diffeomorphic to the product $U\times X_{y_0}$.
    Fix a smooth positive volume form $d\mu$ on $X_{y_0}$. 
    
    We may assume that 
    $$H_y(u',u')=\int_{X_{y_0}}F(y,z,u')e^{-\phi}(y,z)d\mu(z),$$
    where $F$ is a smooth semi-positive function and $e^{-\phi}$ is lower semi-continuous.
    Let $\{(y_j,u_j)\}$ be a sequence converging to $(y_0,u')$.
    Then Fatou's lemma yields that 
    \begin{align*}
        H_{y_0}(u',u')&\leq\int_{X_{y_0}}\varliminf_{j\rightarrow+\infty}F(y_j,z,u_j)e^{-\phi}(y_j,z)d\mu(z)  \\
        &\leq \varliminf_{j\rightarrow+\infty}\int_{X_{y_0}}F(y_j,z,u_j)e^{-\phi}(y_j,z)d\mu(z)  \\
        &=\varliminf_{j\rightarrow+\infty}H_{y_j}(u_j,u_j).
    \end{align*}
    This proves lower semi-continuity on the total space of $\mathcal{E}^q$.
    
\end{proof}

By generalized Siu's lemma \cite[Theorem~1.2]{ZZ20-b}, we show the fiberwise minimality of the Hodge metric.

\begin{proposition}\label{prop:fiberwise harmonicity of Hodge metric}
    Let $y\in Y^0$ satisfy the restriction condition \eqref{condition:restriction condition}. 
    Then for any $u_y\in\mathcal{E}^q_y$, 
    $$H_y(u_y,u_y)=\|\iota_{X_y}^{-1}(u_y)\|^2_{h_y,\omega_y}.$$
    Here $u_y$ is viewed as a cohomology class in $H^q(X_y,K_{X_y}\otimes L_y\otimes\mathcal{I}(h_y))$ 
    and $\iota_{X_y}$ is the isomorphism between the harmonic space and cohomology group given in Theorem \ref{thm:harmonic representative in Qing-Zhou} for the compact K\"ahler manifold $(X_y,\omega_y)$.
    In particular, the two metrics given in \cite[Section 1]{MT08} are essentially the same metric when $f$ is a submersion and $h$ is smooth.
\end{proposition}
\begin{proof}
    We may assume that there is a small Stein open set $y\in U\Subset Y^0$ with coordinates $(t_1,\ldots,t_m)$ centered at $y$ and a local section $u\in H^0(U,\mathcal{E}^q)$ such that $u(y)=u_y$.
    Under the base change, we have 
    $$L^q_f([\sigma_u]_y)=[\omega_y^q\wedge\sigma_u|_{X_y}].$$
    Since $c_{n-q}/q!\,L^q_f\circ S^q_f=\Id$ and $[\sigma_u]_y=S^q_f(u_y)$, we have 
    $$[\frac{c_{n-q}}{q!}\omega_y^q\wedge\sigma_u|_{X_y}]=[u_y]\in H^q(X_y,K_{X_y}\otimes L_y\otimes\mathcal{I}(h_y)).$$
    By \eqref{equation:definition of Hodge metric 2}, it is sufficient to show that $\omega_y^q\wedge\sigma_u|_{X_y}$ is harmonic on $X_y$.

    Take local generators $g_1,\ldots,g_N$ of $\mathcal{I}(h_y)$. 
    After shrinking the neighborhood, by the strong openness property \cite{GZ15-a} and generalized Siu's lemma \cite[Theorem~1.2]{ZZ20-b} with $p=2,k=m$, there are constants $\beta>0$, $\max\{0,1-\beta/m\}<\alpha<1$ and holomorphic functions $G_j$ on a product coordinate neighborhood $W\subset X_U$ with $G_j|_{X_y}=g_j$, such that
    $$\int_W|G_j|^2h^{1+\beta}|t|^{-2m\alpha}d\lambda_n<+\infty.$$
    In particular, $G_j\in\mathcal{I}(h)$. Let $\mathcal{I}_{X_y}:=(t_1,\ldots,t_m)$ be the defining ideal of $X_y$.
    Since the restriction condition \eqref{condition:restriction condition} is an isomorphism
    \begin{align*}
            \mathcal{I}(h_y)\cong\frac{\mathcal{I}(h)}{\mathcal{I}_{X_y}\cdot\mathcal{I}(h)},
    \end{align*}
    which maps $g_j$ to $[G_j]$ $(j=1,\ldots,N)$, we get that $[G_j]$ $(j=1,\ldots,N)$ generate $\mathcal{I}(h)/\mathcal{I}_{X_y}\cdot\mathcal{I}(h)$ on $W\cap X_y$. Let $\mathcal{N}=(G_1,\ldots,G_N)\subset\mathcal{I}(h)$.
    Then for every $x\in W\cap X_y$, we have 
    $$\mathcal{I}(h)_x=\mathcal{N}_x+\mathcal{I}_{X_y,x}\cdot\mathcal{I}(h)_x
    \quad\text{and}\quad \mathcal{I}(h)_x/\mathcal{N}_x=\mathcal{I}_{X_y,x}\cdot(\mathcal{I}(h)_x/\mathcal{N}_x).$$
    Since $\mathcal{I}_{X_y,x}\subset\mathfrak{m}_x$ (the maximal ideal of $\mathcal O_{W,x}$), we have $\mathcal{I}(h)_x=\mathcal{N}_x$ by Nakayama's lemma.
    Then by coherence of $\mathcal{I}(h)$, $G_j,j=1,\ldots,N$ generate $\mathcal{I}(h)$ after shrinking the neighborhood.
    Hence every local section $G$ of $\mathcal{I}(h)$ can be written locally as 
    $G=\sum_{j=1}^Na_jG_j$, where $a_j$ are holomorphic functions.
    This shows that on a sufficiently small neighborhood $U_1\Subset W$
    $$\int_{U_1}|G|^2h^{1+\beta}|t|^{-2m\alpha}d\lambda_n<+\infty.$$
    Again by generalized Siu's lemma \cite[Theorem~1.2]{ZZ20-b}, on a sufficiently small product neighborhood $U_2$ of a point of $X_y$, we obtain
    $$\lim_{\varepsilon\rightarrow0}\int_{U_2}\chi_\varepsilon(t)\rho|G|^2hd\lambda_n=\int_{U_2\cap X_y}\rho|G|_{X_y}|^2h_yd\lambda_{n-m}.$$
    Here $\chi_\varepsilon(t)=\varepsilon^{-2m}\chi(t/\varepsilon)$ for $0\leq\chi\in C^\infty_c(\mathbb{C}^m)$ satisfying $\int_{\mathbb{C}^m}\chi d\lambda_m=1$ and $\rho\in C^\infty_c(U_2)$.
    Then by polarization, for any $F\in\mathcal{I}(h)$,
    $$\lim_{\varepsilon\rightarrow0}\int_{U_2}\chi_\varepsilon(t)\rho F\bar{G}hd\lambda_n=\int_{U_2\cap X_y}\rho F|_{X_y}\overline{G|_{X_y}}h_yd\lambda_{n-m}.$$

    By the construction and Theorem \ref{thm:harmonic representative in Qing-Zhou}, for $1\leq j\leq m$,
    $$\widetilde{u}=\frac{c_{n-q}}{q!}\omega^q\wedge\sigma_u\wedge f^*dt\in\mathcal{H}^{n,q}(X_U,L,h)
    \quad\text{and}\quad (f^*d\bar{t}_j)^*_\omega\widetilde{u}=0.$$
    Let $\zeta$ be a smooth $L_y\otimes\mathcal{I}(h_y)$-valued $(n-m,q-1)$-form on $X_y$. 
    By the restriction condition 
    $$\mathcal{I}(h)\cdot\mathcal{O}_{X_y}=\mathcal{I}(h_y)$$
    and a partition of unity, there is a smooth compactly supported $L\otimes\mathcal{I}(h)$-valued $(n-m,q-1)$-form $\widetilde\zeta$ on $X_U$ such that $\widetilde{\zeta}|_{X_y}=\zeta$.
    Put $\theta=f^*dt_1\wedge\cdots\wedge f^*dt_m$. 
    Since $\bar\partial f^*\chi_\varepsilon$ is a linear combination of $f^*d\bar{t}_j$, we obtain
    \begin{align*}
        0=\llangle \widetilde{u},\bar\partial(f^*\chi_\varepsilon\,\widetilde{\zeta}\wedge\theta)\rrangle_{h,\omega}=\int_{X_U}f^*\chi_\varepsilon\langle \widetilde{u},\bar\partial\widetilde{\zeta}\wedge\theta \rangle_{h,\omega}dV_\omega.
    \end{align*}

    Let $h_j$ be the horizontal lift of $\partial/\partial t_j$. 
    We have $\omega=\omega_H+\omega_V$ where $\omega_V|_{X_y}=\omega_y$ and
    $$\omega_H:=\sqrt{-1}\sum_{i,j=1}^mc_{i\bar{j}}f^*dt_i\wedge f^*d\bar{t}_j, \quad c_{i\bar{j}}=\langle h_i,h_j \rangle_\omega.$$
    We have $|\theta|^{-2}_\omega=\det(c_{i\bar{j}})$.
    By $(f^*d\bar{t}_j)^*_\omega\widetilde{u}=0$, we may write locally $\widetilde{u}=u_V\wedge\theta$ where $u_V$ is a vertical $(n-m,q)$-form.
    Actually, we have $u_V|_{X_y}=\frac{c_{n-q}}{q!}\omega_y^q\wedge\sigma_u|_{X_y}$.
    Set $\bar\partial\widetilde{\zeta}\wedge\theta=\zeta_1\wedge\theta+\sum_{j=1}^mf^*d\bar{t}_j\wedge\zeta_{2,j}\wedge\theta$, where $\zeta_1$ is a vertical $(n-m,q)$-form.
    Then $\zeta_1|_{X_y}=(\bar\partial\widetilde{\zeta})|_{X_y}=\bar\partial\zeta$.
    A direct computation therefore gives
    \begin{align*}
        \langle \widetilde{u},\bar\partial\widetilde{\zeta}\wedge\theta \rangle_{h,\omega}\big|_{X_y}=\frac{1}{\det(c_{i\bar{j}})|_{X_y}}\langle u_V|_{X_y},\zeta_1|_{X_y} \rangle_{h_y,\omega_V|_{X_y}}
        =\frac{1}{\det(c_{i\bar{j}})|_{X_y}}\langle \frac{c_{n-q}}{q!}\omega_y^q\wedge\sigma_u|_{X_y},\bar\partial\zeta \rangle_{h_y,\omega_y}.
    \end{align*}
    Moreover, since 
    $dV_\omega=\frac{\omega_V^{n-m}}{(n-m)!}\wedge\frac{\omega_H^m}{m!}=\det(c_{i\bar{j}})\frac{\omega_V^{n-m}}{(n-m)!}\wedge f^*dV_t=2^m\det(c_{i\bar{j}})dV_{\omega|_{X_t}}d\lambda_m(t)$, 
    by a partition of unity, we obtain
    \begin{align*}
        0&=\lim_{\varepsilon\rightarrow0}\int_{X_U}f^*\chi_\varepsilon\langle \widetilde{u},\bar\partial\widetilde{\zeta}\wedge\theta \rangle_{h,\omega}dV_\omega     \\
        &=2^m\int_{X_y}\det(c_{i\bar{j}})|_{X_y}\langle \widetilde{u},\bar\partial\widetilde{\zeta}\wedge\theta \rangle_{h,\omega}\big|_{X_y}dV_{\omega_y}  \\
        &=2^m\llangle \frac{c_{n-q}}{q!}\omega_y^q\wedge\sigma_u|_{X_y},\bar\partial\zeta \rrangle_{h_y,\omega_y}.
    \end{align*}
    Hence $\frac{c_{n-q}}{q!}\omega_y^q\wedge\sigma_u|_{X_y}$ is harmonic on $X_y$ by Lemma \ref{lemma:test harmonicity by smooth form}.

\end{proof}

\subsection{Singular Hermitian metrics and positivity on vector bundles and torsion free coherent analytic sheaves}

\begin{definition}[\cite{BP08,Rau15}] \label{def:singular metric}
    Let $Y$ be a complex manifold and $E$ a vector bundle over $Y$. 
    A {\bf singular Hermitian metric} on $E$ is a measurable function $h$ that associates to every point $y\in Y$ a singular Hermitian inner product
    $|\cdot|_{h,y}:E_y\rightarrow[0,+\infty]$ on the complex vector space $E_y$ such that $h$ is finite and positive definite almost everywhere.
    
    For a torsion free coherent analytic sheaf $\mathcal{E}$, let $Y_{\mathcal{E}}$ denote the maximum analytic Zariski open subset such that $\mathcal{E}$ is locally free on $Y_{\mathcal{E}}$.
    A {\bf singular Hermitian metric} on $\mathcal{E}$ is a singular Hermitian metric of the vector bundle $\mathcal{E}|_{Y_\mathcal{E}}$.
\end{definition}
\begin{definition}[\cite{BP08,PT18,Rau15}] \label{def:Griffiths semi-positive}
    Let $Y$ be a complex manifold and $E$ a vector bundle over $Y$. 
    Let $h$ be a singular Hermitian metric on $E$. We say that 
    \begin{enumerate}
        \item[$(1)$] $h$ is {\bf singular Griffiths semi-negative}, if for any open subset $U\subset Y$ and for any local section $u\in H^0(U,E)$, 
        $\log|u|^2_h$ is a plurisubharmonic function.
        \item[$(2)$] $h$ is a.e. singular Griffiths semi-negative, if for any open subset $U\subset Y$ and for any local section $u\in H^0(U,E)$, 
        there exists a psh function $\psi$ on $U$ such that $\psi=\log|u|^2_h$ almost everywhere on $U$.
        \item[$(3)$] $h$ is {\bf singular Griffiths semi-positive}, if $(E^\ast,h^\ast)$ is semi-negative.
        Here $h^*$ is defined by 
        $$|\lambda|_{h^*_y}:=\sup\{|\lambda(u)|~|~u\in E_y,|u|_{h_y}\leq 1\}
        =\sup\{|\langle u,\lambda\rangle_{\textup{pair}}|~|~u\in E_y,|u|_{h_y}\leq 1\}.$$
    \end{enumerate} 
    For a torsion free sheaf $\mathcal{E}$, a singular Hermitian metric on $\mathcal{E}$ is called {\bf singular Griffiths semi-positive} (resp. semi-negative) 
    if it is singular Griffiths semi-positive (resp. semi-negative) on $\mathcal{E}|_{Y_\mathcal{E}}$.
\end{definition}

We need the following results on almost everywhere singular Griffiths semi-negative metrics and plurisubharmonic functions.
\begin{lemma}[{\cite[Lemma A.2]{IMW24}} (cf. \cite{PT18})] \label{lemma:a.e. Griffiths positive}
    Let $Y$ be a complex manifold, $E\rightarrow Y$ be a holomorphic vector bundle on $Y$ and $h$ be an a.e. singular Griffiths semi-negative Hermitian metric
    on $E$. 
    Then, there exists a singular Griffiths semi-negative Hermitian metric $\widetilde{h}$ on $E$ satisfying $\widetilde{h}=h$ almost everywhere.
\end{lemma}
\begin{lemma}[{\cite[Proposition~2.4]{Tak24}}] \label{lemma:extend singular metric}
    Let $Y$ be a complex manifold and $E\rightarrow Y$ a holomorphic vector bundle on $Y$.
    Let $Y^0\subset Y$ be a non-empty analytic Zariski open subset.
    Suppose that $E|_{Y^0}$ admits a singular Hermitian metric $h^0$ with singular Griffiths semi-negative curvature.
    Suppose further that for any open subset $U\subset Y$ and any $u\in H^0(U,E)$, the psh function $\log|u|^2_{h^0}$ on $U\cap Y^0$ extends to a psh function on $U$.
    Then $h^0$ extends uniquely to a singular Hermitian metric on $E$ with singular Griffiths semi-negative curvature.
\end{lemma}

\begin{lemma}[{\cite[Lemma 5.1]{LXZ26}}] \label{lemma:a.e. psh}
    Let $\varphi$ be an upper semi-continuous function on $U\subset\mathbb{C}^m$ such that $\varphi>-\infty$ almost everywhere.
    Assume that there exists a set $Z\subset U$ with zero
    measure such that 
    $$\varphi(z_0)\leq\frac{1}{\Vol(Q)}\int_{z_0+Q}\varphi d\lambda_m$$
    for any $z_0\in U\setminus Z$ and any holomorphic ellipsoid $Q$ with $z_0+Q\Subset U$. 
    Then there exists a plurisubharmonic function $\widetilde{\varphi}$ on $U$ such that $\widetilde{\varphi}=\varphi$ on $U\setminus Z$.
\end{lemma}

The optimal $L^2$ extension \cite{GZ15-b} is found to have a geometric property in \cite{GZ15-b,GZ17} which is called minimal extension property in \cite{HPS18}.
\begin{definition}[{\cite{GZ17}, \cite{HPS18}}] \label{def:MEP}
    Let $Y$ be a complex manifold of dimension $m$.
    A singular Hermitian metric $h$ on a torsion free sheaf $\mathcal{E}$ on $Y$ has the {\bf minimal extension property}, 
    if there exists a nowhere dense closed analytic subset $Z\subset Y$ with the following two properties:
    \begin{enumerate}
        \item[$(1)$] $\mathcal{E}$ is locally free on $Y\setminus Z$.
        \item[$(2)$] For every embedding $\imath:\mathbb{B}^m\rightarrow Y$ of the open unit ball with $y=\imath(0)\in Y\setminus Z$, 
        and every vector $v\in\mathcal{E}_y$ with $|v|_{h_y}=1$, there is a section $u\in H^0(\mathbb{B}^m,\imath^*\mathcal{E})$ such that
        $$u(0)=v\quad\text{and}\quad \int_{\mathbb{B}^m}|u|^2_{\imath^*h}d\lambda_m\leq \Vol(\mathbb{B}^m)=\frac{\pi^m}{m!},$$
        where $d\lambda_m$ is the standard Lebesgue measure in $\mathbb{C}^m$.
    \end{enumerate}
\end{definition}

Based on the equivalent characterization of Nakano semi-positivity for smooth metrics by optimal $L^2$ estimate obtained by Deng-Ning-Wang-Zhou \cite{DNWZ23},
Inayama-Matsumura-Watanabe adopted the following definition of singular Nakano semi-positivity in \cite{IMW24}.
\begin{definition}[\cite{DNWZ23,IMW24}] \label{def:Nakano positivity}
    Let $E$ be a vector bundle on a complex manifold $Y$ of dimension $m$.
    Consider a singular Hermitian metric $h$ on $E$ with $h^*$ being upper semi-continuous 
    (i.e., the function $|\lambda|^2_{h^*}$ is upper semi-continuous for any local section $\lambda$ of $E^*$).
    
    We say that $(E,h)$ is {\bf singular Nakano semi-positive} if for any data consisting of:
    \begin{itemize}
        \item[$\bullet$] a Stein coordinate domain $U\subset Y$ admitting a trivialization $E|_U\cong U\times\mathbb{C}^{\rk E}$,
        \item[$\bullet$] a K\"ahler form $\omega_U$ on $U$,
        \item[$\bullet$] a smooth psh function $\psi$ on $U$ with $\ddbar\psi>0$,
        \item[$\bullet$] a positive integer $p$ with $1\leq p \leq m$,
        \item[$\bullet$] a $\bar\partial$-closed $g\in L^{m,p}_{(2)}(U,E)_{he^{-\psi},\omega_U}$ satisfying
        $$\int_U\langle B_{\omega_U,\psi}^{-1}g,g \rangle_{h,\omega_U}e^{-\psi}dV_{\omega_U}<+\infty,$$
        where $B_{\omega_U,\psi}:=[\ddbar\psi\otimes\Id_E,\Lambda_{\omega_U}]$,
    \end{itemize}
    there exists $u\in L^{m,p-1}_{(2)}(U,E)_{he^{-\psi},\omega_U}$ such that
    $\bar\partial u=g$ and 
    $$\int_U|u|^2_{h,\omega_U}e^{-\psi}dV_{\omega_U}\leq \int_U\langle B_{\omega_U,\psi}^{-1}g,g \rangle_{h,\omega_U}e^{-\psi}dV_{\omega_U}.$$
    Let $\mathcal{E}$ be a torsion free sheaf on $Y$ and $h$ a singular metric on $\mathcal{E}$.
    We say that $(\mathcal{E},h)$ is singular Nakano semi-positive if $(\mathcal{E}|_{Y_\mathcal{E}},h)$ is singular Nakano semi-positive.
\end{definition}

\vspace{20pt}

\section{Optimal extension of cohomology classes} \label{Section:Optimal extension}

In this section, we prove Theorem \ref{MainThm1: Optimal extension} by techniques in \cite{ZZ22}.
We first use \cite[Section~4]{ZZ22} to find a global closed representative.
This removes the term involving $\bar\partial\widetilde{f}$ from the estimate in \cite[Section~5]{ZZ22}.
We will only give the proof when $\alpha\in(0,+\infty)$. The proof for the case $\alpha=+\infty$ is almost the same.
\subsection{Construction of a smooth closed representation $\widetilde{f}$ of $f$}
\label{subsection:Construction of a smooth closed representation}

\begin{lemma} \label{lemma sec 3:construction of a smooth closed representation}
    Under the hypotheses of Theorem \ref{MainThm1: Optimal extension}, let $\widehat{f}$ be a smooth representation of $f$ satisfying $M_\psi^q(\widehat{f})<+\infty$.
    There exists $\widetilde{f}\in\Gamma(X,\mathscr{E}^{0,q}\otimes K_X\otimes L\otimes\mathcal{I}(h))$ such that 
    $$\bar\partial\widetilde{f}=0,\quad \widetilde{f}-\widehat{f}\in\Gamma(X,\mathscr{E}^{0,q}\otimes K_X\otimes L\otimes\mathcal{I}(he^{-\psi})), \quad\text{and}\quad M_\psi^q(\widetilde{f})=M_\psi^q(\widehat{f}).$$
\end{lemma}
\begin{proof}
    By \cite[Theorem~1.1]{ZZ22}, the morphism
    $$p_X:H^q(X,K_X\otimes L\otimes\mathcal{I}(h))\rightarrow H^q(X,K_X\otimes L\otimes\mathcal{I}(h)/\mathcal{I}(he^{-\psi}))$$
    is surjective. 
    By Lemma \ref{lemma:compute group by smooth forms},
    there is  $\widetilde{f}_0\in\Gamma(X,\mathscr{E}^{0,q}\otimes K_X\otimes L\otimes\mathcal{I}(h))$ 
    with $\bar\partial\widetilde{f}_0=0$ such that $p_X([\widetilde{f}_0])=f=[p(\widehat{f})]$.
    For $q=0$, we take $\widetilde{f}=\widetilde{f}_0$.
    For $q\geq 1$, there exists $$u\in\Gamma(X,\mathscr{E}^{0,q-1}\otimes K_X\otimes L\otimes\mathcal{I}(h)/\mathcal{I}(he^{-\psi}))$$ such that
    $p(\widetilde{f}_0)-p(\widehat{f})=\bar\partial u$.
    Let $\mathfrak{U}=\{U_i\}_{i\in I}$ be a locally finite Stein covering of $X$. 
    There exists a family of $(n,q-1)$-forms
    $$u_i\in\Gamma(U_i,\mathscr{E}^{0,q-1}\otimes K_X\otimes L\otimes\mathcal{I}(h))$$
    such that $u$ is the image of $\{u_i\}_{i\in I}$ under the natural morphisms
    $$p:\Gamma(U_i,\mathscr{E}^{0,q-1}\otimes K_X\otimes L\otimes\mathcal{I}(h))\longrightarrow
    \Gamma(U_i,\mathscr{E}^{0,q-1}\otimes K_X\otimes L\otimes\mathcal{I}(h)/\mathcal{I}(he^{-\psi})),$$
    that is, $p(u_i)=u|_{U_i}$.
    Let $\{\xi_i\}_{i\in I}$ be a partition of unity subordinate to $\mathfrak{U}$, and let
    $$\widetilde{u}:=\sum\limits_{i\in I}\xi_iu_i.$$
    Then $\widetilde{u}$ is smooth on $X$, and $p(\widetilde{u})=u$.
    Define 
    $\widetilde{f}:=\widetilde{f}_0-\bar\partial\widetilde{u}.$
    Then 
    $$\bar\partial\widetilde{f}=0 \quad\text{and}\quad
    \widetilde{f}-\widehat{f}\in\Gamma(X,\mathscr{E}^{0,q}\otimes K_X\otimes L\otimes\mathcal{I}(he^{-\psi})).$$
    Therefore, $\widetilde{f}-\widehat{f}$ is locally square integrable for $he^{-\psi}$. 
    The dominated convergence theorem implies that for any compact subset $K\Subset X$, 
    $$\lim_{t\rightarrow-\infty} \int_{K\cap\{t<\psi<t+1\}}
    |\widetilde{f}-\widehat{f}|^2_{h,\omega}e^{-\psi} dV_\omega=0.$$
    Since 
    \begin{align*}
        \bigg|\left(\int_{K\cap\{t<\psi<t+1\}}
        |\widetilde{f}|^2_{h,\omega}e^{-\psi} dV_\omega\right)^{1/2}
        &-\left(\int_{K\cap\{t<\psi<t+1\}}|\widehat{f}|^2_{h,\omega}e^{-\psi} dV_\omega\right)^{1/2}\bigg|   \\
        &\leq\left(\int_{K\cap\{t<\psi<t+1\}}
        |\widetilde{f}-\widehat{f}|^2_{h,\omega}e^{-\psi} dV_\omega\right)^{1/2},         
    \end{align*}
    we obtain 
    $$M^q_\psi(\widetilde{f})=\sup_{K\Subset X}\varlimsup_{t\rightarrow-\infty}\int_{K\cap\{t<\psi<t+1\}}
    |\widetilde{f}|^2_{h,\omega}e^{-\psi} dV_\omega=M^q_\psi(\widehat{f})<+\infty.$$

\end{proof}

Let $\Psi$ be a smooth psh exhaustion function on $X$.
We may assume that $$X_k:=\{x\in X:\,\Psi(x)<k\}\neq\emptyset \quad\text{for }k\geq3.$$
Let $h_0$ be any fixed smooth metric of $L$ on $X$. 
Then $h=h_0e^{-\phi}$ for some global function $\phi$ on $X$, which is quasi-psh by the assumption. 
Then we have
$$\int_{X_k}|\widetilde{f}|^2_{h_0,\omega}e^{-\phi}dV_{X,\omega}<+\infty \quad\text{and}\quad\bar\partial\widetilde{f}=0.$$

The following $L^2$ theory arguments in Sections \ref{subsection:Approximation of singular weights}--\ref{subsection:solving d-bar globally} are similar to those in \cite[Section~4 and Section~5]{ZZ22}. 
We show the details here for the reader's convenience and completeness.

\subsection{Approximation of singular weights} \label{subsection:Approximation of singular weights}
For $\alpha<+\infty$, put $\alpha'=\alpha$. 
For $\alpha=+\infty$, choose $\alpha'>0$ which will be determined in Section \ref{subsection:Construction of additional weights and twist factors}.
By the assumptions in Theorem \ref{MainThm1: Optimal extension}, the following two inequalities hold on $X_{k+1}$:
\begin{align*}
    \ddbar\phi+\ddbar\psi&\geq-i\Theta_{L,h_0},    \\
    \ddbar\phi+(1+\alpha')\ddbar\psi&\geq-i\Theta_{L,h_0}.
\end{align*}
Then $\phi+\psi$ and $\phi+(1+\alpha')\psi$ are equal to quasi-psh functions on $X_{k+1}$ almost everywhere. 
Without loss of generality, we may assume that they are quasi-psh on $X_{k+1}$.

\begin{lemma}[{\cite[Section~4.2]{ZZ22}}] \label{lemma sec 3:approximate singular weight}
    There are positive numbers $\delta_\rho\rightarrow0$, analytic subsets $\Sigma_\rho$ in a neighborhood of $\overline{X_k}$, and two families of upper semi-continuous functions $\{\phi_\rho\}$ and $\{\psi_\rho\}$, $\rho\in(0,\rho_1)$ for some positive number $\rho_1$, defined on a neighborhood of $\overline{X_k}$ satisfying the following properties.
    \begin{enumerate}
        \item[$(1)$]
        $\phi_\rho$ and $\psi_\rho$ are smooth on $\overline{X_k}\setminus\Sigma_\rho$, $\lim_{\rho\rightarrow 0}\phi_\rho=\phi$, and $\lim_{\rho\rightarrow 0}\psi_\rho=\psi$ on $\overline{X_k}$ almost everywhere,
        \item[$(2)$]
        $\phi_\rho+\psi_\rho$ is quasi-psh on a neighborhood of $\overline{X_k}$ up to its values on $\Sigma_\rho$, increases with respect to
        $\rho$, and converges to $\phi+\psi$ almost everywhere on $\overline{X_k}$ as $\rho$ tends to zero,
        \item[$(3)$]
        $\phi_\rho\geq\phi$ on $X_k$, $\psi_\rho\leq\sup_{X_{k+1}}\psi$ on $X_k$, and $\bar\partial\psi_\rho\in L^1$ on $X_k$,
        \item[$(4)$]
        $i\Theta_{L,h_0}+\ddbar\phi_\rho+\ddbar\psi_\rho
        \geq-2\delta_\rho\omega$ on $X_k$,
        \item[$(5)$]
        $i\Theta_{L,h_0}+\ddbar\phi_\rho+(1+\alpha')\ddbar\psi_\rho
        \geq-2\delta_\rho\omega$ on $X_k$.
    \end{enumerate}
\end{lemma}
\begin{proof}
    It is easy to see that there exists a continuous nonnegative $(1,1)$-form $\varpi$ on $X$ such that
    $$\bigg(\frac{\sqrt{-1}}{2\pi}\Theta_{T_X}+\varpi\otimes \mathrm{Id}_{T_X}\bigg)
    (\kappa_1\otimes \kappa_2,\kappa_1\otimes \kappa_2)\geq0\quad
    (\forall\kappa_1,\kappa_2\in T_X)$$
    on a neighborhood of $\overline{X_k}$.
    Applying \cite[Lemma~3.9]{ZZ22} to the case $\varphi_1:=\phi$, $\varphi_2:=\psi$, $\gamma_1=\gamma_2:=-i\Theta_{L,h_0}$ and $\Omega:=X_k$, 
    we obtain positive numbers $\delta_\rho$ and two families of upper semi-continuous functions $\{\phi_{\varsigma,\rho}\}$ and $\{\psi_{\varsigma,\rho}\}$, $\varsigma\in(0,+\infty)$ and $\rho\in(0,\rho_1)$ for some positive number $\rho_1$, defined on a neighborhood of $\overline{X_k}$ satisfying the conclusion of \cite[Lemma~3.9]{ZZ22}.

    For a fixed positive integer $n_1$ satisfying $n_1\omega\geq\varpi$ on $\overline{X_k}$, put $\varsigma_\rho:=\frac{\delta_\rho}{n_1\pi}$.
    Denote $\phi_{\varsigma_\rho,\rho}$, $\psi_{\varsigma_\rho,\rho}$ and $\Sigma_{\varsigma_\rho}$ by $\phi_\rho$, $\psi_\rho$ and $\Sigma_\rho$, respectively.
    Then we obtain the required assertions.
    
\end{proof}

\subsection{Construction of additional weights and twist factors} \label{subsection:Construction of additional weights and twist factors}

Let $\varrho:\mathbb{R}\rightarrow[0,+\infty)$ be
the smooth function defined by
\begin{equation*}
    \varrho(t)=\left\{
    \begin{aligned}
        &\bigl(\int_{-1}^1
        e^{\frac{1}{t^2-1}}dt\bigr)^{-1}e^{\frac{1}{t^2-1}} \quad&\text{if}\quad|t|<1     \\
        &0 \quad&\text{if}\quad|t|\geq1.
    \end{aligned}\right.
\end{equation*}
For $\varepsilon\in(0,\frac{1}{4})$, put $\varrho_\varepsilon(t)=\frac{4}{\varepsilon}\varrho(\frac{4}{\varepsilon}t)$.
Then $\supp\varrho_\varepsilon\subset[-\frac{1}{4}\varepsilon,\frac{1}{4}\varepsilon]$ and
$\int_{-\infty}^{+\infty}\varrho_\varepsilon(t)dt=1$.

Let $\{\sigma_{\varepsilon,t}\}_{\varepsilon\in(0,\frac{1}{4}),t\in(-\infty,-1)}$ be the family of functions on $\mathbb{R}$ defined by 
\begin{align*}
    \sigma_{\varepsilon,t}(s)&=\int_{-\infty}^s\bigg(\int_{-\infty}^{t_2}\frac{1}{1-2\varepsilon}(\mathbb{I}_{(t+\varepsilon,t+1-\varepsilon)}
    \ast\varrho_\varepsilon)(t_1)dt_1\bigg)dt_2\\
    &-\int_{-\infty}^0\bigg(\int_{-\infty}^{t_2}\frac{1}{1-2\varepsilon}(\mathbb{I}_{(t+\varepsilon,t+1-\varepsilon)}
    \ast\varrho_\varepsilon)(t_1)dt_1\bigg)dt_2,
\end{align*}
where $\mathbb{I}_{(t+\varepsilon,t+1-\varepsilon)}$ is the characteristic function associated to $(t+\varepsilon,t+1-\varepsilon)$, and $\ast$ denotes the convolution on $\mathbb{R}$.
Then we have
$$\sigma_{\varepsilon,t}'(s)=\int_{-\infty}^s\frac{1}{1-2\varepsilon}(\mathbb{I}_{(t+\varepsilon,t+1-\varepsilon)}\ast\varrho_\varepsilon)(t_1)dt_1
\quad\text{and}\quad \sigma_{\varepsilon,t}''=\frac{1}{1-2\varepsilon}\mathbb{I}_{(t+\varepsilon,t+1-\varepsilon)}\ast\varrho_\varepsilon.$$
Hence for any fixed $\varepsilon$ and $t$, $\sigma_{\varepsilon,t}$ is a smooth increasing convex function,
$\sigma_{\varepsilon,t}(0)=0$, $0\leq\sigma_{\varepsilon,t}'\leq1$,
$0\leq\sigma_{\varepsilon,t}''\leq\frac{1}{1-2\varepsilon}$, $\sigma_{\varepsilon,t}'=0$ on $(-\infty,t+\frac{3}{4}\varepsilon]$, 
and $\sigma_{\varepsilon,t}'=1$ on $[t+1-\frac{3}{4}\varepsilon,+\infty)$. 
In particular,
\begin{equation*}
    \sigma_{\varepsilon,t}(s)=\left\{
    \begin{aligned}
        &a_{\varepsilon,t}\geq t \quad&\text{if}\quad s\leq t    \\
        &s \quad&\text{if}\quad s\geq t+1,
    \end{aligned}\right.
\end{equation*}
where $a_{\varepsilon,t}$ is a constant depending only on $\varepsilon$ and $t$.

Since $\sup_\Omega\psi<\alpha_0$ for any $\Omega\Subset X$ by assumption, we have
$\alpha_k:=\sup_{\overline{X_{k+1}}}\psi<\alpha_0$.
Then it follows from Lemma \ref{lemma sec 3:approximate singular weight} (3) that
$$\sup_{\overline{X_k}}\psi_\rho\leq\alpha_k,\quad\forall\rho\in(0,\rho_1).$$

Let $t_0:=\min\{\sup_{\overline{X_3}}\psi-1,-1\}$. Then for any $\varepsilon\in(0,\frac{1}{4})$, any $t\in(-\infty,t_0)$ and any $\rho\in(0,\rho_1)$, we have
\begin{equation}\label{equation:sigma psi}
    t\leq\sigma_{\varepsilon,t}(\psi_\rho)\leq\sigma_{\varepsilon,t}(\alpha_k)=\alpha_k\quad\text{on}\quad\overline{X_k}.
\end{equation}

Let $\zeta$ and $\chi$ be the solution to the following system of ODEs defined on $(-\infty,\alpha_0)$:
\begin{equation}\label{equation:ODEs}
    \left\{
    \begin{aligned}
        &\chi(t)\zeta'(t)-\chi'(t)=1, \\
        &\left(\chi(t)+\frac{\big(\chi'(t)\big)^2}{\chi(t)\zeta''(t)-\chi''(t)}\right)e^{\zeta(t)}=
        \left(\frac{1}{\alpha R(\alpha_0)}+C_R\right)R(t),
    \end{aligned}\right.
\end{equation}
where $\zeta$ and $\chi$ are smooth on $(-\infty,\alpha_0)$, $\inf_{t<\alpha_0}\zeta(t)=0$, $\inf_{t<\alpha_0}\chi(t)\geq\frac{1}{\alpha}$ when $\alpha<+\infty$,
$\zeta'>0$ and $\chi'<0$ on $(-\infty,\alpha_0)$. 
The calculation in \cite{GZ15-b} or \cite{ZZ18} gives the following solution of the system of ODEs
\begin{equation}
    \left\{
    \begin{aligned}
        &\zeta(t)=\log\left(\frac{1}{\alpha R(\alpha_0)}+C_R\bigg)-\log\bigg(\frac{1}{\alpha R(\alpha_0)}+\int_t^{\alpha_0}\frac{dt_1}{R(t_1)}\right), \\
        &\chi(t)=\frac{\int_t^{\alpha_0}\big(\frac{1}{\alpha R(\alpha_0)}+\int_{t_2}^{\alpha_0}\frac{dt_1}{R(t_1)}\big)dt_2+\frac{1}{\alpha^2R(\alpha_0)}}
        {\frac{1}{\alpha R(\alpha_0)}+\int_t^{\alpha_0}\frac{dt_1}{R(t_1)}}.
    \end{aligned}\right.
\end{equation}
If $\alpha=+\infty$, we now fix $\alpha'$ in Section \ref{subsection:Approximation of singular weights} such that $\alpha'\chi(\alpha_k)\geq 1$. 
Then we also have $\chi\geq 1/\alpha'$ on $(-\infty,\alpha_k]$.

Let $h_{\varepsilon,t,\rho}$ be the new metric on the line bundle $L$ over $X_k\setminus\Sigma_\rho$ defined by
$$h_{\varepsilon,t,\rho}:=
h_0e^{-\phi_\rho-\psi_\rho-\zeta(\sigma_{\varepsilon,t}(\psi_\rho))}.$$

Let $\tau_{\varepsilon,t,\rho}:=\chi(\sigma_{\varepsilon,t}(\psi_\rho))$ and
$A_{\varepsilon,t,\rho}:=
\frac{(\chi'(\sigma_{\varepsilon,t}(\psi_\rho)))^2}
{\chi(\sigma_{\varepsilon,t}(\psi_\rho))\zeta''(\sigma_{\varepsilon,t}(\psi_\rho))-\chi''(\sigma_{\varepsilon,t}(\psi_\rho))}$. 
Set
$\mathrm{B}_{\varepsilon,t,\rho} =[\Theta_{\varepsilon,t,\rho},\,\Lambda]$ on $X_k\setminus\Sigma_\rho$, 
where
$$\Theta_{\varepsilon,t,\rho}:=\tau_{\varepsilon,t,\rho}\sqrt{-1}\Theta_{L,h_{\varepsilon,t,\rho}}
-\sqrt{-1}\partial\bar\partial\tau_{\varepsilon,t,\rho}
-\sqrt{-1}\frac{\partial\tau_{\varepsilon,t,\rho}\wedge\bar\partial\tau_{\varepsilon,t,\rho}}{A_{\varepsilon,t,\rho}}.$$

It follows from \eqref{equation:ODEs} that
\begin{align*}
    \Theta_{\varepsilon,t,\rho}\big|_{X_k\setminus\Sigma_\rho}
    =&\,\chi(\sigma_{\varepsilon,t}(\psi_\rho))\big(\sqrt{-1}\Theta_{L,h_0}
    +\sqrt{-1}\partial\bar\partial
    \phi_\rho+\sqrt{-1}\partial\bar\partial\psi_\rho\big)\\
    &+\big(\chi(\sigma_{\varepsilon,t}(\psi_\rho))
    \zeta'(\sigma_{\varepsilon,t}(\psi_\rho))
    -\chi'(\sigma_{\varepsilon,t}(\psi_\rho))\big)
    \sqrt{-1}\partial\bar\partial\sigma_{\varepsilon,t}(\psi_\rho)\\
    =&\,\chi(\sigma_{\varepsilon,t}(\psi_\rho))\big(\sqrt{-1}\Theta_{L,h_0}
    +\sqrt{-1}\partial\bar\partial
    \phi_\rho+\sqrt{-1}\partial\bar\partial\psi_\rho\big)+\sqrt{-1}\partial\bar\partial
    (\sigma_{\varepsilon,t}(\psi_\rho))\\
    =&\,\chi(\sigma_{\varepsilon,t}(\psi_\rho))\big(\sqrt{-1}\Theta_{L,h_0}
    +\sqrt{-1}\partial\bar\partial
    \phi_\rho+\sqrt{-1}\partial\bar\partial\psi_\rho\big)\\
    &+\sigma_{\varepsilon,t}'(\psi_\rho)\sqrt{-1}\partial\bar\partial\psi_\rho
    +\sigma_{\varepsilon,t}''(\psi_\rho)\sqrt{-1}\partial\psi_\rho\wedge
    \bar\partial\psi_\rho.
\end{align*}
Since $0\leq\sigma_{\varepsilon,t}'\leq1$ on $\mathbb{R}$ and $\chi(s)\geq\chi(\alpha_k)\geq1/\alpha'$ for $s\leq\alpha_k$, $\sigma_{\varepsilon,t}(\psi_\rho)\leq\alpha_k$,
by Lemma \ref{lemma sec 3:approximate singular weight} (4)(5), we have
\begin{align*}
    &\chi(\sigma_{\varepsilon,t}(\psi_\rho))\big(\sqrt{-1}\Theta_{L,h_0}
    +\sqrt{-1}\partial\bar\partial
    \phi_\rho+\sqrt{-1}\partial\bar\partial\psi_\rho\big)
    +\sigma_{\varepsilon,t}'(\psi_\rho)\sqrt{-1}\partial\bar\partial\psi_\rho\\
    =&\,\chi(\sigma_{\varepsilon,t}(\psi_\rho))\big(\sqrt{-1}\Theta_{L,h_0}
    +\sqrt{-1}\partial\bar\partial
    \phi_\rho+\sqrt{-1}\partial\bar\partial\psi_\rho+2\delta_\rho\omega\big)
    -2\chi(\sigma_{\varepsilon,t}(\psi_\rho))\delta_\rho\omega\\
    &+\frac{\sigma_{\varepsilon,t}'(\psi_\rho)}{\alpha'}\cdot\alpha'\sqrt{-1}\partial\bar\partial\psi_\rho\\
    \geq&\,\frac{\sigma_{\varepsilon,t}'(\psi_\rho)}{\alpha'}
    \bigg(\sqrt{-1}\Theta_{L,h_0}
    +\sqrt{-1}\partial\bar\partial
    \phi_\rho+\sqrt{-1}\partial\bar\partial\psi_\rho+2\delta_\rho\omega+\alpha'\sqrt{-1}\partial\bar\partial\psi_\rho\bigg)-2\chi(\sigma_{\varepsilon,t}(\psi_\rho))\delta_\rho\omega\\
    \geq&\,-2\chi(\sigma_{\varepsilon,t}(\psi_\rho))\delta_\rho\omega
\end{align*}
on $X_k\setminus\Sigma_\rho$. 
This shows that 
\begin{equation}\label{equation:twisted curvature}
    \Theta_{\varepsilon,t,\rho}\big|_{X_k\setminus\Sigma_\rho}\geq
    \sigma_{\varepsilon,t}''(\psi_\rho)\sqrt{-1}\partial\psi_\rho\wedge
    \bar\partial\psi_\rho-2\chi(\sigma_{\varepsilon,t}(\psi_\rho))\delta_\rho\omega.
\end{equation}

Choose an increasing family of positive numbers $\{\rho_t\}_{t\in(-\infty,t_0)}$ such that $\rho_t<\rho_1$ for any $t$ and $\lim_{t\rightarrow-\infty}\rho_t=0$.
Since $\chi$ is decreasing, we have
$\chi(\sigma_{\varepsilon,t}(\psi_\rho))\leq \chi(t)$
on $X_k$ by \eqref{equation:sigma psi}. 
Then for every $\rho\in(0,\rho_t]$, we have
$$\Theta_{\varepsilon,t,\rho}\big|_{X_k\setminus\Sigma_\rho}\geq\sigma_{\varepsilon,t}''(\psi_\rho)\sqrt{-1}\partial\psi_\rho\wedge\bar\partial\psi_\rho-2\chi(t)\delta_\rho\omega.$$
Hence
\begin{equation}\label{equation:operator B-estimate}
    \mathrm{B}_{\varepsilon,t,\rho}
    +2(q+1)\chi(t)\delta_\rho\mathrm{I}
    \geq[\sigma_{\varepsilon,t}''(\psi_\rho)\sqrt{-1}\partial\psi_\rho\wedge
    \bar\partial\psi_\rho,\,\Lambda]=\sigma_{\varepsilon,t}''(\psi_\rho)\mathrm{T}_{\bar\partial\psi_\rho}
    \mathrm{T}_{\bar\partial\psi_\rho}^*\geq0
\end{equation}
holds on $X_k\setminus\Sigma_\rho$ for any $\rho\in(0,\rho_t]$ as an operator on
$(n,q+1)$-forms, where $\mathrm{T}_{\bar\partial\psi_\rho}$ denotes the
operator $\bar\partial\psi_\rho\wedge\bullet$ and
$\mathrm{T}_{\bar\partial\psi_\rho}^*$ is its Hilbert adjoint operator.

\subsection{Solving $\bar\partial$ globally with $L^2$ estimates} \label{subsection:solving d-bar globally}

Define 
$g_{\varepsilon,t,\rho}=\bar\partial\big((1-\sigma_{\varepsilon,t}'(\psi_\rho))\widetilde{f}\big)$ on $X_k\setminus\Sigma_\rho$, 
where $\widetilde{f}$ is the smooth closed representation constructed in Lemma \ref{lemma sec 3:construction of a smooth closed representation}. 
Then $\bar\partial g_{\varepsilon,t,\rho}=0$ on $X_k\setminus\Sigma_\rho$ and
$$g_{\varepsilon,t,\rho}=-\sigma_{\varepsilon,t}''(\psi_\rho)\bar\partial\psi_\rho\wedge\widetilde{f}
+(1-\sigma_{\varepsilon,t}'(\psi_\rho))\bar\partial \widetilde{f}=-\sigma_{\varepsilon,t}''(\psi_\rho)\bar\partial\psi_\rho\wedge\widetilde{f}.$$
\begin{lemma}
    Fix $k\geq3$, $\varepsilon\in(0,1/4)$, and a sufficiently negative $t$.
    There exists an $L$-valued $(n,q)$-form $u_{k,\varepsilon,t}$ on $X_k$ such that
    $$u_{k,\varepsilon,t}\in L^{n,q}_{(2)}(X_k,L)_{he^{-\psi},\omega},\quad \bar\partial u_{k,\varepsilon,t}=
    \bar\partial\big((1-\sigma_{\varepsilon,t}'(\psi))
    \widetilde{f}\big),$$
    and
    \begin{equation*}
        \int_{X_k}\frac{|u_{k,\varepsilon,t}|^2
        _{h_0,\omega}e^{-\phi-\psi}dV_\omega}{\big(\frac{1}{\alpha R(\alpha_0)}+C_R\big)R(\sigma_{\varepsilon,t}(\psi))}
        \leq \frac{1}{1-2\varepsilon}\int_{X_k}|\widetilde{f}|^2_{h_0,\omega}
        e^{-\phi-\psi}\mathbb{I}_{\{t+\frac{3}{4}\varepsilon\leq\psi\leq t+1-\frac{3}{4}\varepsilon\}}dV_\omega.
    \end{equation*}
\end{lemma}
\begin{proof}
    Let $t$ be fixed and let $\{\rho_j\}_{j=2}^{+\infty}$ be a decreasing sequence of positive numbers such that $\rho_2<\rho_t$ and $\lim_{j\rightarrow+\infty}\rho_j=0$.
    For each $j\geq2$, there is a negative quasi-psh function $\eta_j$ on a neighborhood of $\overline{X_k}$, smooth on $\overline{X_k}\setminus\Sigma_{\rho_j}$ and with logarithmic poles along $\Sigma_{\rho_j}$, such that
    $$\alpha'\ddbar\eta_j\geq-2\delta_{\rho_j}\omega \quad\text{and}\quad \int_{X_k}|\eta_j|dV_\omega\leq 2^{-j}.$$
    Then $\lim_{j\rightarrow+\infty}\eta_j=0$ almost everywhere on $X_k$.
    Replace $\phi_{\rho_j}$, $\psi_{\rho_j}$ and $\delta_{\rho_j}$ by $\phi_{\rho_j}-\eta_j$, $\psi_{\rho_j}+\eta_j$ and $2\delta_{\rho_j}$, respectively. Then the preceding estimates still hold.
    
    Since $\sigma_{\varepsilon,t}''(\psi_{\rho_j})=0$ on a neighborhood of $\Sigma_{\rho_j}\cap\overline{X_k}$, we have
    $$g_{\varepsilon,t,\rho_j}\in L^{n,q+1}_{(2)}(X_k\setminus\Sigma_{\rho_j},L)_{h_{\varepsilon,t,\rho_j},\omega}.$$
    Since $\zeta\geq0$ and $\phi_{\rho_j}\geq\phi$ on $X_k$, the Cauchy-Schwarz inequality and \eqref{equation:operator B-estimate} imply that
    \begin{align*}
        C_{\rho_j}(t):=&\int_{X_k\setminus\Sigma_{\rho_j}}\langle
        (\mathrm{B}_{\varepsilon,t,\rho_j}+4(q+1)\chi(t)\delta_{\rho_j} \mathrm{I})^{-1}
        g_{\varepsilon,t,\rho_j},g_{\varepsilon,t,\rho_j}
        \rangle_{h_{\varepsilon,t,\rho_j},\omega}dV_\omega\\
        \leq&\,\int_{X_k}
        \sigma_{\varepsilon,t}''(\psi_{\rho_j})|\widetilde{f}|^2_{h_0,\omega}
        e^{-\phi_{\rho_j}-\psi_{\rho_j}}dV_\omega\\
        \leq&\,\frac{1}{1-2\varepsilon}\int_{X_k}
        |\widetilde{f}|^2_{h_0,\omega}
        e^{-\phi-\psi_{\rho_j}}\mathbb{I}_{\{t+\frac{3}{4}\varepsilon<\psi_{\rho_j}<t+1-\frac{3}{4}\varepsilon\}}dV_\omega
    \end{align*}
    for any $j\geq 2$, where $\mathbb{I}_{\{t+\frac{3}{4}\varepsilon<\psi_{\rho_j}<t+1-\frac{3}{4}\varepsilon\}}$ 
    is the characteristic function associated to the set $\{x\in X_k|\,t+\frac{3}{4}\varepsilon<\psi_{\rho_j}(x)<t+1-\frac{3}{4}\varepsilon\}$.

    Since $\lim_{j\rightarrow+\infty}\psi_{\rho_j}=\psi$ almost everywhere on $X_k$, it follows from Fatou's lemma that
    \begin{equation}\label{equation:estimate of C(t)}
        C(t):=\,\varlimsup_{j\rightarrow+\infty}C_{\rho_j}(t)\leq\,\frac{1}{1-2\varepsilon}\int_{X_k} |\widetilde{f}|^2_{h_0,\omega}
        e^{-\phi-\psi}\mathbb{I}_{\{t+\frac{3}{4}\varepsilon\leq\psi\leq t+1-\frac{3}{4}\varepsilon\}}dV_\omega.
    \end{equation}
    Hence
    \begin{equation}\label{equation:limit of C(t)}
        \varlimsup_{t\rightarrow-\infty}C(t)\leq\frac{1}{1-2\varepsilon}M_\psi^q(\widetilde{f}).
    \end{equation}

    Note that $X_k\setminus\Sigma_{\rho_j}$ carries a complete K\"ahler metric by Lemma \ref{lemma:complete metric on relative compact set}. 
    Then by Lemma~\ref{lemma:solve equation}, there exist an $L$-valued $(n,q)$-form $u_{k,\varepsilon,t,\rho_j}$ and an $L$-valued $(n,q+1)$-form $v_{k,\varepsilon,t,\rho_j}$ such that
    \begin{equation}\label{equation:solve d-dbar}
        \bar\partial u_{k,\varepsilon,t,\rho_j}
        +\sqrt{4(q+1)\chi(t)\delta_{\rho_j}}v_{k,\varepsilon,t,\rho_j} =g_{\varepsilon,t,\rho_j}\quad\text{on}\quad X_k\setminus\Sigma_{\rho_j}
    \end{equation}
    and
    \begin{equation*}
        \int_{X_k\setminus\Sigma_{\rho_j}}\frac{|u_{k,\varepsilon,t,\rho_j}|^2_{h_0,\omega}e^{-\phi_{\rho_j}-\psi_{\rho_j}-\zeta(\sigma_{\varepsilon,t}(\psi_{\rho_j}))}}
        {\tau_{\varepsilon,t,\rho_j}+A_{\varepsilon,t,\rho_j}}
        +|v_{k,\varepsilon,t,\rho_j}|^2_{h_0,\omega}
        e^{-\phi_{\rho_j}-\psi_{\rho_j}-\zeta(\sigma_{\varepsilon,t}(\psi_{\rho_j}))}dV_\omega
        \leq C_{\rho_j}(t)
    \end{equation*}
    for any $j\geq 2$.

    Since \eqref{equation:ODEs} implies that
    $$\frac{e^{-\zeta(\sigma_{\varepsilon,t}(\psi_{\rho_j}))}}{\tau_{\varepsilon,t,\rho_j}+A_{\varepsilon,t,\rho_j}}=\frac{1}{\big(\frac{1}{\alpha R(\alpha_0)}+C_R\big)R(\sigma_{\varepsilon,t}(\psi_{\rho_j}))}$$
    and \eqref{equation:sigma psi} implies that
    $$e^{-\zeta(\sigma_{\varepsilon,t}(\psi_{\rho_j}))}\geq e^{-\zeta(\alpha_k)},$$
    we get
    \begin{equation}\label{equation:estimate of u and v}
        \int_{X_k}\frac{|u_{k,\varepsilon,t,\rho_j}|^2_{h_0,\omega}e^{-\phi_{\rho_j}-\psi_{\rho_j}}dV_{X,\omega}}
        {\big(\frac{1}{\alpha R(\alpha_0)}+C_R\big)R(\sigma_{\varepsilon,t}(\psi_{\rho_j}))}
        +e^{-\zeta(\alpha_k)}\int_{X_k}|v_{k,\varepsilon,t,\rho_j}|^2_{h_0,\omega}
        e^{-\phi_{\rho_j}-\psi_{\rho_j}}dV_\omega
        \leq C_{\rho_j}(t)
    \end{equation}
    for any $j\geq 2$.

    Since $R$ is decreasing near $-\infty$, \eqref{equation:sigma psi} implies that 
    $R(\sigma_{\varepsilon,t}(\psi_{\rho_j}))\leq \sup_{s\in[t,\alpha_k]}R(s)<\infty$ for any $\varepsilon\in(0,\frac{1}{4})$ and any $j\geq 2$. 
    Then \eqref{equation:estimate of u and v} and the property $\sup_{X_k\setminus\Sigma_{\rho_j}}(\phi_{\rho_j}+\psi_{\rho_j})<+\infty$ 
    imply that
    $u_{k,\varepsilon,t,\rho_j}\in L^2$ and $v_{k,\varepsilon,t,\rho_j}\in L^2$.
    Since $\bar\partial\psi_{\rho_j}\in L^1$ on $X_k$, we have $g_{\varepsilon,t,\rho_j}\in L^1$ on $X_k$.
    Then it follows from \eqref{equation:solve d-dbar} and Lemma \ref{lemma:extension across analytic subset} that
    \begin{equation}\label{equation: d-dbar on X_k}
        \bar\partial u_{k,\varepsilon,t,\rho_j}
        +\sqrt{4(q+1)\chi(t)\delta_{\rho_j}}v_{k,\varepsilon,t,\rho_j} =g_{\varepsilon,t,\rho_j}=\bar\partial
        \big((1-\sigma_{\varepsilon,t}'(\psi_{\rho_j}))
        \widetilde{f}\big)\quad\text{on}\quad X_k.
    \end{equation}

    Since $\lim_{j\rightarrow+\infty}\psi_{\rho_j}=\psi$ almost everywhere,
    $(1-\sigma_{\varepsilon,t}'(\psi_{\rho_j}))\widetilde{f}$ converges to $(1-\sigma_{\varepsilon,t}'(\psi))\widetilde{f}$ in $L^2$ as $j\rightarrow+\infty$ by the dominated convergence theorem. 
    Hence $\bar\partial\big((1-\sigma_{\varepsilon,t}'(\psi_{\rho_j}))\widetilde{f}\big)$ 
    converges to $\bar\partial\big((1-\sigma_{\varepsilon,t}'(\psi))\widetilde{f}\big)$ 
    in the sense of currents as $j\rightarrow+\infty$.

    Since $\lim_{j\rightarrow+\infty}\psi_{\rho_j}=\psi$ almost everywhere and $\phi_{\rho_j}+\psi_{\rho_j}$ decreases to $\phi+\psi$ almost everywhere on $X_k$ as $j\rightarrow+\infty$,
    $$\frac{e^{-\phi_{\rho_j}-\psi_{\rho_j}}}{\sup_{p\geq j}R(\sigma_{\varepsilon,t}(\psi_{\rho_p}))}$$
    increases to $\frac{e^{-\phi-\psi}}{R(\sigma_{\varepsilon,t}(\psi))}$ almost everywhere on $X_k$ as $j\rightarrow+\infty$.

    By extracting weak limits of $\{u_{k,\varepsilon,t,\rho_j}\}_{j=2}^{+\infty}$ as $j\rightarrow+\infty$, 
    it follows from \eqref{equation:estimate of u and v} and the diagonal argument that 
    there exists an $L^2$ $L$-valued $(n,q)$-form $u_{k,\varepsilon,t}$ 
    such that a subsequence $\{u_{k,\varepsilon,t,\rho_{j_r}}\}_{r=1}^{+\infty}$ of $\{u_{k,\varepsilon,t,\rho_j}\}_{j=2}^{+\infty}$
    converges to $u_{k,\varepsilon,t}$ weakly in
    $$L^{n,q}_{(2)}\bigg(X_k,L,\,\frac{e^{-\phi_{\rho_i}-\psi_{\rho_i}}dV_\omega}{\sup_{p\geq i}R(\sigma_{\varepsilon,t}(\psi_{\rho_p}))}\bigg)$$
    for any positive integer $i$ as $r\rightarrow+\infty$.
    Hence weak lower semi-continuity of the Hilbert norm implies that, for any positive integer $i$,
    \begin{align*}
        \int_{X_k}\frac{|u_{k,\varepsilon,t}|^2_{h_0,\omega}e^{-\phi_{\rho_i}-\psi_{\rho_i}}dV_\omega}{\sup_{p\geq i}R(\sigma_{\varepsilon,t}(\psi_{\rho_p}))}
        \leq&\, \varliminf_{r\rightarrow+\infty}\int_{X_k}\frac{|u_{k,\varepsilon,t,\rho_{j_r}}|^2_{h_0,\omega}e^{-\phi_{\rho_i}-\psi_{\rho_i}}dV_\omega}
        {\sup_{p\geq i}R(\sigma_{\varepsilon,t}(\psi_{\rho_p}))}     \\
        \leq&\,\varliminf_{r\rightarrow+\infty}\int_{X_k}\frac{|u_{k,\varepsilon,t,\rho_{j_r}}|^2_{h_0,\omega}e^{-\phi_{\rho_{j_r}}-\psi_{\rho_{j_r}}}dV_\omega}
        {\sup_{p\geq j_r}R(\sigma_{\varepsilon,t}(\psi_{\rho_p}))}.
    \end{align*}
    Then Fatou's lemma implies that
    \begin{align*}
        \int_{X_k}\frac{|u_{k,\varepsilon,t}|^2_{h_0,\omega}e^{-\phi-\psi}dV_\omega}{R(\sigma_{\varepsilon,t}(\psi))}\leq&\,
        \varliminf_{i\rightarrow+\infty}\int_{X_k}\frac{|u_{k,\varepsilon,t}|^2_{h_0,\omega}e^{-\phi_{\rho_i}-\psi_{\rho_i}}dV_\omega}
        {\sup_{p\geq i}R(\sigma_{\varepsilon,t}(\psi_{\rho_p}))}      \\
        \leq&\,\varliminf_{r\rightarrow+\infty}\int_{X_k}\frac{|u_{k,\varepsilon,t,\rho_{j_r}}|^2_{h_0,\omega}e^{-\phi_{\rho_{j_r}}-\psi_{\rho_{j_r}}}
        dV_\omega}{\sup_{p\geq j_r}R(\sigma_{\varepsilon,t}(\psi_{\rho_p}))}.
    \end{align*}

    On the other hand, for any fixed $i\geq2$, we have
    \begin{equation*}
        \begin{aligned}
            &\varlimsup_{j\rightarrow\infty}\int_{X_k}\big|\sqrt{4(q+1)\chi(t)\delta_{\rho_j}}v_{k,\varepsilon,t,{\rho_j}}\big|^2_{h_0,\omega}e^{-\phi_{\rho_i}-\psi_{\rho_i}}dV_\omega  \\
            &\leq\varlimsup_{j\rightarrow\infty}4(q+1)\chi(t)\delta_{\rho_j} e^{\zeta(\alpha_k)}C_{\rho_j}(t) =0.
        \end{aligned}
    \end{equation*}
    By \eqref{equation: d-dbar on X_k}, \eqref{equation:estimate of u and v} and \eqref{equation:estimate of C(t)}, 
    we obtain an $L^2$ form $u_{k,\varepsilon,t}$ such that
    \begin{equation}\label{equation:d-dbar on X_k no rho}
        \bar\partial u_{k,\varepsilon,t}=
        \bar\partial\big((1-\sigma_{\varepsilon,t}'(\psi))
        \widetilde{f}\big)\quad\text{on}\quad X_k
    \end{equation}
    and
    \begin{equation}\label{equation:estimate of u no rho}
        \int_{X_k}\frac{|u_{k,\varepsilon,t}|^2
        _{h_0,\omega}e^{-\phi-\psi}dV_\omega}{\big(\frac{1}{\alpha R(\alpha_0)}+C_R\big)R(\sigma_{\varepsilon,t}(\psi))}
        \leq C(t).
    \end{equation}
\end{proof}

Define $F_{k,\varepsilon,t}=-u_{k,\varepsilon,t}+(1-\sigma_{\varepsilon,t}'(\psi)) \widetilde{f}$ on $X_k$. 
Then $\bar\partial F_{k,\varepsilon,t}=0$ on $X_k$.

Since $R$ is decreasing near $-\infty$, $R(\sigma_{\varepsilon,t}(s))\leq R(s)$ for all $s\in(-\infty,\alpha_0)$ when $t$ is sufficiently negative. 
Then \eqref{equation:estimate of u no rho} implies that
\begin{equation}\label{equation:estimate of F 1}
    \begin{aligned}
        &\int_{X_k}\frac{|F_{k,\varepsilon,t}|^2_{h_0,\omega}e^{-\phi}}{e^\psi R(\psi)}dV_\omega    \\
        \leq&\,(1+\varepsilon)\int_{X_k}\frac{|u_{k,\varepsilon,t}|^2_{h_0,\omega}e^{-\phi}}{e^\psi R(\sigma_{\varepsilon,t}(\psi))}dV_\omega
        +\frac{1+\varepsilon}{\varepsilon}\int_{X_k}\frac{|(1-\sigma_{\varepsilon,t}'(\psi))\widetilde{f}|^2_{h_0,\omega}e^{-\phi}}{e^\psi R(\psi)}dV_\omega    \\
        \leq&\,(1+\varepsilon)\bigg(\frac{1}{\alpha R(\alpha_0)}+C_R\bigg)C(t)+\widetilde{C}(t)
    \end{aligned}
\end{equation}
when $t$ is sufficiently negative, where
$$\widetilde{C}(t):=\frac{1+\varepsilon}{\varepsilon}\int_{X_k}\frac{|\widetilde{f}|^2_{h_0,\omega}e^{-\phi}\mathbb{I}_{\{\psi<t+1\}}}{e^\psi R(\psi)}dV_\omega.$$
Since $M_\psi^q(\widetilde{f})<+\infty$ implies that
\begin{equation}\label{equation:integral of widetilde f}
    \varlimsup_{t\rightarrow-\infty}\int_{X_k}|\widetilde{f}|^2_{h_0,\omega}e^{-\phi-\psi}\mathbb{I}_{\{t<\psi<t+1\}}dV_\omega<+\infty,
\end{equation}
there exists a positive number $C_1$ such that
$$\int_{X_k}|\widetilde{f}|^2_{h_0,\omega}e^{-\phi-\psi}\mathbb{I}_{\{t-j<\psi<t+1-j\}}dV_\omega\leq C_1$$
for every nonnegative integer $j$ when $t$ is sufficiently negative.

Since $R$ is decreasing near $-\infty$, we get
\begin{align*}
    \widetilde{C}(t)&\leq\,\frac{1+\varepsilon}{\varepsilon}\sum_{j=0}^{+\infty}\frac{1}{R(t+1-j)}
    \int_{X_k}|\widetilde{f}|^2_{h_0,\omega}e^{-\phi-\psi}\mathbb{I}_{\{t-j\leq\psi<t+1-j\}}dV_\omega\\
    &\leq\,\frac{2(1+\varepsilon)C_1}{\varepsilon}\int_{-\infty}^{t+2}\frac{1}{R(s)}ds
\end{align*}
when $t$ is sufficiently negative. Hence
\begin{equation}\label{equation:limit of widetilde C(t)}
    \lim_{t\rightarrow-\infty}\widetilde{C}(t)=0.
\end{equation}
Since $\varlimsup_{s\rightarrow-\infty} e^sR(s)<+\infty$, we obtain from \eqref{equation:estimate of F 1}, \eqref{equation:limit of C(t)} and \eqref{equation:limit of widetilde C(t)} that
\begin{equation}\label{equation:estimate of F 2}
    \int_{X_k}|F_{k,\varepsilon,t}|^2_{h_0,\omega}dV_\omega\leq C_2
\end{equation}
for some positive number $C_2$ independent of $t$ when $t$ is sufficiently negative.

By extracting weak limits of $\{F_{k,\varepsilon,t}\}_{t\in(-\infty,t_0)}$ as $t\rightarrow-\infty$, 
it follows from \eqref{equation:estimate of F 1}, \eqref{equation:estimate of F 2}, \eqref{equation:limit of C(t)} and \eqref{equation:limit of widetilde C(t)}
that there exists a sequence of negative numbers $\{t_j\}_{j=1}^{+\infty}$ and an $L$-valued $(n,q)$-form $F_{k,\varepsilon}$ such that
$\lim_{j\rightarrow+\infty}t_j=-\infty$, $F_{k,\varepsilon,t_j}$ weakly converges to $F_{k,\varepsilon}$ in both $L^{n,q}_{(2)}(X_k,\frac{e^{-\phi}dV_\omega}{e^\psi R(\psi)})$ and $L^{n,q}_{(2)}(X_k,dV_\omega)$,
$\bar\partial F_{k,\varepsilon}=0$ on $X_k$, and
\begin{equation*}
    \int_{X_k}\frac{|F_{k,\varepsilon}|^2_{h_0,\omega}e^{-\phi}}{e^\psi R(\psi)}dV_\omega
    \leq\frac{1+\varepsilon}{1-2\varepsilon}\bigg(\frac{1}{\alpha R(\alpha_0)}+C_R\bigg)M_\psi^q(\widetilde{f}).
\end{equation*}

\subsection{The end of the proof of Theorem \ref{MainThm1: Optimal extension}} \label{subsection:the end of the proof}

We now consider $\widetilde{f}-F_{k,\varepsilon,t}=\sigma_{\varepsilon,t}'(\psi)\widetilde{f}+u_{k,\varepsilon,t}$
satisfying $\bar\partial(\widetilde{f}-F_{k,\varepsilon,t})=0$.
Since $\sigma_{\varepsilon,t}'=0$ on $\{\psi\leq t\}$, \eqref{equation:estimate of u no rho} and \eqref{equation:integral of widetilde f} imply that
$$\widetilde{f}-F_{k,\varepsilon,t}\in L^{n,q}_{(2)}(X_k,L)_{he^{-\psi},\omega}.$$
Moreover, we have
$$p_{X_k}([F_{k,\varepsilon,t}])=f|_{X_k}\in H^q(X_k,K_X\otimes L\otimes\mathcal{I}(h)/\mathcal{I}(he^{-\psi})).$$
Note that $\sup_{s\leq \alpha_k}e^sR(s)<+\infty$.
Then by Lemma \ref{lemma:topological isomorphism 2}, the natural map
\begin{align*}
    P_k:\operatorname{Ker}\bar\partial \text{ in } L^{n,q}_{(2)}\left(X_k,L,\frac{hdV_\omega}{e^\psi R(\psi)}\right)\longrightarrow 
    H^q(X_k,K_X\otimes L\otimes\mathcal{I}(h)/\mathcal{I}(he^{-\psi}))
\end{align*}
given by $P_k(v)=p_{X_k}([v])$ is continuous.
The right hand side is a Hausdorff space by Lemma \ref{lemma:Prill's lemma}.
Therefore, $P_k^{-1}(f|_{X_k})$ is a closed affine subspace.

Since $F_{k,\varepsilon,t_j}$ weakly converges to $F_{k,\varepsilon}$ and $\bar\partial F_{k,\varepsilon}=0$, 
we obtain that 
$$p_{X_k}([F_{k,\varepsilon}])=f|_{X_k}\in H^q(X_k,K_X\otimes L\otimes\mathcal{I}(h)/\mathcal{I}(he^{-\psi})).$$
The same argument applies to the subsequent weak limits.

Since $\phi$ is locally bounded above and
$\varlimsup_{s\rightarrow-\infty} e^sR(s)<+\infty$, 
by a similar weak limit argument in Section \ref{subsection:solving d-bar globally},
as $\varepsilon\rightarrow 0$, we obtain a form $F_k$ such that $\bar\partial F_k=0$, $p_{X_k}([F_k])=f|_{X_k}$, and 
\begin{equation}\label{equation:estimate of F 3}
    \int_{X_k}\frac{|F_{k}|^2_{h_0,\omega}e^{-\phi}}{e^\psi R(\psi)}dV_\omega
    \leq\bigg(\frac{1}{\alpha R(\alpha_0)}+C_R\bigg)M_\psi^q(\widetilde{f}).
\end{equation}

Again, as $k\rightarrow+\infty$, we obtain a form $F$ such that $\bar\partial F=0$, $p_{X_l}([F])=f|_{X_l}$  for any $l$, and 
\begin{equation}\label{equation:estimate of F 4}
    \int_{X}\frac{|F|^2_{h_0,\omega}e^{-\phi}}{e^\psi R(\psi)}dV_\omega
    \leq\bigg(\frac{1}{\alpha R(\alpha_0)}+C_R\bigg)M_\psi^q(\widetilde{f}).
\end{equation}

By the Hausdorff property, we have $p_X([F])=f$.
According to the definition of $\mathcal{R}_\psi^q(f)$, we can choose a sequence of smooth representations $\widehat{f}_j$ of $f$ such that 
$$\mathcal{R}_\psi^q(f)=\lim_{j\rightarrow\infty}M_\psi^q(\widehat{f}_j).$$

Taking a weak limit of the associated $F_j$, we obtain the desired $\bar\partial$-closed $L$-valued $(n,q)$-form $F$ such that $p_X([F])=f$ and
$$\int_{X}\frac{|F|^2_{h_0,\omega}e^{-\phi}}{e^\psi R(\psi)}dV_\omega
\leq\bigg(\frac{1}{\alpha R(\alpha_0)}+C_R\bigg)\mathcal{R}_\psi^q(f).$$

This completes the proof of Theorem \ref{MainThm1: Optimal extension}.

\vspace{20pt}

\section{Singular Griffiths semi-positivity and minimal extension property} \label{Section:Griffiths positivity and MEP}

In this section, we will extend the Hodge metric $H$ to a canonical metric $\widetilde{H}$ on $\mathcal{E}^q$ (Theorem \ref{thm:Griffiths positivity}), and prove that $\widetilde{H}$ is singular Griffiths semi-positive (Theorem \ref{MainThm2: Positivity of higher direct images} (1)) and satisfies the minimal extension property (Theorem \ref{MainThm2: Positivity of higher direct images} (2)).

Let us recall the construction first.

Let $U\subset Y$ be a small Stein open subset with coordinates $(t_1,\ldots,t_m)$ and $dV_t=c_mdt\wedge d\bar{t}$ the volume form.
The morphism $\alpha^q$ induces a map
$$\iota^{-1}\circ\alpha^q\circ (f_*)^{-1}:H^0(U,\mathcal{E}^q)\cong H^q(X_U,K_{X/Y}\otimes L\otimes\mathcal{I}(h))
\longrightarrow \mathcal{H}^{n,q}(X_U,L,h).$$
Let $u\in H^0(U,\mathcal{E}^q)$ and 
$\widetilde{u}:=\iota^{-1}\circ\alpha^q\circ (f_*)^{-1}(u)$.
Moreover, on $U\cap Y^0$, we can define $[\sigma_u]:=S^q(\widetilde{u})=S^q_U\circ (f_*)^{-1}(u)\in 
H^0(X_{U\cap Y^0},\Omega_{X/Y}^{n-m-q}\otimes L\otimes\mathcal{I}(h))$ with
$$\widetilde{u}=\frac{c_{n-q}}{q!}\omega^q\wedge\sigma_u\wedge f^*dt \quad\text{and}\quad 
*_\omega\widetilde{u}=\sigma_u\wedge f^*dt.$$
For $y\in U\cap Y^0$, we have
$H_y(u,u)=\|\sigma_u|_{X_y}\|^2_{h_y,\omega_y}$.
\subsection{Some estimates and extension results}
\begin{proposition}\label{prop sec 4:norm equality of section}
    For every $u\in H^0(U,\mathcal{E}^q)$, we have 
    \begin{equation*}
        \int_{U\cap Y^0}|u|^2_HdV_t=
        \|\widetilde{u}\|^2_{h,\omega}=\|*\widetilde{u}\|^2_{h,\omega}.
    \end{equation*}
    If $\widehat{u}\in L^{n,q}_{(2)}(X_U,L)_{h,\omega}$ is $\bar\partial$-closed 
    and $[\widehat{u}]=[\widetilde{u}]\in H^q(X_U,K_X\otimes L\otimes\mathcal{I}(h))$,
    then 
    \begin{equation*}
        \int_{U\cap Y^0}|u|^2_HdV_t\leq
        \|\widehat{u}\|^2_{h,\omega}.
    \end{equation*}
\end{proposition}
\begin{proof}
    By the definition and the proof of Proposition \ref{prop:semi-continuity of Hodge metric}, the first equality holds.
    Since $[\widehat{u}]=[\widetilde{u}]$, we may assume that $\widehat{u}-\widetilde{u}=\bar\partial \xi$ for some $\xi\in L^{n,q-1}_{(2,\loc)}(X_U,L)_{h,\omega}$.
    
    Let $\Phi$ be a smooth psh exhaustion function on $X_U$ and $X_{U,c}=\{\Phi<c\}$.
    Then we have $$\|\widehat{u}\|_{X_{U,c},h,\omega}^2=\|\widetilde{u}\|_{X_{U,c},h,\omega}^2+\|\bar\partial\xi\|_{X_{U,c},h,\omega}^2
    \geq \|\widetilde{u}\|_{X_{U,c},h,\omega}^2.$$
    Let $c$ tend to $+\infty$. This implies the desired inequality.
    
\end{proof}

\begin{lemma}\label{lemma sec 4:show u(y)=0}
    Let $y\in U\cap Y^0$ and $C\in \GL(m,\mathbb{C})$.
    Define a psh function $\psi(z):=m\log|C^{-1}(z-y)|^2$ on $U$.
    Consider $u\in H^0(U,\mathcal{E}^q)$. 
    If there is a Stein open set $y\in U'\Subset U$ such that the corresponding class of $\widetilde{u|_{U'}}\in\mathcal{H}^{n,q}(X_{U'},L,h)$,
    $$[\widetilde{u|_{U'}}]=\iota(\widetilde{u|_{U'}})=\alpha^q\circ(f_*)^{-1}(u|_{U'})\in H^q(X_{U'},K_X\otimes L\otimes\mathcal{I}(h)),$$
    is in the image of the morphism
    $$H^q(X_{U'},K_X\otimes L\otimes\mathcal{I}(he^{-f^*\psi}))\longrightarrow H^q(X_{U'},K_X\otimes L\otimes\mathcal{I}(h)),$$
    then $u(y)=0$.
\end{lemma}
\begin{proof}
    By the assumption, there is a harmonic form $G\in\mathcal{H}^{n,q}(X_{U'},L,he^{-f^*\psi})$ satisfying 
    $[G]=[\widetilde{u|_{U'}}]\in H^q(X_{U'},K_X\otimes L\otimes\mathcal{I}(h))$.
    For a Stein open set $W\Subset U'\setminus\{y\}$, Lemma \ref{lemma:harmonic represent for different metrics} implies that 
    $\widetilde{u|_{U'}}|_{X_W}=G|_{X_W}$.
    Varying $W\Subset U'\setminus\{y\}$ yields $\widetilde{u|_{U'}}=G$.
    For a small Stein open set $y\in U''\Subset U'$, Proposition \ref{prop sec 4:norm equality of section} implies that
    \begin{align*}
        \int_{U''\setminus\{y\}}|u(z)|^2_H|C^{-1}(z-y)|^{-2m}dV_t(z)
        &=\int_{X_{U''}\setminus X_y}|\widetilde{u|_{U'}}|^2_{h,\omega}e^{-f^*\psi}dV_\omega  \\
        &=\int_{X_{U''}\setminus X_y}|G|^2_{he^{-f^*\psi},\omega}dV_\omega<+\infty.
    \end{align*}
    
    Let $\{e_\alpha^q\}_{\alpha=1}^{\rk\mathcal{E}^q}$ be a local frame of $\mathcal{E}^q$ on $U''$ and $u(z)=\sum_{\alpha}a_\alpha(z)e_\alpha^q$.
    Then by Proposition \ref{prop:semi-continuity of Hodge metric}, we obtain
    $$\int_{U''\setminus\{y\}}\sum_{\alpha}|a_\alpha(z)|^2|z-y|^{-2m}dV_t(z)<+\infty.$$
    Therefore, $a_\alpha(y)=0$, which means that $u(y)=0$.
    
\end{proof}

We use the Lebesgue point argument below.
\begin{definition}
    Let $g$ be a locally integrable function on $\Omega\subset\mathbb{C}^m$.  
    A point $y\in\Omega$ is a Lebesgue point of $g$ if $|g(y)|<+\infty$ and 
    $$\lim_{r\rightarrow0}\frac{1}{\Vol(B(y,r))}\int_{B(y,r)}|g(z)-g(y)|d\lambda_m(z)=0.$$
    Here $B(y,r)$ is the ball centered at $y$ with radius $r$.
    A common Lebesgue point of a matrix valued function is a Lebesgue point of each matrix coefficient.
    By the Lebesgue differentiation theorem, almost every point of $\Omega$ is a Lebesgue point of $g$.
    
    Note that every element of the matrix of $H$ is locally integrable by Proposition \ref{prop:semi-continuity of Hodge metric}.
    Therefore, we can define a full measure set $Y_L\subset Y^0$ as follows:
    $$Y_L:=\{y\in Y^0~|~y \text{ is a common Lebesgue point of }H,\ 0<H(y)<+\infty\}.$$ 
    
\end{definition}
According to the definition, for every $y\in Y_L$ and $C\in\GL(m,\mathbb{C})$, we have
\begin{equation}\label{equation sec 4:estimate H at Lebesgue point}
    \int_{y+Cr\mathbb{B}^m}\|H(z)-H(y)\|d\lambda_m(z)=o(r^{2m}).
\end{equation}
We give an extension result by Corollary \ref{Corollary: Optimal extension}.
\begin{lemma} \label{lemma sec 4:find u s.t. u(y)=v}
    Let $y\in Y_L$ and $C\in\GL(m,\mathbb{C})$.
    Let $U=y+C\mathbb{B}^m$ be a small holomorphic ellipsoid in $Y$.
    Then for every vector $v\in\mathcal{E}^q_y$, there is a section $u\in H^0(U,\mathcal{E}^q)$ such that
    $$u(y)=v\quad\text{and}\quad
    \int_{U\cap Y^0}|u|^2_Hd\lambda_m\leq \Vol(U)|v|^2_{H_y}=\frac{\pi^m}{m!}|\det C|^2|v|^2_{H_y}.$$
\end{lemma}
\begin{proof}
    By Cartan's Theorem A, there is a section $u_0\in H^0(U,\mathcal{E}^q)$ such that $u_0(y)=v$.
    Consider the associated harmonic form $\widetilde{u_0}\in\mathcal{H}^{n,q}(X_U,L,h)$ and psh function $\psi(z)=m\log|C^{-1}(z-y)|^2$ on $U$.
    We may assume that $\psi<0$ on $U$ and $\sup_{U'}\psi<0$ for any $y\in U'\Subset U\cap Y^0$. 
    Then Proposition \ref{prop sec 4:norm equality of section} yields that 
    \begin{align*}
        M_{f^*\psi}^q(\widetilde{u_0})&=\varlimsup_{t\rightarrow-\infty}\int_{\{t<f^*\psi<t+1\}}|\widetilde{u_0}|^2_{h,\omega}e^{-f^*\psi}dV_\omega  \\
        &=\varlimsup_{t\rightarrow-\infty}\int_{\{t<\psi(z)<t+1\}}|u_0(z)|^2_He^{-\psi}dV_t(z)  \\
        &=\varlimsup_{t\rightarrow-\infty}\int_{\{t<m\log|C^{-1}(z-y)|^2<t+1\}}|u_0(z)|^2_H|C^{-1}(z-y)|^{-2m}dV_t(z).
    \end{align*}
    
    Let $\{e_\alpha^q\}_{\alpha=1}^{\rk\mathcal{E}^q}$ be a local frame of $\mathcal{E}^q$ on $U'$ and $u_0(z)=\sum_{\alpha}a_\alpha(z)e_\alpha^q$.
    Then 
    $$\big||u_0(z)|_H^2-|u_0(y)|_H^2\big|\leq\sum_{\alpha}|a_\alpha(y)|^2\|H(z)-H(y)\|+O(|z-y|)\cdot\Tr H(z).$$
    Since $y\in Y_L$, we know that 
    $$\lim_{r\rightarrow0}\frac{1}{\Vol(B(y,r))}\int_{B(y,r)}\Tr H(z)d\lambda_m(z)=\Tr H(y)<+\infty.$$
    This implies that 
    $$\int_{y+Cr\mathbb{B}^m}|z-y|\cdot\Tr H(z)d\lambda_m(z)\leq \|C\|r\int_{y+Cr\mathbb{B}^m}\Tr H(z)d\lambda_m(z)=O(r^{2m+1}).$$
   
    Together with \eqref{equation sec 4:estimate H at Lebesgue point}, we obtain
    $$\int_{y+Cr\mathbb{B}^m}\big||u_0(z)|_H^2-|u_0(y)|_H^2\big|d\lambda_m(z)=o(r^{2m}).$$
    Then for $r_t:=e^{(t+1)/(2m)}$ with
    $\{t<m\log|C^{-1}(z-y)|^2<t+1\}\subset y+Cr_t\mathbb{B}^m$, by $dV_t=2^md\lambda_m$, we have 
    \begin{align*}
        \int_{\{t<m\log|C^{-1}(z-y)|^2<t+1\}}&\big||u_0(z)|_H^2-|u_0(y)|_H^2\big|\cdot|C^{-1}(z-y)|^{-2m}dV_t(z)  \\
        &\leq 2^me^{-t}\int_{y+Cr_t\mathbb{B}^m}\big||u_0(z)|_H^2-|u_0(y)|_H^2\big|d\lambda_m(z)  \\
        &=e^{-t}o(r_t^{2m})=o(1).
    \end{align*}
    Note that 
    \begin{align*}
        &\int_{\{t<m\log|C^{-1}(z-y)|^2<t+1\}}|u_0(y)|_H^2\cdot|C^{-1}(z-y)|^{-2m}dV_t(z)   \\
        =&2^m|v|^2_H|\det C|^2\frac{2\pi^m}{(m-1)!}\frac{1}{2m}=2^m|v|^2_H\Vol(U).
    \end{align*}
    
    Combining estimates above, we obtain
    $M_{f^*\psi}^q(\widetilde{u_0})=2^m|v|^2_H\Vol(U)$.
    
    Applying Corollary \ref{Corollary: Optimal extension} to the class
    $$p_{X_U}([\widetilde{u_0}])\in H^q(X_U,K_X\otimes L\otimes\mathcal{I}(h)/\mathcal{I}(he^{-f^*\psi})),$$
    there exists a $\bar\partial$-closed $L$-valued $(n,q)$-form $F\in L^{n,q}_{(2)}(X_U,L)_{h,\omega}$ such that 
    $$p_{X_U}([F])=p_{X_U}([\widetilde{u_0}]) \text{ and } \|F\|^2_{h,\omega}\leq M^q_{f^*\psi}(\widetilde{u_0})=2^m|v|^2_H\Vol(U).$$
   
    Let $u$ be the section in $H^0(U,\mathcal{E}^q)$ given by $[F]\in H^q(X_U,K_X\otimes L\otimes\mathcal{I}(h))$.
    Then by Lemma \ref{lemma sec 4:show u(y)=0}, we have $(u-u_0)(y)=0$, that is, $u(y)=u_0(y)=v$. 
    
    Proposition \ref{prop sec 4:norm equality of section} yields the estimate
    $$\int_{U\cap Y^0}|u|^2_Hd\lambda_m\leq \Vol(U)|v|^2_{H_y}=\frac{\pi^m}{m!}|\det C|^2|v|^2_{H_y}.$$
    
\end{proof}

\begin{lemma} \label{lemma sec 4:boundedness of lambda(u)}
    Let $U'\Subset U$ and $\lambda\in H^0(U,(\mathcal{E}^q)^*)$.
    There is a constant $C_{U',U,\lambda}>0$ such that for every $u\in H^0(U,\mathcal{E}^q)$ with 
    $$\int_{U\cap Y^0}|u|^2_HdV_t<+\infty,$$
    we have 
    $$\sup_{U'}|\lambda(u)|^2\leq C_{U',U,\lambda}\int_{U\cap Y^0}|u|^2_HdV_t.$$
\end{lemma}
\begin{proof}
    Consider the following composite map 
    \begin{align*}
        \operatorname{Ker}\bar\partial\ \text{in}\ L^{n,q}_{(2)}(X_U,L)_{h,\omega} &\rightarrow
        \frac{\operatorname{Ker}\bar\partial}{\operatorname{Im}\bar\partial}\ \text{of}\ L^{n,q}_{(2,\loc)}(X_U,L)_{h,\omega}
        \cong H^q(X_U,K_X\otimes L\otimes\mathcal{I}(h))  \\
        &\xrightarrow{ f_*\circ(\alpha^q)^{-1} } H^0(U,\mathcal{E}^q)\xrightarrow{ \lambda } H^0(U,\mathcal{O}_Y).
    \end{align*}
    By Lemma \ref{lemma:topological isomorphism 1}, \ref{lemma:Prill's lemma}, \ref{lemma:compact operator},
    this map is a continuous linear map from Hilbert space $\operatorname{Ker}\bar\partial$ in $L^{n,q}_{(2)}(X_U,L)_{h,\omega}$
    endowed with $L^2$ topology to Fr\'echet space $H^0(U,\mathcal{O}_Y)$ with canonical topology.
    
    For every $u\in H^0(U,\mathcal{E}^q)$ with 
    $$\int_{U\cap Y^0}\|u\|^2_HdV_t<+\infty,$$
    Proposition \ref{prop sec 4:norm equality of section} yields that 
    $\widetilde{u}\in\operatorname{Ker}\bar\partial \text{ in } L^{n,q}_{(2)}(X_U,L)_{h,\omega}$.
    Therefore, for every $U'\Subset U$, there is a constant $C_{U',U,\lambda}>0$ independent of $u$ such that
    $$\sup_{U'}|\lambda(u)|^2\leq C_{U',U,\lambda}\|\widetilde{u}\|^2_{h,\omega}=C_{U',U,\lambda}\int_{U\cap Y^0}\|u\|^2_HdV_t.$$
    
\end{proof}
The following boundedness result is the crucial step to extend the metric to $Y_{\mathcal{E}^q}$.
\begin{lemma} \label{lemma sec 4:boundedness of lambda}
    Let $U'\Subset U$ and $\lambda\in H^0(U,(\mathcal{E}^q)^*)$.
    The norm $|\lambda|_{H^*}$ is essentially bounded on $U'\cap Y^0$.
\end{lemma}
\begin{proof}
    We first consider the assertion on a small ball $B(z,4r)\Subset U$.
    For any $y\in B(z,r)\cap Y_L$ and $v\in\mathcal{E}^q_y$, Lemma \ref{lemma sec 4:find u s.t. u(y)=v} 
    provides $u\in H^0(B(y,3r),\mathcal{E}^q)$ satisfying
    $$u(y)=v\quad\text{and}\quad
    \int_{B(y,3r)\cap Y^0}|u|^2_Hd\lambda_m\leq \Vol(B(y,3r))|v|^2_{H_y}.$$
    Then by Lemma \ref{lemma sec 4:boundedness of lambda(u)}, there is a constant $C_{z,r,\lambda}$ independent of $y$ such that
    $$\sup_{B(z,r)}|\lambda(u)|^2\leq C_{z,r,\lambda}\int_{B(z,2r)\cap Y^0}|u|^2_Hd\lambda_m\leq C_{z,r,\lambda}\Vol(B(y,3r))|v|^2_{H_y}.$$
    By definition, we have 
    $$|\lambda|_{H^*_y}^2=\sup\{|\lambda(v)|^2~|~v\in\mathcal{E}^q_y,\,|v|_{H_y}^2\leq 1\}\leq C_{z,r,\lambda}\Vol(B(y,3r)).$$
    Since $Y_L$ is a full measure set in $Y^0$, by a finite covering, $|\lambda|_{H^*}$ is essentially bounded on $U'\cap Y^0$.
\end{proof}

\subsection{Proof of singular Griffiths semi-positivity and minimal extension property}

Note that $H$ is defined on $Y^0\subset Y_{\mathcal{E}^q}$. 
We first extend it to a singular Hermitian metric on $\mathcal{E}^q$ defined on $Y_{\mathcal{E}^q}$ and prove singular Griffiths semi-positivity (Theorem \ref{MainThm2: Positivity of higher direct images} (1)).
\begin{theorem} \label{thm:Griffiths positivity}
    The almost everywhere defined metric $H$ extends uniquely to a singular Griffiths semi-positive metric $\widetilde{H}$ on $\mathcal{E}^q$ on $Y_{\mathcal{E}^q}$.
\end{theorem}
\begin{proof}
    \textbf{Step 1: Upper semi-continuity and integrability.}
    
    Let $U\subset Y^0$ be a small Stein open set and $\{e_\alpha^q\}_{\alpha=1}^{\rk\mathcal{E}^q}$ a frame of $\mathcal{E}^q$ on $U$.
    Let $0\neq\lambda\in H^0(U,(\mathcal{E}^q)^*)$ and $\varphi=\log|\lambda|^2_{H^*}$.
    Let $\lambda_y:\mathcal{E}^q_y\rightarrow\mathbb{C}$ be the linear functional induced by $\lambda$, that is, $\lambda(u)(y)=\lambda_y(u(y))$ for every local section $u$.
    
    By Proposition \ref{prop:semi-continuity of Hodge metric} (cf. Lemma \ref{lemma sec 4:boundedness of lambda}), 
    $|\lambda|^2_{H^*}$ and $\varphi$ are upper semi-continuous and locally bounded above. 
    In particular, $\varphi^+$ is locally bounded.
    
    Assume that $\lambda(e_1^q)\not\equiv0$. 
    Then by definition, we have 
    $$\log|\lambda|^2_{H^*}\geq\log|\lambda(e_1^q)|^2-\log H_{1\bar{1}} \quad\text{almost everywhere}.$$ 
    Therefore, $\varphi^-\leq\log^-|\lambda(e_1^q)|^2+\log^+H_{1\bar{1}}$. 
    Note that $\log|\lambda(e_1^q)|$ is locally integrable since it is a psh function, 
    and $\log^+H_{1\bar{1}}\leq H_{1\bar{1}}$ is also locally integrable by Proposition \ref{prop:semi-continuity of Hodge metric}. 
    We have $\varphi\in L^1_\loc$.
    
    \medskip
    \textbf{Step 2: The ellipsoid mean inequality.}
    
    Set a zero measure set $Z:=(U\setminus Y_L)\cup\{y\in U~|~\lambda_y=0\}$.
    Fix $y\in U\setminus Z$ and $C\in \GL(m,\mathbb{C})$. 
    We may assume $Q:=y+C\mathbb{B}^m\Subset U$.
    Choose $v\in\mathcal{E}^q_y$ such that
    $$|v|_{H_y}=1\quad\text{and}\quad|\lambda_y(v)|^2=|\lambda|^2_{H^*}(y)>0.$$
    Lemma \ref{lemma sec 4:find u s.t. u(y)=v} implies that there is a section $u\in H^0(Q,\mathcal{E}^q)$ such that
    $$u(y)=v\quad\text{and}\quad
    \int_{Q}|u|^2_Hd\lambda_m\leq \Vol(Q).$$
    By Proposition \ref{prop:semi-continuity of Hodge metric} (see also Lemma \ref{lemma sec 4:boundedness of lambda}), there is a constant $M>0$ such that
    $|\lambda|^2_{H^*}\leq M$ almost everywhere on $Q$.
    Then $$|\lambda(u)|^2\leq|\lambda|^2_{H^*}\cdot|u|^2_H\leq M|u|^2_H \quad\text{almost everywhere on } Q.$$
    Hence we have $\lambda(u)\in L^2(Q)$ with $\lambda(u)(y)\neq 0$.
    Define a psh function $\phi:=\log|\lambda(u)|^2$.
    We have $\phi^+\leq|\lambda(u)|^2\in L^1(Q)$.
    Now consider $\phi^-$. Put $Q_r=y+Cr\mathbb{B}^m$ for $0<r<1$.
    By the sub-mean inequality, 
    $$\Vol(Q_r)\phi(y)\leq\int_{Q_r}\phi d\lambda_m.$$
    Thus 
    \begin{align*}
        \int_{Q_r}\phi^-d\lambda_m&\leq\int_{Q_r}\phi^+d\lambda_m-\Vol(Q_r)\phi(y)  \\
        &\leq\int_Q|\lambda(u)|^2d\lambda_m+\Vol(Q)\phi^-(y).
    \end{align*}
    The right hand side is independent of $r$. 
    Thus the monotone convergence theorem yields that $\phi^-\in L^1(Q)$.
    Hence $\phi=\log|\lambda(u)|^2\in L^1(Q)$.
    Similarly, one can prove that $\log|u|^2_H\in L^1(Q)$. 
    Then by Jensen's inequality,
    \begin{align*}
        \varphi(y)=\log|\lambda|^2_{H^*}(y)&=\phi(y)\leq\frac{1}{\Vol(Q)}\int_Q\phi d\lambda_m  \\
        &\leq\frac{1}{\Vol(Q)}\int_Q\log|\lambda|^2_{H^*}+\log|u|^2_Hd\lambda_m    \\
        &\leq\frac{1}{\Vol(Q)}\int_Q\varphi d\lambda_m+\log\left(\frac{1}{\Vol(Q)}\int_Q|u|^2_Hd\lambda_m\right)   \\
        &\leq\frac{1}{\Vol(Q)}\int_Q\varphi d\lambda_m.
    \end{align*}
    Then by Lemma \ref{lemma:a.e. psh}, there exists a psh function $\widetilde{\varphi}$ on $U$ such that $\widetilde{\varphi}=\varphi$ on $U\setminus Z$.
    
    \medskip
    \textbf{Step 3: Extension of the metric.}
    
    By the argument above, $H^*$ is an a.e. singular Griffiths semi-negative metric on $(\mathcal{E}^q)^*|_{Y^0}$.
    Then by Lemma \ref{lemma:a.e. Griffiths positive}, 
    there exists a singular Griffiths semi-negative  Hermitian metric $G^0$ on $(\mathcal{E}^q)^*|_{Y^0}$ satisfying $G^0=H^*$ almost everywhere on $Y^0$.
    
    Let $V\subset Y_{\mathcal{E}^q}$ be a small Stein open set and $\lambda\in H^0(V,(\mathcal{E}^q)^*)$.
    Then $\log|\lambda|^2_{G^0}$ is psh on $V\cap Y^0$ and $\log|\lambda|^2_{G^0}=\log|\lambda|^2_{H^*}$ almost everywhere.
    For any $V'\Subset V$, Lemma \ref{lemma sec 4:boundedness of lambda} implies that there is a constant $C$ such that $\log|\lambda|^2_{G^0}\leq C$ almost everywhere on $V'\cap Y^0$. 
    Since $\log|\lambda|^2_{G^0}$ is psh on $V'\cap Y^0$, we obtain 
    $$\log|\lambda|^2_{G^0}\leq C \quad\text{everywhere on } V'\cap Y^0.$$
    Therefore, $\log|\lambda|^2_{G^0}$ extends to a psh function on $V$ uniquely.
    
    Then by Lemma \ref{lemma:extend singular metric}, $G^0$ extends uniquely to a singular Griffiths semi-negative metric $G$ on $(\mathcal{E}^q)^*$.
    Define $\widetilde{H}=G^*$. 
    Then $\widetilde{H}$ is a singular Griffiths semi-positive metric on $\mathcal{E}^q$ satisfying $\widetilde{H}=H$ almost everywhere. 
    The uniqueness is obvious since two psh functions are equal everywhere if they are equal almost everywhere.

\end{proof}

We now prove the minimal extension property.
The key lemma for the minimal extension property is the following removable singularity type theorem.
\begin{lemma} \label{lemma sec 4:extend to Y}
    Let $Z\subset U$ be a proper analytic subset with $U\setminus Y^0\subset Z$.
    If $u\in H^0(U\setminus Z,\mathcal{E}^q)$ satisfies
    $$\int_{U\setminus Z}|u|^2_HdV_t<+\infty,$$
    then $u$ extends uniquely to a section $u'$ on $U$. 
\end{lemma}
\begin{proof}
    Let $W\subset U\setminus Z\subset U\cap Y^0$ be a Stein open subset.
    For $u|_W\in H^0(W,\mathcal{E}^q)$, we can write
    $$\widetilde{u|_W}=\frac{c_{n-q}}{q!}\omega^q\wedge\sigma_{u|_W}\wedge f^*dt \quad\text{and}\quad 
    *_\omega\widetilde{u|_W}=\sigma_{u|_W}\wedge f^*dt.$$
    Thanks to Theorem \ref{thm:harmonic representative in Qing-Zhou} (6), these $\sigma_{u|_W}$ are compatible when we vary Stein open sets $W\subset U\setminus Z$.
    Thus, we obtain $\sigma_{U\setminus Z}\wedge f^*dt\in H^0(X_U\setminus f^{-1}(Z),\Omega_X^{n-q}\otimes L\otimes\mathcal{I}(h))$ 
    such that $\sigma_{U\setminus Z}\wedge f^*dt=\sigma_{u|_W}\wedge f^*dt$ on $X_W$ for any Stein open $W\subset U\setminus Z$.
    Thanks to the integrability and Proposition~\ref{prop sec 4:norm equality of section}, 
    the form $\sigma_{U\setminus Z}\wedge f^*dt$ extends to a holomorphic form $G\in H^0(X_U,\Omega_X^{n-q}\otimes L\otimes\mathcal{I}(h))$.
    The $\bar\partial$-closed $(n,q)$-form $\frac{c_{n-q}}{q!}\omega^q\wedge G$ on $X_U$ defines a cohomology class in
    $$H^q(X_U,K_X\otimes L\otimes\mathcal{I}(h))\cong H^0(U,R^qf_*(K_X\otimes L\otimes\mathcal{I}(h)))\cong H^0(U,\mathcal{E}^q).$$
    Denote by $u'$ the corresponding section. 
    For each Stein open $W\subset U\setminus Z$, we have
    $$\frac{c_{n-q}}{q!}\omega^q\wedge G=\frac{c_{n-q}}{q!}\omega^q\wedge\sigma_{u|_W}\wedge f^*dt=\widetilde{u|_W}.$$
    Hence $u'|_W=u|_W$.
    Varying $W\subset U\setminus Z$, we have $u'|_{U\setminus Z}=u\in H^0(U\setminus Z,\mathcal{E}^q)$.
    As $\mathcal{E}^q$ is torsion free, such an extension $u'$ is unique.
    
\end{proof}
\begin{lemma} \label{lemma sec 4:find convergent subsequence}
    Let $U\subset Y$ be a Stein open subset with coordinates $(t_1,\ldots,t_m)$ and $U_j\Subset U$ open subsets such that 
    every compact subset $K$ in $U$ is contained in $U_j$ for all sufficiently large $j$.
    Suppose $u_j\in H^0(U_j,\mathcal{E}^q)$ satisfies
    $$\sup_j\int_{U_j\cap Y^0}|u_j|^2_HdV_t<+\infty.$$
    Then there is a subsequence (still denoted by $\{u_j\}$) and a section $u\in H^0(U,\mathcal{E}^q)$ such that $u_j$ converges to $u$ uniformly on every compact subset $K$ in $U\cap Y_{\mathcal{E}^q}$ and
    $$\int_{U\cap Y^0}|u|^2_HdV_t\leq\varliminf_{j\rightarrow+\infty}\int_{U_j\cap Y^0}|u_j|^2_HdV_t.$$
\end{lemma}
\begin{proof}
    Choose a subsequence of $u_j$ (still denoted by $u_j$) such that 
    $$\lim_{j\rightarrow\infty}\int_{U_j\cap Y^0}|u_j|^2_HdV_t=\varliminf_{j\rightarrow+\infty}\int_{U_j\cap Y^0}|u_j|^2_HdV_t=:L.$$ 
    
    Let $\{e_\alpha^q\}_{\alpha=1}^{\rk\mathcal{E}^q}$ be a local frame of $\mathcal{E}^q$ on $U'\Subset U\cap Y_{\mathcal{E}^q}$ 
    and $u_j(z)=\sum_{\alpha}a_{\alpha,j}(z)e_\alpha^q$.
    Then by Lemma \ref{lemma sec 4:boundedness of lambda(u)}, for $U''\Subset U'$, there is a constant $C_{U'',U'}$ such that 
    $$\sup_{U''}\sum_{\alpha}|a_{\alpha,j}|^2\leq C_{U'',U'}\int_{U'\cap Y^0}|u_j|^2_HdV_t
    \leq C_{U'',U'}\sup_j\int_{U_j\cap Y^0}|u_j|^2_HdV_t<+\infty.$$
    
    By Montel's theorem and a diagonal argument, there is a subsequence (still denoted by $\{u_j\}$) and a section $u^0\in H^0(U\cap Y_{\mathcal{E}^q},\mathcal{E}^q)$ 
    such that $u_j$ converges to $u^0$ uniformly on every compact subset.
    Then for a relatively compact exhaustion $\Omega_j$ of $U\cap Y_{\mathcal{E}^q}$, Fatou's lemma yields
    \begin{align*}
        \int_{\Omega_k\cap Y^0}|u^0|^2_HdV_t\leq\varliminf_{j\rightarrow\infty}\int_{\Omega_k\cap Y^0}|u_j|^2_HdV_t
        \leq\varliminf_{j\rightarrow\infty}\int_{U_j\cap Y^0}|u_j|^2_HdV_t=L.
    \end{align*}
    Letting $k$ tend to $+\infty$, we have 
    $$\int_{U\cap Y^0}|u^0|^2_HdV_t\leq L.$$
    Take $Z=U\setminus Y^0$. 
    Then by Lemma \ref{lemma sec 4:extend to Y}, we obtain the desired section $u\in H^0(U,\mathcal{E}^q)$ by extending $u^0|_{U\cap Y^0}$ across $U\setminus Y^0$.
    
\end{proof}

Then we can prove Theorem \ref{MainThm2: Positivity of higher direct images} (2).
\begin{theorem} \label{thm:MEP}
    The metric $\widetilde{H}$ satisfies the minimal extension property.
\end{theorem}
\begin{proof}
    Take the analytic subset $Z=Y\setminus Y^0$ in Definition \ref{def:MEP}.
    Let $\imath:\mathbb{B}^m\rightarrow Y$ be an embedding of the open unit ball with $y=\imath(0)\in Y^0$, and let $v\in\mathcal{E}^q_y$ satisfy $|v|_{\widetilde{H}_y}=1$.
    It is enough to find a section $u\in H^0(\mathbb{B}^m,\mathcal{E}^q)$ such that (omit the pullback $\imath^*$) 
    $$u(0)=v\quad\text{and}\quad \int_{\mathbb{B}^m\cap Y^0}|u|^2_{\widetilde{H}}d\lambda_m\leq \Vol(\mathbb{B}^m).$$
    
    Let $0\in U\Subset\mathbb{B}^m\cap Y^0$ be a small Stein open set. 
    Let $\{e_\alpha^q\}_{\alpha=1}^{\rk\mathcal{E}^q}$ be a local frame of $\mathcal{E}^q$ on $U$ and $a=(a_1,\ldots,a_{\rk\mathcal{E}^q})\in\mathbb{C}^{\rk\mathcal{E}^q}$.
    Define a dual section $\lambda_a\in H^0(U,(\mathcal{E}^q)^*)$ associated to $a$ by 
    $$\lambda_a(\sum_{\alpha}b_\alpha e_\alpha^q)=\sum_{\alpha}\bar{a_\alpha}b_\alpha.$$
    Then $|\lambda_a(z)|^2_{\widetilde{H}^*}=a^*\widetilde{H}^*(z)a$.
    By Theorem \ref{thm:Griffiths positivity}, $\varphi_a(z):=|\lambda_a(z)|^2_{\widetilde{H}^*}$ is psh.
    For any fixed $a$ and $\varepsilon>0$, we have 
    $\varphi_a(z)\leq\varphi_a(0)+\varepsilon$ near $0$.
    For $r>0$ small enough, by the sub-mean inequality, we have
    \begin{align*}
        \int_{B(0,r)}|\varphi_a(z)-\varphi_a(0)|d\lambda_m(z) 
        =&\,2\int_{B(0,r)}(\varphi_a(z)-\varphi_a(0))^+d\lambda_m(z)  \\
        &-\int_{B(0,r)}\varphi_a(z)-\varphi_a(0)d\lambda_m(z)  \\
        \leq&\,3\varepsilon\Vol(B(0,r)).
    \end{align*}
    Applying this to linear combinations of vectors in a basis of $\mathbb{C}^{\rk\mathcal{E}^q}$, by the polarization identity, we obtain
    \begin{equation}\label{equation sec 4:estimate H* at any point}
        \lim_{r\rightarrow0}\frac{1}{\Vol(B(0,r))}\int_{B(0,r)}\|\widetilde{H}^*(z)-\widetilde{H}^*(0)\|d\lambda_m(z)=0.
    \end{equation}
    
    Define $U_L:=U\cap Y_L\cap\{\widetilde{H}=H\}$.
    By \eqref{equation sec 4:estimate H* at any point}, there is a sequence $y_j\in U_L$ such that 
    $$y_j\rightarrow 0\quad\text{and}\quad \widetilde{H}^*(y_j)\rightarrow\widetilde{H}^*(0).$$
    Since $|v|_{\widetilde{H}_0}=1$, after identifying the fibers of $\mathcal{E}^q$ with $\mathbb{C}^{\rk\mathcal{E}^q}$ via the frame $e_\alpha$,
    we can find a vector $a\in\mathbb{C}^{\rk\mathcal{E}^q}$ such that 
    $$v=\widetilde{H}^*(0)a \quad\text{and}\quad a^*\widetilde{H}^*(0)a=1$$
    by basic linear algebra.
    Define $v_j:=\widetilde{H}^*(y_j)a\in\mathcal{E}^q_{y_j}$.
    Here $\widetilde{H}^*(y_j)$ is positive definite since $y_j\in U_L$.
    We have 
    $$v_j\rightarrow v\quad\text{and}\quad |v_j|^2_{\widetilde{H}_{y_j}}=a^*\widetilde{H}^*(y_j)a\rightarrow 1.$$
    Put $r_j:=1-|y_j|-1/j$ and $U_j:=B(y_j,r_j)\Subset\mathbb{B}^m$.
    Then every compact subset $K$ in $\mathbb{B}^m$ is contained in $U_j$ for all sufficiently large $j$.
    By Lemma \ref{lemma sec 4:find u s.t. u(y)=v}, there exists $u_j\in H^0(U_j,\mathcal{E}^q)$ such that
    $$u_j(y_j)=v_j\quad\text{and}\quad
    \int_{U_j\cap Y^0}|u_j|^2_{H}d\lambda_m\leq \Vol(U_j)|v_j|^2_{H_{y_j}}.$$
    Then by Lemma \ref{lemma sec 4:find convergent subsequence}, there is a subsequence (still denoted by $\{u_j\}$) and a section $u\in H^0(\mathbb{B}^m,\mathcal{E}^q)$ 
    such that $u_j$ converges to $u$ uniformly on every compact subset $K$ in $\mathbb{B}^m\cap Y_{\mathcal{E}^q}$ and
    $$\int_{\mathbb{B}^m\cap Y^0}|u|^2_Hd\lambda_m\leq\varliminf_{j\rightarrow+\infty}\int_{U_j\cap Y^0}|u_j|^2_Hd\lambda_m
    \leq\Vol(\mathbb{B}^m).$$
    Thus $u(0)=\lim u_j(y_j)=\lim v_j=v$.
    Since $\widetilde{H}=H$ a.e., $\widetilde{H}$ satisfies the minimal extension property.
    
\end{proof}

\vspace{20pt}

\section{Singular Nakano semi-positivity} \label{Section:Nakano positivity}

The goal of this section is to prove the singular Nakano semi-positivity (Theorem \ref{MainThm2: Positivity of higher direct images} (3)).
Let us first recall the construction in Section \ref{subsection:Definition of Hodge metrics}.

Let $U\subset Y^0$ be a small Stein open subset with coordinates $(t_1,\ldots,t_m)$.
The morphism $\alpha^q$ induces a map
$$\iota^{-1}\circ\alpha^q\circ (f_*)^{-1}:H^0(U,\mathcal{E}^q)\cong H^q(X_U,K_{X/Y}\otimes L\otimes\mathcal{I}(h))
\longrightarrow \mathcal{H}^{n,q}(X_U,L,h).$$
Let $\{e_\alpha^q\}_{\alpha=1}^{\rk\mathcal{E}^q}$ be a local frame of $\mathcal{E}^q$ on $U$ and 
$\widetilde{e}_\alpha^q:=\iota^{-1}\circ\alpha^q\circ (f_*)^{-1}(e_\alpha^q)$.
Moreover, by Theorem \ref{thm:harmonic representative in Qing-Zhou}, for $[\sigma_\alpha^q]:=S^q(\widetilde{e}_\alpha^q)=S^q_U\circ (f_*)^{-1}(e_\alpha^q)$, 
we have
$$\widetilde{e}_\alpha^q=\frac{c_{n-q}}{q!}\omega^q\wedge\sigma^q_\alpha\wedge f^*dt.$$
Then for any $0\leq p\leq m$, we can define a morphism 
\begin{align*}
    T_{p,q}:&\,\Gamma(U,\mathscr{E}^{m,p}\otimes \mathcal{E}^q)\longrightarrow 
    \Gamma(X_U,\mathscr{E}^{n,p+q}\otimes L\otimes\mathcal{I}(h))        \\
    &\sum_{\alpha,|J|=p}g_{\alpha J}\,e_\alpha^qd\bar{t}_J\wedge dt 
    \longmapsto\sum_{\alpha,|J|=p}(g_{\alpha J}\circ f)f^*d\bar{t}_J\wedge\widetilde{e}_\alpha^q.
\end{align*}
It is easy to see that $T_{0,q}(e_\alpha^q\otimes dt)=\widetilde{e}_\alpha^q$ and $\bar\partial T_{p,q}=T_{p+1,q}\bar\partial$ with $T_{m+1,q}=0$.
By Theorem \ref{thm:harmonic representative in Qing-Zhou} (3)(6), this induces a morphism between sheaf complexes
$$T^\bullet:\mathscr{C}^\bullet:=\bigoplus_{q=0}^{n-m}\mathscr{E}^{m,\bullet-q}\otimes\mathcal{E}^q\longrightarrow \mathscr{D}^\bullet:=f_*\mathscr{L}^\bullet_h.$$
Here $\mathscr{E}^{m,k-q}=0$ if $k-q<0$.

\subsection{Construction of a suitable dual form}

By a cohomological duality argument (cf. \cite[Section~3]{Ber12}), we construct an $L^*$-valued form $\beta_\lambda$ to realize a section $\lambda\in H^0(U,(\mathcal{E}^q)^*)$ as an integral functional on forms on $X_U$.
This helps us to descend $\bar\partial$-equations on $X_U$ to $U$ (cf. \cite[Theorem 3.2, Step 4]{IMW24}).

\begin{lemma} \label{lemma sec 5:topological isomorphism}
    The morphism $T^\bullet:\mathscr{C}^\bullet\rightarrow\mathscr{D}^\bullet$ is a quasi-isomorphism.
    For every open set $U\subset Y^0$, this gives a topological isomorphism
    $$H^k(T^\bullet(U)):H^k(\mathscr{C}^\bullet(U))\rightarrow H^k(\mathscr{D}^\bullet(U)).$$
    Here $\mathscr{C}^\bullet(U)$ is endowed with $C^\infty$ topology and $\mathscr{D}^\bullet(U)$ is endowed with $L^2$ topology introduced in Section \ref{Section:Preliminary}.
\end{lemma}
\begin{proof}
    For fixed $0\leq k\leq n-m$ and small Stein open $V\subset Y^0$, we have 
    $\mathscr{D}^\bullet(V)=\Gamma(X_V,\mathscr{L}^\bullet_{h})$.
    By Lemma \ref{lemma:topological isomorphism 1}, we obtain 
    $$H^k(\mathscr{D}^\bullet(V))\cong H^k(X_V,K_X\otimes L\otimes\mathcal{I}(h))\cong H^0(V,K_Y\otimes\mathcal{E}^k).$$
    Therefore, 
    \begin{align*}
        \mathscr{H}^k(\mathscr{D}^\bullet)_y\cong\varinjlim_{y\in V}H^k(\mathscr{D}^\bullet(V))
        \cong\varinjlim_{y\in V}H^k(X_V,K_X\otimes L\otimes\mathcal{I}(h))\cong (K_Y\otimes\mathcal{E}^k)_y.
    \end{align*}
    By Lemma \ref{lemma:compute group by smooth forms}, we also have $\mathscr{H}^k(\mathscr{C}^\bullet)\cong K_{Y}\otimes\mathcal{E}^k$.
    By the definition of $T^\bullet$, we know $\mathscr{H}^k(T^\bullet)=\Id_{K_Y\otimes\mathcal{E}^k}$.
    Thus, $T^\bullet$ is a quasi-isomorphism.
    
    By \cite[Chapter IV, Corollary (12.6) and formula (12.9)]{DemBig}, we have
    \begin{align*}
        H^k(\mathscr{C}^\bullet(U))\cong\mathbb{H}^k(U,\mathscr{C}^\bullet)\cong \mathbb{H}^k(U,\mathscr{D}^\bullet)\cong H^k(\mathscr{D}^\bullet(U)).
    \end{align*}
    It is easy to see that $T^\bullet$ is a continuous morphism.
    Then by Lemma \ref{lemma:topological isomorphism between complexes}, $H^k(T^\bullet)$ is a topological isomorphism.
    
\end{proof}

\begin{lemma}\label{lemma sec 5:construct beta-lambda}
    Let $U'\Subset U\Subset Y^0$ be small Stein domains and $\lambda\in H^0(U,(\mathcal{E}^q)^*)$.
    There is an $L^*$-valued form $\beta_\lambda\in L^{0,n-m-q}_{(2)}(X_{U'},L^*)_{h^*,\omega}$ satisfying the following properties.
    \begin{enumerate}
        \item[$(1)$] For every compactly supported form $v\in \operatorname{Dom}\bar\partial \text{ in } L^{n,m+q-1}_{(2)}(X_{U'},L)_{h,\omega}$,
        $$\int_{X_{U'}}\bar\partial v\wedge\beta_\lambda=0.$$
        \item[$(2)$] For every $e_\alpha^q$, 
        $$f_*(\widetilde{e}_\alpha^q\wedge\beta_\lambda)=\lambda(e_\alpha^q)dt$$
        in the sense of currents.
    \end{enumerate}
\end{lemma}
\begin{proof}
    Put $V=U\setminus\overline{U'}$.
    Consider the relative complexes
    \begin{align*}
        R^k(\mathscr{C}^\bullet):=\mathscr{C}^k(U)\oplus\mathscr{C}^{k-1}(V)\quad\text{with}\quad d_{\mathscr{C}}(a,b)=(\bar\partial a,a|_V-\bar\partial b),    \\
        R^k(\mathscr{D}^\bullet):=\mathscr{D}^k(U)\oplus\mathscr{D}^{k-1}(V)\quad\text{with}\quad d_{\mathscr{D}}(a,b)=(\bar\partial a,a|_V-\bar\partial b).
    \end{align*} 
    The morphism $T$ induces a continuous morphism of Fr\'echet complexes
    $$T_{\rel}:R^\bullet(\mathscr{C}^\bullet)\longrightarrow R^\bullet(\mathscr{D}^\bullet), \quad (a,b)\longmapsto (Ta,Tb).$$
    Note that we have a short exact sequence of complexes for $\mathscr{C}^\bullet$ (also $\mathscr{D}^\bullet$)
    \begin{align*}
        0\rightarrow(\mathscr{C}^{\bullet-1}(V),-\bar\partial)\xrightarrow{ b\mapsto (0,b) }
        R^\bullet(\mathscr{C}^\bullet)\xrightarrow{ (a,b)\mapsto a }
        (\mathscr{C}^{\bullet}(U),\bar\partial)\rightarrow 0.
    \end{align*}
    Consider the associated long exact sequence
    \begin{equation*}
        H^{k-1}(\mathscr{C}^{\bullet}(U))\rightarrow H^{k-1}(\mathscr{C}^{\bullet}(V))
        \rightarrow H^k(R^\bullet(\mathscr{C}^\bullet))\rightarrow H^k(\mathscr{C}^{\bullet}(U))
        \rightarrow H^k(\mathscr{C}^{\bullet}(V)).
    \end{equation*}
    By the isomorphism in Lemma \ref{lemma sec 5:topological isomorphism}, the five lemma, and Lemma \ref{lemma:topological isomorphism between complexes}, we obtain a topological isomorphism 
    $$H^k(T_\rel):H^k(R^\bullet(\mathscr{C}^\bullet))\longrightarrow H^k(R^\bullet(\mathscr{D}^\bullet)).$$
    
    Choose a cutoff function $\chi\in C^\infty_c(U)$ such that $\chi=1$ on a neighborhood of $\overline{U'}$.
    For a relative cocycle $(a,b)\in R^{m+q}(\mathscr{C}^\bullet)$, denote its $\mathcal{E}^q$-components by 
    $$a_q\in\Gamma(U,\mathscr{E}^{m,m}\otimes\mathcal{E}^q), \quad 
    b_q\in\Gamma(V,\mathscr{E}^{m,m-1}\otimes\mathcal{E}^q).$$
    Note that we have $\bar\partial a_q=0$ and $a|_V=\bar\partial b$ since $(a,b)$ is $d_\mathscr{C}$-closed.
    Define a map
    $$L_\lambda:H^{m+q}(R^\bullet(\mathscr{C}^\bullet))\rightarrow\mathbb{C},\quad 
    [(a,b)]\longmapsto\int_U\lambda(\chi a_q+\bar\partial\chi\wedge b_q).$$
    
    We now check that $L_\lambda$ is a well-defined continuous linear functional.
    If $(a,b)=d_\mathscr{C}(c,d)=(\bar\partial c,c|_V-\bar\partial d)$, we have 
    $$\chi a_q+\bar\partial\chi\wedge b_q=\chi\bar\partial c_q+\bar\partial\chi\wedge(c_q-\bar\partial d_q)
    =\bar\partial(\chi c_q+\bar\partial\chi\wedge d_q).$$
    Since $\lambda\in H^0(U,(\mathcal{E}^q)^*)$, Stokes' formula implies that 
    $$\int_U\lambda(\chi a_q+\bar\partial\chi\wedge b_q)=0.$$
    Hence $L_\lambda$ is well-defined.
    Similarly, it is independent of the cutoff function $\chi$.
    Then we have a continuous linear functional $L_\lambda\circ H^{m+q}(T_\rel)^{-1}$ on $H^{m+q}(R^\bullet(\mathscr{D}^\bullet))$.
    
    Consider a subspace of a Hilbert space
    $$Z_c:=\{u\in L^{n,m+q}_{(2)}(X_{U'},L)_{h,\omega}~|~ \supp u\Subset X_{U'}, \, \bar\partial u=0\}.$$
    For $u\in Z_c$, $u$ extends to $X_U$ by zero and $$\bar\partial u=0, \quad u|_{X_V}=0.$$
    Thus, $(u,0)$ is a relative cocycle and defines a class $[(u,0)]\in H^{m+q}(R^\bullet(\mathscr{D}^\bullet))$.
    We then obtain a continuous linear functional
    $$F_\lambda: Z_c\longrightarrow\mathbb{C}, \quad u\longmapsto L_\lambda\circ H^{m+q}(T_\rel)^{-1}([(u,0)]).$$
    There is a constant $C>0$ such that 
    $$|F_\lambda(u)|\leq C\|u\|_{h,\omega} \quad\text{for } u\in Z_c.$$
    Then by the Hahn-Banach theorem, $F_\lambda$ can be extended to a continuous linear functional $\widetilde{F}_\lambda$ on $L^{n,m+q}_{(2)}(X_{U'},L)_{h,\omega}$.
    Then by the Riesz representation theorem, there is an $L$-valued form $w_\lambda\in L^{n,m+q}_{(2)}(X_{U'},L)_{h,\omega}$ such that 
    $$\widetilde{F}_\lambda(u)=\llangle u,w_\lambda \rrangle_{h,\omega}=\int_{X_{U'}}\langle u,w_\lambda \rangle_{h,\omega}dV_\omega.$$
    By Proposition \ref{prop:computation}, for the $L^*$-valued form $\beta_\lambda:=\sharp w_\lambda\in L^{0,n-m-q}_{(2)}(X_{U'},L^*)_{h^*,\omega}$, we have
    $$\widetilde{F}_\lambda(u)=\llangle u,w_\lambda \rrangle_{h,\omega}=\int_{X_{U'}}u\wedge\beta_\lambda.$$
    In particular, 
    $$F_\lambda(u)=\int_{X_{U'}}u\wedge\beta_\lambda\quad\text{for } u\in Z_c.$$
    
    For $v\in \operatorname{Dom}\bar\partial \text{ in } L^{n,m+q-1}_{(2)}(X_{U'},L)_{h,\omega}$ with $\supp v\Subset X_{U'}$, we have 
    $(\bar\partial v,0)=d_\mathscr{D}(v,0)$. 
    Thus the cohomology class $[(\bar\partial v,0)]=0\in H^{m+q}(R^\bullet(\mathscr{D}^\bullet))$.
    Hence 
    $$\int_{X_{U'}}\bar\partial v\wedge\beta_\lambda=F_\lambda(\bar\partial v)=0.$$
    
    For any test form $\xi\in\Gamma_c(U',\mathscr{E}^{0,m})$, we have $\widehat{\xi}:=\xi\wedge dt\otimes e_\alpha^q
    \in\Gamma_c(U,\mathscr{E}^{m,m}\otimes\mathcal{E}^q)$ by zero extension.
    Consider $T_{m,q}(\widehat{\xi})=f^*\xi\wedge\widetilde{e}_\alpha^q\in\Gamma_c(X_U,\mathscr{E}^{n,m+q}\otimes L\otimes\mathcal{I}(h))$.
    We have $$H^{m+q}(T_\rel)^{-1}([(T_{m,q}(\widehat{\xi}),0)])=[(\widehat{\xi},0)].$$
    Therefore, 
    \begin{align*}
        \int_{X_{U'}}f^*\xi\wedge\widetilde{e}_\alpha^q\wedge\beta_\lambda=F_\lambda(T_{m,q}(\widehat{\xi}))=L_\lambda([(\widehat{\xi},0)])=\int_{U'}\xi\wedge\lambda(e_\alpha^q)dt.
    \end{align*}
    This means that $f_*(\widetilde{e}_\alpha^q\wedge\beta_\lambda)=\lambda(e_\alpha^q)dt$
    in the sense of currents.
    
\end{proof}

We now recall the vertical and horizontal decomposition (cf. \cite{BPW22,Sch12}).
This is needed in the optimal estimate for $q\geq 1$.
Since for an $(n,0)$-form $u$, $|u|^2_\omega dV_\omega$ is independent of $\omega$, this decomposition was not used for $q=0$ in \cite{DNWZ23,IMW24}.

For a small Stein neighborhood $y\in U\subset Y^0$ with coordinates $(t_1,\ldots,t_m)$, we can take local coordinates $(z_1,\ldots,z_{n-m})$ of the smooth fiber $X_y=f^{-1}(y)$ 
so that $(z_1,\ldots,z_{n-m},f^*t_1,\ldots,f^*t_m)=(z_1,\ldots,z_{n-m},t_1,\ldots,t_m)$ give local coordinates on $X_U$.
Define smooth vector bundles 
\begin{align*}
    \mathcal{V}:=\operatorname{Ker}(df:T_X\rightarrow f^*T_Y),\quad \mathcal{H}:=\{v\in T_X~|~\omega(v,\bar{u})=0, u\in\mathcal{V}\}=\mathcal{V}^{\perp_\omega}.
\end{align*}
Then we have an orthogonal decomposition with respect to $\omega$
$$T_X=\mathcal{V}\oplus\mathcal{H} \quad\text{and}\quad df|_{\mathcal{H}}:\mathcal{H}\xrightarrow{ \cong }f^*T_Y.$$
Write the Hermitian matrix of $\omega$ in these coordinates as $(g_{i\bar{j}})$.
For each $\frac{\partial}{\partial t_j}$, we have a horizontal lift 
$$h_j=\frac{\partial}{\partial t_j}-\sum_{k=1}^{n-m}a_j^k\frac{\partial}{\partial z_k}$$
where $a_j^k$ is given by $\sum_{k=1}^{n-m}a_j^k g_{z_k\bar{z}_l}=g_{t_j\bar{z}_l}$, $l=1,\ldots,n-m$.
This implies that 
$$\langle h_j,\frac{\partial}{\partial z_l} \rangle_\omega=0.$$
Consider the dual vertical forms
$\zeta^k:=dz_k+\sum_{j=1}^ma_j^k dt_j$.
We then have
\begin{align*}
    \zeta^k(h_j)=0, \quad \zeta^k(\frac{\partial}{\partial z_l})=\delta_{kl}, 
    \quad\text{and}\quad \zeta^k|_{X_y}=dz_k.
\end{align*}
This gives a decomposition
\begin{align*}
    \omega=\omega_V+\omega_H \quad\text{where } \omega_V=\sqrt{-1}\sum_{k,l=1}^{n-m}g_{k\bar{l}}\zeta^k\wedge\bar{\zeta}^l \text{ and }
    \omega_H=\sqrt{-1}\sum_{i,j=1}^{m}c_{i\bar{j}}dt_i\wedge d\bar{t}_j.
\end{align*}
Here $\omega_V$ is vertical with $\omega_V|_{X_y}=\omega_y$, $\omega_H$ is horizontal, and $c_{i\bar{j}}=g_{t_i\bar{t}_j}-\sum_{k=1}^{n-m}a_i^kg_{z_k\bar{t}_j}$.
For $r,s,\mu,\nu\geq 0$, we can define the smooth subbundle and the projection
$$\Pi_{r,s}^{\mu,\nu}:\bigwedge^{\mu+\nu,r+s}T_X^*\otimes L\longrightarrow
\mathcal{B}_{r,s}^{\mu,\nu}:=\bigwedge^\mu\mathcal{V}^*\otimes\bigwedge^\nu\mathcal{H}^*
\otimes\bigwedge^r\overline{\mathcal{V}}^*\otimes\bigwedge^s\overline{\mathcal{H}}^*\otimes L.$$

Consider the vertical part of $\beta_\lambda$, that is, $\beta_{\lambda,\ver}:=\Pi^{0,0}_{n-m-q,0}\beta_\lambda$ (replace $L$ by $L^*$).
For a vertical $(n-m,q)$-form $u$, denote $(n-m,q)$-form $u_y=u|_{X_y}$.
Define the fiber functional with respect to $\lambda$ by
$$\Psi_{\lambda,y}(u_y):=(-1)^{m(n-m-q)}\int_{X_y}u_y\wedge\beta_{\lambda,\ver}|_{X_y}.$$

\begin{lemma} \label{lemma sec 5:fiberwise functional}
    Under the assumptions in Lemma \ref{lemma sec 5:construct beta-lambda}, for almost every $y\in U'$,
    $\Psi_{\lambda,y}$ defines a continuous linear functional on 
    $$L^{n-m,q}_{(2)}(X_y,L_y)_{h_y,\omega_y}.$$
    We have
    $$\operatorname{Im}\bar\partial_y \textup{ in }L^{n-m,q}_{(2)}(X_y,L_y)_{h_y,\omega_y} \subset\operatorname{Ker}\Psi_{\lambda,y}.$$
    In particular, $\Psi_{\lambda,y}$ induces a functional on $\mathcal{E}^q_y\cong H^q(X_y,K_{X_y}\otimes L_y\otimes\mathcal{I}(h_y))$.
    Moreover, 
    $$\Psi_{\lambda,y}(u_y)=\lambda(y)([u_y]) \quad\text{for every } u_y\in\operatorname{Ker}\bar\partial\textup{ in }L^{n-m,q}_{(2)}(X_y,L_y)_{h_y,\omega_y}.$$
\end{lemma}
\begin{proof}
    \medskip
    \textbf{Step 1: Show the continuity of $\Psi_{\lambda,y}$.}
    
    It is easy to see that for every $U''\Subset U'$, there is a constant $C_{U''}>0$ such that 
    $$\int_{U''}\|\beta_{\lambda,\ver}|_{X_y}\|^2_{h^*_y,\omega_y}dV_t(y)\leq C_{U''}\|\beta_\lambda\|^2_{X_{U''},h^*,\omega}<+\infty.$$
    Thus by Fubini's theorem, for almost every $y\in U'$, we have 
    $$\beta_{\lambda,\ver}|_{X_y}\in L^{0,n-m-q}_{(2)}(X_y,L^*_y)_{h^*_y,\omega_y}.$$ 
    Then by the Cauchy-Schwarz inequality, 
    $$|\Psi_{\lambda,y}(u_y)|\leq \|u_y\|_{h_y,\omega_y}\cdot\|\beta_{\lambda,\ver}|_{X_y}\|_{h^*_y,\omega_y}.$$
    Therefore, $\Psi_{\lambda,y}$ defines a continuous linear functional on 
    $L^{n-m,q}_{(2)}(X_y,L_y)_{h_y,\omega_y}.$
    
    Fix $U''\Subset U'$. 
    For a measurable family $v_y\in\operatorname{Dom}\bar\partial_y \text{ in } L^{n-m,q-1}_{(2)}(X_y,L_y)_{h_y,\omega_y}$ with
    $$ \int_{U''}\|v_y\|^2_{h_y,\omega_y}+\|\bar\partial_y v_y\|^2_{h_y,\omega_y}dV_t<+\infty,$$ 
    we can lift $v_y$ to a measurable vertical form $\widehat{v}$ on $X_{U''}$ by $\widehat{v}|_{X_y}=v_y.$
    More precisely, 
    in local submersion coordinates $(z_1,\ldots,z_{n-m},t_1,\ldots,t_m)$, write
    $$v_y=\sum_{|I|=q-1}v_I(z,y)dz_1\wedge\cdots\wedge dz_{n-m}\wedge d\bar{z}_I.$$
    The lift is $$\widehat{v}=\sum_{|I|=q-1}v_I(z,y)\zeta^1\wedge\cdots\wedge\zeta^{n-m}\wedge \bar{\zeta}^I,$$
    where $\zeta^k$ are the dual vertical forms defined above.
    
    For any $\chi\in C^\infty_c(U'',\mathbb{R})$, define an $(n,m+q-1)$-form on $X_{U''}$ by 
    $$\widetilde{v}=f^*\chi\cdot f^*dt\wedge f^*d\bar{t}\wedge\widehat{v}.$$
    We have 
    $$\bar\partial\widetilde{v}=f^*\chi\cdot f^*dt\wedge f^*d\bar{t}\wedge\widehat{w},$$
    where $\widehat{w}$ is the lift of a family $w_y:=\bar\partial_yv_y$.
    Therefore, $\widetilde{v},\bar\partial\widetilde{v}\in L^{n,\bullet}_{(2)}(X_{U'},L)_{h,\omega}$.
    By Lemma \ref{lemma sec 5:construct beta-lambda} and the definition of $\Psi_{\lambda,y}$, we have
    \begin{align*}
        0=\int_{X_{U'}}\bar\partial\widetilde{v}\wedge\beta_\lambda
        =(-1)^{m(n-m-q)}\int_{U''}\chi(y)\Psi_{\lambda,y}(w_y)dt\wedge d\bar{t}.
    \end{align*} 
    Since $\chi$ is arbitrary, we have $\Psi_{\lambda,y}(\bar\partial_yv_y)=0$ for almost every $y\in U''$.
    
    \medskip
    \textbf{Step 2: Construct a zero measure set independent of the family $v_y$. }
    
    Let $h=\rho h_0$ for some smooth metric $h_0$ on $X_{U''}$.
    There is a constant $C$ such that $\rho\geq C>0$.
    Define the Hilbert space
    $$\mathscr{K}_y=L^{n-m,q-1}_{(2)}(X_y,L_y)_{h_y,\omega_y}\oplus L^{n-m,q}_{(2)}(X_y,L_y)_{h_y,\omega_y}$$
    and the graph
    $$\Gamma_y:=\{(v_y,\bar\partial_y v_y)\in\mathscr{K}_y\} \text{ with norm }\|(v_y,\bar\partial_yv_y)\|^2_{G_y}:=\|v_y\|^2_{h_y,\omega_y}+\|\bar\partial_yv_y\|^2_{h_y,\omega_y}.$$
    We now construct a countable family of measurable sections $(v^{(k)}_y,\bar\partial_yv^{(k)}_y)\in\Gamma_y$ such that 
    $$\|(v^{(k)}_y,\bar\partial_yv^{(k)}_y)\|^2_{G_y}\leq 1\quad\text{and}\quad
    \overline{\linearspace\{(v^{(k)}_y,\bar\partial_yv^{(k)}_y)~|~k\geq 1\}}=\Gamma_y.$$
    First, the space of smooth $L$-valued relative $(n-m,q)$-forms with the topology of $C^\infty$ convergence on compact subsets is a separable Fr\'echet space.
    Since a smooth form on $X_y$ can extend to a neighborhood of $X_y$ smoothly, the restriction map is continuous and surjective.
    Therefore, we can choose a countable family of smooth $L$-valued relative $(n-m,q)$-forms $\xi_j$ on $X_{U''}$ such that
    $\{\xi_j|_{X_y}\}_{j\geq 1}$ is dense in $\Gamma(X_y,\mathscr{E}^{n-m,q}\otimes L_y)$ with respect to the $C^\infty$ topology for every $y$.
    
    Let $\bar\partial^*_{y,0}$ be the Hilbert adjoint (equivalently, formal adjoint since $h_0|_{X_y}$ is smooth) of the $\bar\partial$ operator with respect to $h_0|_{X_y}$ and $\omega_y$.
    Define continuous linear functionals on $\mathscr{K}_y$ by 
    $$K_{j,y}(v_y,w_y):=\llangle w_y,\xi_j|_{X_y} \rrangle_{h_0|_{X_y},\omega_y}
    -\llangle v_y,\bar\partial^*_{y,0}\xi_j|_{X_y} \rrangle_{h_0|_{X_y},\omega_y} \quad\text{for }(v_y,w_y)\in\mathscr{K}_y.$$
    Since $\{\xi_j|_{X_y}\}_{j\geq 1}$ is dense, we have 
    $$\Gamma_y=\bigcap_{j}\operatorname{Ker}K_{j,y}.$$
    Moreover, one can check that for $$\varphi_{j,y}:=(-(\rho|_{X_y})^{-1}\bar\partial^*_{y,0}\xi_j|_{X_y},(\rho|_{X_y})^{-1}\xi_j|_{X_y}),$$ 
    we have 
    $$\|\varphi_{j,y}\|^2_{\mathscr{K}_y}=\int_{X_y}(\rho|_{X_y})^{-1}(|\bar\partial^*_{y,0}\xi_j|_{X_y}|^2_{h_0|_{X_y},\omega_y}
    +|\xi_j|_{X_y}|^2_{h_0|_{X_y},\omega_y})dV_{\omega_y}<+\infty$$
    and 
    $$K_{j,y}(v_y,w_y)=\llangle (v_y,w_y),\varphi_{j,y} \rrangle_{\mathscr{K}_y,h_y,\omega_y}.$$
    This implies that 
    $$\Gamma_y^\perp=\overline{\linearspace\{\varphi_{j,y}~|~j\geq 1\}}.$$
    By Gram-Schmidt orthogonalization process, we obtain a measurable family $\{\phi_{j,y}\}$ from $\{\varphi_{j,y}\}$.
    The orthogonal projection $P_y:\mathscr{K}_y\rightarrow\Gamma_y$ is given by 
    $$P_y((v_y,w_y))=(v_y,w_y)-\sum_{j\geq 1}\llangle (v_y,w_y),\phi_{j,y} \rrangle_{\mathscr{K}_y}\phi_{j,y}.$$
    
    As in the choice of $\{\xi_j\}$, we can choose a countable family of smooth pairs
    $$s_{k,y}=(s_{k,y}^{q-1},s_{k,y}^q)$$
    such that 
    $$\overline{\linearspace\{s_{k,y}~|~k\geq1\}}=L^{n-m,q-1}_{(2)}(X_y,L_y)_{h_0|_{X_y},\omega_y}\oplus L^{n-m,q}_{(2)}(X_y,L_y)_{h_0|_{X_y},\omega_y}.$$
    Define 
    $$s_{k,y}':=\frac{(\rho|_{X_y})^{-1/2}s_{k,y}}{1+\|s_{k,y}\|_{h_0|_{X_y},\omega_y}}.$$
    We have 
    $$\|s_{k,y}'\|^2_{\mathscr{K}_y}\leq 1\quad\text{and}\quad 
    \overline{\linearspace\{s_{k,y}'~|~k\geq1\}}=\mathscr{K}_y.$$
    Consider $(v_y^{(k)},w_y^{(k)})=P_y(s_{k,y}')\in\Gamma_y$.
    We then obtain a countable family of measurable sections $(v^{(k)}_y,\bar\partial_yv^{(k)}_y)\in\Gamma_y$ such that 
    $$\|(v^{(k)}_y,\bar\partial_yv^{(k)}_y)\|^2_{G_y}\leq 1,\quad
    \overline{\linearspace\{(v^{(k)}_y,\bar\partial_yv^{(k)}_y)~|~k\geq 1\}}=\Gamma_y,$$
    and
    $$ \int_{U''}\|v^{(k)}_y\|^2_{h_y,\omega_y}+\|\bar\partial_y v^{(k)}_y\|^2_{h_y,\omega_y}dV_t<+\infty.$$ 
    
    Therefore, combining Step 1, we obtain that $\Psi_{\lambda,y}(\bar\partial_yv^{(k)}_y)=0$ for almost every $y\in U''$ and all $k\geq 1$.
    Fix such a $y$. 
    For any 
    $$v_y\in\operatorname{Dom}\bar\partial\text{ in }L^{n-m,q-1}_{(2)}(X_y,L_y)_{h_y,\omega_y},$$
    by density, there is a sequence
    $$(v'^{(k)}_y,\bar\partial_yv'^{(k)}_y)\in\linearspace\{(v^{(k)}_y,\bar\partial_yv^{(k)}_y)~|~k\geq 1\},$$
    such that
    $$\lim_{k\rightarrow\infty}(v'^{(k)}_y,\bar\partial_yv'^{(k)}_y)=(v_y,\bar\partial_yv_y).$$
    Therefore, 
    $$\Psi_{\lambda,y}(\bar\partial_yv_y)=\lim_{k\rightarrow\infty}\Psi_{\lambda,y}(\bar\partial_yv_y'^{(k)})=0.$$
    This means that 
    $$\operatorname{Im}\bar\partial_y \textup{ in }L^{n-m,q}_{(2)}(X_y,L_y)_{h_y,\omega_y} \subset\operatorname{Ker}\Psi_{\lambda,y}.$$
    In particular, $\Psi_{\lambda,y}$ induces a functional on $\mathcal{E}^q_y\cong H^q(X_y,K_{X_y}\otimes L_y\otimes\mathcal{I}(h_y))$ for $y$ satisfying the restriction condition.
    
    \medskip
    \textbf{Step 3: Show the equality.}
    
    By definition of $\widetilde{e}_\alpha^q$, we have 
    $$\widetilde{e}_\alpha^q=\frac{c_{n-q}}{q!}\omega^q\wedge\sigma^q_\alpha\wedge f^*dt
    =\frac{c_{n-q}}{q!}\omega_V^q\wedge\sigma^q_{\alpha,\ver}\wedge f^*dt,$$
    where $\sigma^q_{\alpha,\ver}:=\Pi^{n-m-q,0}_{0,0}\sigma^q_\alpha$ is the vertical part.
    Write $$\eta_\alpha:=\frac{c_{n-q}}{q!}\omega_V^q\wedge\sigma^q_{\alpha,\ver}.$$
    For any $X_y$ satisfying the restriction condition \eqref{condition:restriction condition}, $[\eta_\alpha|_{X_y}]=e^q_\alpha(y)$.
    We have 
    $$f_*(\widetilde{e}^q_\alpha\wedge\beta_\lambda)=(-1)^{m(n-m-q)}\left(\int_{X_y}\eta_\alpha|_{X_y}\wedge\beta_{\lambda,\ver}|_{X_y}\right)dt
    =\Psi_{\lambda,y}(\eta_\alpha|_{X_y})dt.$$
    On the other hand, Lemma \ref{lemma sec 5:construct beta-lambda} (2) gives
    $$f_*(\widetilde{e}^q_\alpha\wedge\beta_\lambda)=\lambda(e^q_\alpha)dt.$$
    Thus $\Psi_{\lambda,y}(\eta_\alpha|_{X_y})=\lambda(e^q_\alpha)(y)$ for almost every $y$.
    
    For every $u_y\in\operatorname{Ker}\bar\partial\textup{ in }L^{n-m,q}_{(2)}(X_y,L_y)_{h_y,\omega_y}$ with
    $$[u_y]=\sum_{\alpha}A_\alpha e^q_\alpha(y),$$
    there is $v_y$ such that 
    $$u_y-\sum_{\alpha}A_\alpha\eta_\alpha|_{X_y}=\bar\partial v_y.$$
    Therefore, we obtain
    $$\Psi_{\lambda,y}(u_y)=\sum_{\alpha}A_\alpha\Psi_{\lambda,y}(\eta_\alpha|_{X_y})=\sum_{\alpha}A_\alpha\lambda(e^q_\alpha)(y)=\lambda(y)([u_y]).$$

\end{proof}

\subsection{Proof of singular Nakano semi-positivity}

In this subsection, we prove that the Hodge metric satisfies the optimal $L^2$ estimates, that is, Theorem \ref{MainThm2: Positivity of higher direct images} (3), following the method of \cite{DNWZ23,IMW24}.
The key point is Step 3, descending the $\bar\partial$ equation to the base.

\begin{theorem}\label{thm:Nakano positivity}
    The singular Hermitian metric $H$ defined on $\mathcal{E}^q|_{Y^0}$ is singular Nakano semi-positive.
\end{theorem}
\begin{proof}
    Choose the following data
    \begin{itemize}
        \item[$\bullet$] a Stein coordinate domain $U\subset Y^0$ admitting a trivialization $\mathcal{E}^q|_U\cong U\times\mathbb{C}^{\rk\mathcal{E}^q}$,
        \item[$\bullet$] a K\"ahler form $\omega_U$ on $U$,
        \item[$\bullet$] a smooth psh function $\psi$ on $U$ with $\ddbar\psi>0$,
        \item[$\bullet$] a positive integer $p$ with $1\leq p \leq m$,
        \item[$\bullet$] a $\bar\partial$-closed $g\in L^{m,p}_{(2)}(U,\mathcal{E}^q)_{He^{-\psi},\omega_U}$ satisfying
        $$C_g:=\int_U\langle B_{\omega_U,\psi}^{-1}g,g \rangle_{H,\omega_U}e^{-\psi}dV_{\omega_U}<+\infty,$$
        where $B_{\omega_U,\psi}:=[\ddbar\psi\otimes\Id_{\mathcal{E}^q},\Lambda_{\omega_U}]$.
    \end{itemize}
    Our goal is to find $u\in L^{m,p-1}_{(2)}(U,\mathcal{E}^q)_{He^{-\psi},\omega_U}$ such that
    $\bar\partial u=g$ and 
    $$\int_U|u|^2_{H,\omega_U}e^{-\psi}dV_{\omega_U}\leq \int_U\langle B_{\omega_U,\psi}^{-1}g,g \rangle_{H,\omega_U}e^{-\psi}dV_{\omega_U}.$$
    
    Here $U$ is a small Stein open subset with coordinates $(t_1,\ldots,t_m)$.
    For a local frame $\{e_\alpha^q\}_{\alpha=1}^{\rk\mathcal{E}^q}$, the $\mathcal{E}^q$-valued $(m,p)$-form can be locally written as
    $$g=\sum_{|J|=p}g_Jd\bar{t}_J\wedge dt=\sum_{\alpha,|J|=p}g_{\alpha J}\,e_\alpha^qd\bar{t}_J\wedge dt,\quad\text{where }g_J=\sum_{\alpha}g_{\alpha J}e^q_\alpha.$$
    We have a $\bar\partial$-closed $L$-valued $(n,p+q)$-form $\widetilde{g}\in L^{n,p+q}_{(2,\loc)}(X_U,L)_{he^{-f^*\psi},\omega}$ by 
    $$\widetilde{g}:=T_{p,q}(g)=\sum_{\alpha,|J|=p}(g_{\alpha J}\circ f)f^*d\bar{t}_J\wedge\widetilde{e}_\alpha^q.$$
    Define the K\"ahler form $\omega_\varepsilon$ on $X_U$ by $\omega_\varepsilon:=\varepsilon\omega+ f^*\omega_U$ 
    and $B_\varepsilon:=[f^*\ddbar\psi,\Lambda_{\omega_\varepsilon}]$.
    
    \medskip
    \textbf{Step 1: Estimate of $\widetilde{g}$.}
    
    \begin{lemma} \label{lemma sec 5:Estimate of tilde-g}
        For every $\varepsilon>0$, $\widetilde{g}\in L^{n,p+q}_{(2)}(X_U,L)_{he^{-f^*\psi},\omega_\varepsilon}$.
        Moreover, the following estimates hold.
        \begin{align*}
            \varepsilon^q\|\widetilde{g}\|_{he^{-f^*\psi},\omega_\varepsilon}^2\leq \|g\|^2_{He^{-\psi},\omega_U}, \quad\text{and}\quad
            \varepsilon^q\int_{X_U}\langle B_\varepsilon^{-1}\widetilde{g},\widetilde{g}\rangle_{he^{-f^*\psi},\omega_\varepsilon}dV_{\omega_\varepsilon}\leq C_g.
        \end{align*}
    \end{lemma}
    \begin{proof}
        Let $0<\gamma_1\leq\cdots\leq\gamma_m$ be eigenvalues of $\ddbar\psi$ with respect to $\omega_U$.
        We now fix $y\in U$ and choose coordinates $(t_1,\ldots,t_m)$ around $y$ such that
        $$\omega_U(y)=\sqrt{-1}\sum_{j=1}^{m}dt_j\wedge d\bar{t}_j\quad\text{and}\quad
        \ddbar\psi(y)=\sqrt{-1}\sum_{j=1}^{m}\gamma_jdt_j\wedge d\bar{t}_j.$$
        For K\"ahler metric $\omega$, we have the decomposition $\omega=\omega_V+\omega_H$ via the vertical and horizontal decomposition.
        At $x\in X_y$, choose a vertical coframe $\zeta^1,\cdots,\zeta^{n-m}$ such that
        $$\omega_V=\sqrt{-1}\sum_{k=1}^{n-m}\zeta^k\wedge \bar {\zeta}^k.$$
        Then we have
        \begin{align*}
            \omega_\varepsilon=\sqrt{-1}\varepsilon\sum_{k=1}^{n-m}\zeta^k\wedge \bar{\zeta}^k
            +\sqrt{-1}\sum_{j=1}^{m}f^*dt_j\wedge f^*d\bar{t}_j
            +\varepsilon\omega_H|_{\mathcal{H}}.
        \end{align*}
        Define Hermitian forms 
        \begin{align*}
            \omega'=\omega_V+f^*\omega_U \quad\text{and}\quad \omega_\varepsilon'=\varepsilon\omega_V+f^*\omega_U\leq\omega_\varepsilon.
        \end{align*}
        At $x$, we have the expression
        \begin{align*}
            \omega'&=\sqrt{-1}\sum_{k=1}^{n-m}\zeta^k\wedge \bar{\zeta}^k+\sqrt{-1}\sum_{j=1}^{m}f^*dt_j\wedge f^*d\bar{t}_j,\\
            \omega_\varepsilon'&=\sqrt{-1}\varepsilon \sum_{k=1}^{n-m}\zeta^k\wedge \bar{\zeta}^k+\sqrt{-1}\sum_{j=1}^{m}f^*dt_j\wedge f^*d\bar{t}_j.
        \end{align*}
        We also define the operator $B':=[f^*\ddbar\psi,\Lambda_{\omega'}]$.
        Then 
        \begin{align*}
            dV_{\omega_\varepsilon'}=\varepsilon^{n-m}dV_{\omega'},\quad
            dV_{\omega'}=\frac{\omega_V^{n-m}}{(n-m)!}\wedge f^*dV_{\omega_U}, \quad
            \frac{\omega_V^{n-m}}{(n-m)!}|_{X_y}=dV_{\omega_y}.
        \end{align*}
        Write $\zeta:=\zeta^1\wedge\cdots\wedge\zeta^{n-m}$ and $dt=dt_1\wedge\cdots\wedge dt_m$.
        By definition of $\widetilde{e}_\alpha^q$, we have 
        $$\widetilde{e}_\alpha^q=\frac{c_{n-q}}{q!}\omega^q\wedge\sigma^q_\alpha\wedge f^*dt
        =\frac{c_{n-q}}{q!}\omega_V^q\wedge\sigma^q_{\alpha,\ver}\wedge f^*dt,$$
        where $\sigma^q_{\alpha,\ver}:=\Pi^{n-m-q,0}_{0,0}\sigma^q_\alpha$ is the vertical part.
        Write $$\eta_\alpha:=\frac{c_{n-q}}{q!}\omega_V^q\wedge\sigma^q_{\alpha,\ver}=\sum_{|I|=q}E_{\alpha I}\zeta\wedge\bar{\zeta}_I\quad\text{for some }E_{\alpha I}.$$
        For simplicity, we denote 
        $$G_{IJ}=\sum_{\alpha}f^*g_{\alpha J}E_{\alpha I} \quad\text{and}\quad \Theta_{IJ}=f^*d\bar{t}_J\wedge\zeta\wedge\bar{\zeta}_I\wedge f^*dt$$
        such that 
        $$\widetilde{g}=\sum_{\alpha,|J|=p}(g_{\alpha J}\circ f)f^*d\bar{t}_J\wedge\widetilde{e}_\alpha^q
        =\sum_{|I|=q,|J|=p}G_{IJ}\Theta_{IJ}.$$
        
        By the vertical and horizontal decomposition, it is easy to see
        $$\langle \Theta_{IJ},\Theta_{I'J'}\rangle_{\omega_\varepsilon'}=\varepsilon^{-(n-m)}\varepsilon^{-q}\delta_{II'}\delta_{JJ'}$$
        and
        $$B'\Theta_{IJ}=[f^*\ddbar\psi,\Lambda_{\omega_\varepsilon'}]\Theta_{IJ}=(\sum_{j\in J}\gamma_j)\Theta_{IJ}.$$
        In particular, we obtain
        $$B'^{-1}\widetilde{g}=\sum_{|I|=q,|J|=p}\frac{G_{IJ}}{\sum_{j\in J}\gamma_j}\Theta_{IJ}.$$
        This implies that 
        \begin{align*}
            |\widetilde{g}|^2_{h,\omega_\varepsilon'}e^{-f^*\psi}dV_{\omega_\varepsilon'}
            &=e^{-f^*\psi}\sum_{|I|=q,|J|=p}|G_{IJ}|_h^2\varepsilon^{-(n-m)-q}\cdot\varepsilon^{n-m}dV_{\omega'}  \\
            &=\varepsilon^{-q}e^{-f^*\psi}\sum_{|I|=q,|J|=p}|G_{IJ}|_h^2dV_{\omega'},
        \end{align*}
        and 
        \begin{align*} 
            \langle B'^{-1}\widetilde{g},\widetilde{g} \rangle_{h,\omega_\varepsilon'}e^{-f^*\psi}dV_{\omega_\varepsilon'}
            =\varepsilon^{-q}e^{-f^*\psi}\sum_{|I|=q,|J|=p}\frac{|G_{IJ}|_h^2}{\sum_{j\in J}\gamma_j}dV_{\omega'}.
        \end{align*}
        
        We now compute the norm and the inner product with respect to $H$.
        By definition, we have
        \begin{align*}
            H_{\alpha\bar{\beta}}(y)=\int_{X_y}\langle \eta_\alpha|_{X_y},\eta_\beta|_{X_y} \rangle_{h_y,\omega_y}dV_{\omega_y}
            =\int_{X_y}\sum_{|I|=q}\langle E_{\alpha I},E_{\beta I} \rangle_{h_y}dV_{\omega_y}.
        \end{align*}
        Hence 
        \begin{align*}
            \int_{X_y}\sum_{|I|=q}|G_{IJ}|^2_{h_y}dV_{\omega_y}
            &=\int_{X_y}\sum_{|I|=q}\left|\sum_{\alpha}g_{\alpha J}E_{\alpha I}\right|^2_{h_y}dV_{\omega_y}   \\
            &=\sum_{\alpha,\beta}g_{\alpha J}\overline{g_{\beta J}}\int_{X_y}\sum_{|I|=q}\langle E_{\alpha I},E_{\beta I} \rangle_{h_y}dV_{\omega_y}   \\
            &=\sum_{\alpha,\beta}g_{\alpha J}\overline{g_{\beta J}}H_{\alpha\bar{\beta}}(y)   \\
            &=|g_J(y)|^2_{H_y}.
        \end{align*}
        Note that we have
        $$|g|^2_{H,\omega_U}=\sum_{|J|=p}|g_J|^2_H\quad\text{and}\quad B^{-1}_{\omega_U,\psi}g=\sum_{|J|=p}\frac{g_J}{\sum_{j\in J}\gamma_j}d\bar{t}_J\wedge dt.$$
        Therefore, we obtain
        \begin{align*}
            \varepsilon^q\|\widetilde{g}\|^2_{he^{-f^*\psi},\omega_\varepsilon}
            &\leq\varepsilon^q\|\widetilde{g}\|^2_{he^{-f^*\psi},\omega_\varepsilon'}  \\
            &=\int_{X_U}e^{-f^*\psi}\sum_{|I|=q,|J|=p}|G_{IJ}|_h^2dV_{\omega'}            \\
            &=\int_U e^{-\psi}\sum_{|J|=p}\left(\int_{X_y}\sum_{|I|=q}|G_{IJ}|^2_{h_y}dV_{\omega_y}\right)dV_{\omega_U}   \\
            &=\int_U e^{-\psi}\sum_{|J|=p}|g_J|^2_{H_y}dV_{\omega_U}          \\
            &=\|g\|^2_{He^{-\psi},\omega_U}<+\infty,
        \end{align*}
        and by Lemma \ref{lemma:comparison between two Hermitian forms},
        \begin{align*}
            &\varepsilon^q\int_{X_U}\langle B_\varepsilon^{-1}\widetilde{g},\widetilde{g}\rangle_{he^{-f^*\psi},\omega_\varepsilon}dV_{\omega_\varepsilon}   \\
            &\leq \varepsilon^q\int_{X_U}\langle B'^{-1}\widetilde{g},\widetilde{g}\rangle_{he^{-f^*\psi},\omega_\varepsilon'}dV_{\omega_\varepsilon'}   \\
            &=\int_{X_U}e^{-f^*\psi}\sum_{|I|=q,|J|=p}\frac{|G_{IJ}|_h^2}{\sum_{j\in J}f^*\gamma_j}dV_{\omega'}    \\
            &=\int_U e^{-\psi}\sum_{|J|=p}\frac{1}{\sum_{j\in J}\gamma_j}\left(\int_{X_y}\sum_{|I|=q}|G_{IJ}|^2_{h_y,\omega_y}dV_{\omega_y}\right)dV_{\omega_U}  \\
            &=\int_U e^{-\psi}\sum_{|J|=p}\frac{|g_J|^2_{H_y}}{\sum_{j\in J}\gamma_j}dV_{\omega_U}  \\
            &=\int_U\langle B_{\omega_U,\psi}^{-1}g,g \rangle_{H,\omega_U}e^{-\psi}dV_{\omega_U}=C_g.
        \end{align*}
        This completes the proof of Lemma \ref{lemma sec 5:Estimate of tilde-g}.
    
    \end{proof}
    
    \medskip
    \textbf{Step 2: Solve $\bar\partial$-equation on $X_U$.}
    
    We now use Demailly's approximation theorem to solve $\bar\partial$-equation with optimal estimate.
    This procedure is standard.
    \begin{lemma} \label{lemma sec 5:Solve d-bar on X}
        For every $\varepsilon>0$, there exists a form
        $\widetilde{u}_\varepsilon\in L^{n,p+q-1}_{(2)}(X_U,L)_{he^{-f^*\psi},\omega_\varepsilon}$
        such that 
        $$\bar\partial\widetilde{u}_\varepsilon=\widetilde{g}\quad\text{and}\quad \varepsilon^q\|\widetilde{u}_\varepsilon\|^2_{he^{-f^*\psi},\omega_\varepsilon}\leq C_g.$$
    \end{lemma}
    \begin{proof}
        Let $U_j\Subset U_{j+1}\Subset U$ be an exhaustion of $U$.
        By applying the equisingular approximation Theorem \ref{thm:equisingular approximation} to $h|_{X_{U_j}}$ and $\omega_\varepsilon|_{X_{U_j}}$,
        we can take a family $h_{j,\varepsilon,\delta}$ of singular Hermitian metrics on $L|_{X_{U_j}}$ such that
        \begin{itemize}
            \item[$\bullet$] $h_{j,\varepsilon,\delta}$ is smooth outside a Zariski closed subset $Z_{j,\delta}\subset X_{U_j}$.
            \item[$\bullet$] $h_{j,\varepsilon,\delta}$ increases to $h|_{X_{U_j}}$ as $\delta\to 0$.
            \item[$\bullet$] $i\Theta_{L,h_{j,\varepsilon,\delta}}\geq-\delta\omega_\varepsilon$ on $X_{U_j}$.
        \end{itemize}
        Consider the curvature operator $B_{j,\delta}$ defined by 
        $$B_{j,\delta}=[i\Theta_{L,h_{j,\varepsilon,\delta}}+f^*\ddbar\psi,\Lambda_{\omega_\varepsilon}] \text{ on } X_{U_j}\setminus Z_{j,\delta}.$$
        Then, we can easily check that
        $$B_{j,\delta}+2\delta[\omega_\varepsilon,\Lambda_{\omega_\varepsilon}]\geq
        B_\varepsilon+\delta[\omega_\varepsilon,\Lambda_{\omega_\varepsilon}]>0.$$
        By Lemma \ref{lemma sec 5:Estimate of tilde-g}, we can deduce that
        \begin{align*}
            &\int_{X_{U_j}\setminus Z_{j,\delta}}\langle (B_{j,\delta}+2\delta(p+q))^{-1}\widetilde{g},\widetilde{g} \rangle_{h_{j,\varepsilon,\delta}e^{-f^*\psi},\omega_\varepsilon}dV_{\omega_\varepsilon}  \\
            &\leq\int_{X_{U_j}\setminus Z_{j,\delta}}\langle B_\varepsilon^{-1}\widetilde{g},\widetilde{g}\rangle_{h_{j,\varepsilon,\delta}e^{-f^*\psi},\omega_\varepsilon}dV_{\omega_\varepsilon}  \leq \varepsilon^{-q}C_g.
        \end{align*}
        Note that $X_{U_j}\setminus Z_{j,\delta}$ admits a complete K\"ahler metric by Lemma \ref{lemma:complete metric on relative compact set}. 
        By applying Lemma \ref{lemma:solve equation}, we can find an approximate solution $\widetilde{u}_{\varepsilon,j,\delta}$ and  a correcting term $\widetilde{v}_{\varepsilon,j,\delta}$ such that
        $$\widetilde{u}_{\varepsilon,j,\delta}\in L^{n,p+q-1}_{(2)}(X_{U_j},L)_{h_{j,\varepsilon,\delta}e^{-f^*\psi},\omega_\varepsilon}, \quad
        \widetilde{v}_{\varepsilon,j,\delta}\in L^{n,p+q}_{(2)}(X_{U_j},L)_{h_{j,\varepsilon,\delta}e^{-f^*\psi},\omega_\varepsilon}.$$
        These forms satisfy $$\bar\partial\widetilde{u}_{\varepsilon,j,\delta}+\sqrt{2\delta(p+q)}\widetilde{v}_{\varepsilon,j,\delta}=\widetilde{g} \quad\text{on }X_{U_j}\setminus Z_{j,\delta}$$
        and 
        $$\|\widetilde{u}_{\varepsilon,j,\delta}\|^2_{h_{j,\varepsilon,\delta}e^{-f^*\psi},\omega_\varepsilon}+
        \|\widetilde{v}_{\varepsilon,j,\delta}\|^2_{h_{j,\varepsilon,\delta}e^{-f^*\psi},\omega_\varepsilon}\leq
        \varepsilon^{-q}C_g.$$
        
        The $\bar\partial$-equation extends across $Z_{j,\delta}$ by Lemma \ref{lemma:extension across analytic subset}.
        We first fix $j,\varepsilon$, and consider a weak limit as $\delta\to0$.
        The $L^2$-norms of $\widetilde{u}_{\varepsilon,j,\delta}$ and $\widetilde{v}_{\varepsilon,j,\delta}$ are uniformly bounded in $\delta$.
        Thus by the same weak limit argument as in Section \ref{Section:Optimal extension}, 
        we can take a subsequence of $\{\widetilde{u}_{\varepsilon,j,\delta}\}$ (still denoted by the same notation) and
        $\widetilde{u}_{\varepsilon,j}\in L^{n,p+q-1}_{(2)}(X_{U_j},L)_{he^{-f^*\psi},\omega_\varepsilon}$ 
        such that $\widetilde{u}_{\varepsilon,j,\delta}$ weakly converges to $\widetilde{u}_{\varepsilon,j}$ in
        $L^{n,p+q-1}_{(2)}(X_{U_j},L)_{h_{j,\varepsilon,\delta_0}e^{-f^*\psi},\omega_\varepsilon}$ for a positive number $\delta_0$.
        
        Note that this subsequence and its weak limit are independent of $\delta_0$ by the diagonal argument.
        Furthermore, by the lower semi-continuity of the weak limit and Fatou's lemma,
        we obtain that
        $$\|\widetilde{u}_{\varepsilon,j}\|^2_{he^{-f^*\psi},\omega_\varepsilon}\leq\varepsilon^{-q}C_g.$$
        Similarly, in the same way applied to $\widetilde{v}_{\varepsilon,j,\delta}$, we may assume
        $\sqrt{2\delta(p+q)}\widetilde{v}_{\varepsilon,j,\delta}$ weakly converges to zero as $\delta\to 0$.
        This implies that 
        $$\bar\partial\widetilde{u}_{\varepsilon,j}=\widetilde{g}\quad\text{on }X_{U_j}.$$
        
        We now fix $\varepsilon$, and consider a weak limit as $j\to\infty$.
        A further diagonal argument yields that there is a form
        $$\widetilde{u}_\varepsilon\in L^{n,p+q-1}_{(2)}(X_U,L)_{he^{-f^*\psi},\omega_\varepsilon}$$
        satisfying
        $$\bar\partial\widetilde{u}_\varepsilon=\widetilde{g}\quad\text{and}\quad \varepsilon^q\|\widetilde{u}_\varepsilon\|^2_{he^{-f^*\psi},\omega_\varepsilon}\leq C_g.$$
        
    \end{proof}
    
    \medskip
    \textbf{Step 3: Descend the solution to $U$.}
    
    The key point in this step is to use the dual form $\beta_\lambda$ constructed in Lemma \ref{lemma sec 5:construct beta-lambda} to descend the solution $\widetilde{u}_\varepsilon$ on $X_U$ to an $\mathcal{E}^q$-valued solution on $U$.
    
    For $r,s\geq0$, we denote the smooth subbundle and the projection for simplicity by
    $$\Pi_{r,s}:\bigwedge^{n,r+s}T_X^*\otimes L\longrightarrow
    \mathcal{B}_{r,s}:=K_X\otimes L
    \otimes\bigwedge^r\overline{\mathcal{V}}^*\otimes\bigwedge^s\overline{\mathcal{H}}^*.$$
    Then one can decompose $\bar\partial$ acting on $\mathcal{B}_{r,s}$ as
    $$\bar\partial=\bar\partial_V+\bar\partial_H+R,$$
    where $\bar\partial_V=\Pi_{r+1,s}\bar\partial$, $\bar\partial_H=\Pi_{r,s+1}\bar\partial$ and $R=\Pi_{r-1,s+2}\bar\partial$.
    Define 
    $$\widetilde{u}_{\varepsilon,r}=\Pi_{r,p+q-1-r}\widetilde{u}_\varepsilon.$$
    Then we have decomposition
    $$\widetilde{u}_{\varepsilon}=\sum_{r}\widetilde{u}_{\varepsilon,r}.$$

    \begin{lemma} \label{lemma sec 5:construct w}
        There is a sequence $\varepsilon_j$ and a measurable section $w\in\mathcal{B}_{q,p-1}$ such that in
        $$L^{n,p+q-1}_{(2)}(X_U,L)_{he^{-f^*\psi},\omega'},$$
        $\widetilde{u}_{\varepsilon_j,q}$ locally weakly converges to $w$ 
        and $\widetilde{u}_{\varepsilon_j,r}$ locally strongly converges to $0$ for $r>q$, as $\varepsilon_j\rightarrow0$.
        Moreover, we have 
        $$\bar\partial_Vw=0\quad\text{and}\quad\|w\|^2_{he^{-f^*\psi},\omega'}\leq C_g.$$
    \end{lemma}
    \begin{proof}
        For any $U'\Subset U$, there is a constant $C_{U'}>0$ such that $\omega_H|_{\mathcal{H}}\leq C_{U'}f^*\omega_U|_{\mathcal{H}}$.
        Choose a local vertical coframe $\zeta^1,\cdots,\zeta^{n-m}$ such that
        $$\omega_V=\sqrt{-1}\sum_{k=1}^{n-m}\zeta^k\wedge \bar {\zeta}^k.$$
        Choose a local horizontal coframe $\theta^1,\cdots,\theta^m$ such that
        \begin{align*}
            f^*\omega_U=\sqrt{-1}\sum_{j=1}^m\theta^j\wedge \bar {\theta}^j\quad\text{and}\quad
            \omega_H=\sqrt{-1}\sum_{j=1}^mc_j\theta^j\wedge \bar {\theta}^j,
        \end{align*}
        for some $0<c_j\leq C_{U'}$. 
        Then we can write
        \begin{align*}
            \omega'&=\sqrt{-1}\sum_{k=1}^{n-m}\zeta^k\wedge \bar {\zeta}^k+\sqrt{-1}\sum_{j=1}^m\theta^j\wedge \bar {\theta}^j,   \\
            \omega_\varepsilon&=\sqrt{-1}\varepsilon\sum_{k=1}^{n-m}\zeta^k\wedge \bar {\zeta}^k+\sqrt{-1}\sum_{j=1}^m(1+\varepsilon c_j)\theta^j\wedge \bar {\theta}^j.
        \end{align*}
        For $v\in\mathcal{B}_{r,s}$ with 
        $$v=\sum_{|I|=r,|J|=s}v_{IJ}\zeta^1\wedge\cdots\wedge\zeta^{n-m}\wedge\theta^1\wedge\cdots\wedge\theta^m\wedge\bar{\zeta}_I\wedge\bar{\theta}_J,$$
        we have 
        $$|v|^2_{he^{-f^*\psi},\omega_\varepsilon}dV_{\omega_\varepsilon}=\varepsilon^{-r}\sum_{I,J}\frac{|v_{IJ}|^2_{he^{-f^*\psi}}}{\prod_{j\in J}(1+\varepsilon c_j)}dV_{\omega'}.$$
        Therefore, 
        $$\varepsilon^{-r}(1+C_{U'}\varepsilon)^{-s}|v|^2_{he^{-f^*\psi},\omega'}dV_{\omega'}
        \leq|v|^2_{he^{-f^*\psi},\omega_\varepsilon}dV_{\omega_\varepsilon} 
        \leq \varepsilon^{-r}|v|^2_{he^{-f^*\psi},\omega'}dV_{\omega'}.$$
        Then by Lemma \ref{lemma sec 5:Solve d-bar on X}, we obtain
        \begin{align*}
            \|\widetilde{u}_{\varepsilon,r}\|^2_{X_{U'},he^{-f^*\psi},\omega'}
            &\leq\varepsilon^r(1+C_{U'}\varepsilon)^{p+q-1-r}\|\widetilde{u}_{\varepsilon,r}\|^2_{X_{U'},he^{-f^*\psi},\omega_\varepsilon}  \\
            &\leq\varepsilon^{r-q}(1+C_{U'}\varepsilon)^{p+q-1-r}C_g.
        \end{align*}
        In particular, for $r=q$, this implies that 
        $$\|\widetilde{u}_{\varepsilon,q}\|^2_{X_{U'},he^{-f^*\psi},\omega'}
        \leq(1+C_{U'}\varepsilon)^{p-1}C_g,$$
        which means that $\widetilde{u}_{\varepsilon,q}$ is uniformly bounded in $L^{n,p+q-1}_{(2)}(X_{U'},L)_{he^{-f^*\psi},\omega'}$.
        For $r>q$, it follows that 
        $$\lim_{\varepsilon\rightarrow0}\|\widetilde{u}_{\varepsilon,r}\|^2_{X_{U'},he^{-f^*\psi},\omega'}=0.$$
       
        Therefore, by taking a relatively compact exhaustion of $U$ and a diagonal argument, 
        there is a sequence $\varepsilon_j$ and a measurable section $w\in\mathcal{B}_{q,p-1}$ such that in $L^{n,p+q-1}_{(2)}(X_U,L)_{he^{-f^*\psi},\omega'}$, 
        $\widetilde{u}_{\varepsilon_j,q}$ locally weakly converges to $w$ 
        and $\widetilde{u}_{\varepsilon_j,r}$ locally strongly converges to $0$ for $r>q$, as $\varepsilon_j\rightarrow0$.
        
        By the lower semi-continuity of the weak limit,
        $$\|w\|^2_{X_{U'},he^{-f^*\psi},\omega'}\leq\varliminf_{j\rightarrow\infty}\|\widetilde{u}_{\varepsilon_j,q}\|^2_{X_{U'},he^{-f^*\psi},\omega'}\leq C_g.$$
        Thus, 
        $$\|w\|^2_{X_U,he^{-f^*\psi},\omega'}\leq C_g.$$
        
        We now show that $\bar\partial_Vw=0$. 
        Since $\widetilde{g}\in\mathcal{B}_{q,p}$, we have 
        $$\Pi_{q+1,p-1}\bar\partial\widetilde{u}_{\varepsilon_j}=\Pi_{q+1,p-1}\widetilde{g}=0.$$
        By the definition, this implies that 
        $$\bar\partial_V\widetilde{u}_{\varepsilon_j,q}+\bar\partial_H\widetilde{u}_{\varepsilon_j,q+1}+R\widetilde{u}_{\varepsilon_j,q+2}=0.$$
        Letting $\varepsilon_j$ tend to zero, we obtain
        $$\bar\partial_Vw=0.$$

    \end{proof}
    
    \begin{lemma} \label{lemma sec 5:pushforward tilde-u-epsilon}
        Let $\beta_\lambda$ be as in Lemma \ref{lemma sec 5:construct beta-lambda}.
        On $U'\Subset U$, define 
        $$u_{\varepsilon,\lambda}=f_*(\widetilde{u}_\varepsilon\wedge\beta_\lambda).$$
        Then $$\bar\partial u_{\varepsilon,\lambda}=\lambda(g)$$
        in the sense of currents.
    \end{lemma}
    \begin{proof}
        By the Cauchy-Schwarz inequality, one can see that $\widetilde{u}_\varepsilon\wedge\beta_\lambda$ is locally integrable.
        Thus $u_{\varepsilon,\lambda}$ is a well-defined $(m,p-1)$-current.
        Let $\xi$ be a smooth compactly supported $(0,m-p)$-form on $U'$.
        Then Lemma \ref{lemma sec 5:construct beta-lambda} (1) implies that 
        \begin{align*}
            0=\int_{X_{U'}}\bar\partial (f^*\xi\wedge\widetilde{u}_\varepsilon)\wedge\beta_\lambda
            =\int_{X_{U'}}f^*\bar\partial\xi\wedge\widetilde{u}_\varepsilon\wedge\beta_\lambda
            +(-1)^{m-p}\int_{X_{U'}}f^*\xi\wedge\widetilde{g}\wedge\beta_\lambda.
        \end{align*}
        By Lemma \ref{lemma sec 5:construct beta-lambda} (2), we have 
        $$f_*(\widetilde{g}\wedge\beta_\lambda)=\lambda(g).$$
        This yields that 
        $$0=\int_{U'}\bar\partial\xi\wedge u_{\varepsilon,\lambda}+(-1)^{m-p}\int_{U'}\xi\wedge\lambda(g),$$
        which means that 
        $$\bar\partial u_{\varepsilon,\lambda}=\lambda(g)$$
        in the sense of currents.
    \end{proof}
    
    \begin{lemma} \label{lemma sec 5:solution on Y}
        The form $w$ in Lemma \ref{lemma sec 5:construct w} induces an $\mathcal{E}^q$-valued $(m,p-1)$-form $u$ such that
        $$\bar\partial u=g\quad\text{and}\quad \|u\|^2_{He^{-\psi},\omega_U}\leq\|w\|^2_{he^{-f^*\psi},\omega'}\leq C_g.$$
    \end{lemma}
    \begin{proof}
        In local coordinates with $\omega_U(y)=\sqrt{-1}\sum_jdt_j\wedge d\bar{t}_j$ at some fixed point $y$, write $w$ as 
        $$w=\sum_{|J|=p-1}f^*d\bar{t}_J\wedge w_J^\ver\wedge f^*dt,$$
        where $w_J^\ver$ is given by vertical coframe.
        Put $w_{J,y}:=w_J^\ver|_{X_y}$. 
        Note that $\bar\partial_Vw=0$ by Lemma \ref{lemma sec 5:construct w}. 
        By Fubini's theorem, for almost every $y\in U$, we have
        \begin{equation} \label{equation sec 5:fiberwise closed}
            w_{J,y}\in L^{n-m,q}_{(2)}(X_y,L_y)_{h_y,\omega_y}.
        \end{equation}
        Consider a countable dense family of test forms on a sufficiently small submersion chart (cf. Step 2 in the proof of Lemma \ref{lemma sec 5:fiberwise functional}).
        Again by Fubini's theorem, for almost every $y\in U$, we have $\bar\partial_yw_{J,y}=0$.
        
        For almost every $y$ satisfying condition~\eqref{condition:restriction condition} and \eqref{equation sec 5:fiberwise closed}, define
        $$u(y):=\sum_{|J|=p-1}[w_{J,y}]d\bar{t}_J\wedge dt,$$
        where 
        $$[w_{J,y}]\in H^q(X_y,K_{X_y}\otimes L_y\otimes\mathcal{I}(h_y))\cong\mathcal{E}^q_y.$$
        
        By a bidegree consideration, we have 
        $$f_*(\widetilde{u}_{\varepsilon,r}\wedge\beta_\lambda)=0 \quad\text{for }r<q.$$
        Thus 
        $$u_{\varepsilon,\lambda}=f_*(\widetilde{u}_\varepsilon\wedge\beta_\lambda)=f_*(\widetilde{u}_{\varepsilon,q}\wedge\beta_\lambda)+\sum_{r>q}f_*(\widetilde{u}_{\varepsilon,r}\wedge\beta_\lambda).$$
        Therefore, by Lemma \ref{lemma sec 5:construct w}, as $\varepsilon_j\rightarrow0$, 
        $u_{\varepsilon_j,\lambda}$ converges to $f_*(w\wedge\beta_\lambda)$ in the sense of currents.
        Then by Lemma \ref{lemma sec 5:pushforward tilde-u-epsilon}, we have 
        $$\bar\partial f_*(w\wedge\beta_\lambda)=\lambda(g).$$
        
        On the other hand, by Lemma \ref{lemma sec 5:fiberwise functional}, 
        \begin{align*}
            f_*(w\wedge\beta_\lambda)&=\sum_{|J|=p-1}(-1)^{m(n-m-q)}\left(\int_{X_y}w_{J,y}\wedge\beta_{\lambda,\ver}|_{X_y}\right)d\bar{t}_J\wedge dt   \\
            &=\sum_{|J|=p-1}\Psi_{\lambda,y}(w_{J,y})d\bar{t}_J\wedge dt   \\
            &=\sum_{|J|=p-1}\lambda(y)([w_{J,y}])d\bar{t}_J\wedge dt   \\
            &=\lambda(u).
        \end{align*}
        This implies that $$\bar\partial\lambda(u)=\lambda(g).$$
        Since $\lambda\in H^0(U,(\mathcal{E}^q)^*)$ is arbitrary, we can choose a local holomorphic frame of $(\mathcal{E}^q)^*$.
        Hence, we actually obtain
        $\bar\partial u=g.$
        
        Finally, we give the optimal estimate.
        By Proposition \ref{prop:fiberwise harmonicity of Hodge metric}, for almost every $y$, we have
        $$|[w_{J,y}]|^2_{H_y}=\|\iota_{X_y}^{-1}([w_{J,y}])\|^2_{h_y,\omega_y}\leq\|w_{J,y}\|^2_{h_y,\omega_y}.$$ 
        Therefore, 
        $$|u(y)|^2_{H_y,\omega_U}=\sum_{|J|=p-1}|[w_{J,y}]|^2_{H_y}\leq\sum_{|J|=p-1}\|w_{J,y}\|^2_{h_y,\omega_y}.$$
        It follows from Lemma \ref{lemma sec 5:construct w} that 
        \begin{align*}
            \|u\|^2_{He^{-\psi},\omega_U}&\leq \int_Ue^{-\psi}\sum_{|J|=p-1}\left(\int_{X_y}|w_{J,y}|^2_{h_y,\omega_y}dV_{\omega_y} \right)dV_{\omega_U}   \\
            &=\int_{X_U}|w|^2_{he^{-f^*\psi},\omega'}dV_{\omega'}   \\
            &\leq C_g.
        \end{align*}
        We then find an $\mathcal{E}^q$-valued $(m,p-1)$-form $u$ with
        $$\bar\partial u=g\quad\text{and}\quad \|u\|^2_{He^{-\psi},\omega_U}\leq\|w\|^2_{he^{-f^*\psi},\omega'}\leq C_g.$$

    \end{proof}

    The preceding arguments complete the proof of Theorem \ref{thm:Nakano positivity}.
    
\end{proof}

\begin{proposition} \label{prop sec 5:extension across YE-Y0}
    Let $\mathcal{E}$ be a torsion free sheaf on a complex manifold $Y$.
    Let $Z\subset Y$ be a proper analytic subset and $Y^0=Y\setminus Z$.
    Suppose that there is a singular metric $h_0$ on $\mathcal{E}$ which is singular Nakano semi-positive on $Y^0$.
    Let $h_1$ be a singular metric on $\mathcal{E}$ such that $h_1=h_0$ a.e. on $Y^0$.
    Assume that $h_1^*$ is upper semi-continuous and that for any $K\Subset Y_\mathcal{E}$, there is a constant $C_K>0$ such that $h_1\geq C_K\Id$.
    Then $(\mathcal{E},h_1)$ is singular Nakano semi-positive on $Y_\mathcal{E}$.
\end{proposition}
\begin{proof}
    Take a Stein coordinate domain $U\subset Y_\mathcal{E}$ and the data $\omega_U,\psi,p,g$ as in Definition \ref{def:Nakano positivity}.
    Since $U$ is Stein and $Z$ is an analytic subset, there is a nonzero section $F\in H^0(U,\mathcal{I}_{U\cap Z})$ by Cartan's Theorem A. 
    Consider the Stein domain 
    $$U':=U\setminus\{F=0\}\cong\{(z,w)\in U\times\mathbb{C}~|~F(z)w=1\}.$$
    By the assumption, there exists a form $u$ on $U'\subset Y^0$ such that $\bar\partial u=g$ and
    $$\int_{U'}|u|^2_{h_1,\omega_U}e^{-\psi}dV_{\omega_U}\leq \int_{U'}\langle B_{\omega_U,\psi}^{-1}g,g \rangle_{h_1,\omega_U}e^{-\psi}dV_{\omega_U}.$$
    By the assumption, Lemma \ref{lemma:extension across analytic subset} implies that $\bar\partial u=g$ on $U$. 
    The optimal estimate also holds.
    Therefore, $(\mathcal{E},h_1)$ is singular Nakano semi-positive on $Y_\mathcal{E}$.
    
\end{proof}
Combining Theorem \ref{thm:Nakano positivity} with Proposition \ref{prop sec 5:extension across YE-Y0}, we complete the proof of Theorem \ref{MainThm2: Positivity of higher direct images} (3).


\begin{thebibliography}{99}
    
    \bibitem{BS76} Constantin B\u{a}nic\u{a} and Octavian St\u{a}n\u{a}\c{s}il\u{a}, \textit{Algebraic methods in the global theory of complex spaces}, Academiei, Bucharest, 1976 John Wiley \& Sons, London-New York-Sydney, 1976.
    
    \bibitem{Ber09} Bo Berndtsson, \textit{Curvature of vector bundles associated to holomorphic fibrations}, Ann. of Math. (2) {\bf 169} (2009), no.~2, 531--560.
    
    \bibitem{Ber12} Bo Berndtsson, \textit{$L^2$-extension of $\overline{\partial}$-closed form}, Illinois J. Math. {\bf 56} (2012), no.~1, 21--31.
    
    \bibitem{BP08} Bo Berndtsson and Mihai P\u{a}un, \textit{Bergman kernels and the pseudoeffectivity of relative canonical bundles}, Duke Math. J. {\bf 145} (2008), no.~2, 341--378.
    
    \bibitem{BPW22} Bo Berndtsson, Mihai P\u{a}un, and Xu Wang, \textit{Algebraic fiber spaces and curvature of higher direct images}, J. Inst. Math. Jussieu {\bf 21} (2022), no.~3, 973--1028.
    
    \bibitem{Blo13} Zbigniew B\l ocki, \textit{Suita conjecture and the Ohsawa--Takegoshi extension theorem}, Invent. Math. {\bf 193} (2013), no.~1, 149--158.
    
    \bibitem{CDM17} Junyan Cao, Jean-Pierre Demailly, and Shin-ichi Matsumura, \textit{A general extension theorem for cohomology classes on non reduced analytic subspaces}, Sci. China Math. {\bf 60} (2017), no. 6, 949--962.
    
    \bibitem{CS24} Young-Jun Choi and Georg Schumacher, \textit{Curvature of higher direct images of sheaves of twisted holomorphic forms}, Preprint, arXiv:2407.04298 (2024).
    
    \bibitem{Dem82} Jean-Pierre Demailly, \textit{Estimations  $L^2$  pour l'op\'erateur  $\bar\partial$  d'un fibr\'e vectoriel holomorphe semi-positif au-dessus d'une vari\'et\'e k\"ahl\'erienne compl\`ete}, Ann. Sci. \'Ecole Norm. Sup. (4) {\bf 15} (1982), no. 3, 457--511.
    
    \bibitem{Dem00} Jean-Pierre Demailly, \textit{On the Ohsawa--Takegoshi--Manivel $L^2$ extension theorem}, in {\it Complex analysis and geometry} (Paris, 1997), 47--82, Progr. Math., 188, Birkh\"auser, Basel, 2000.
    
    \bibitem{DemSmall} Jean-Pierre Demailly, \textit{Analytic methods in algebraic geometry}, Surveys of Modern Mathematics {\bf 1}, International Press, Somerville, MA; Higher Education Press, Beijing, 2012.
    
    \bibitem{DemBig} Jean-Pierre Demailly, \textit{Complex analytic and differential geometry}, available at \url{https://www-fourier.univ-grenoble-alpes.fr/~demailly/manuscripts/agbook.pdf}.
    
    \bibitem{Dem16} Jean-Pierre Demailly, \textit{Extension of holomorphic functions defined on non reduced analytic subvarieties}, in {\it The legacy of Bernhard Riemann after one hundred and fifty years. Vol. I}, 191--222, Adv. Lect. Math. (ALM), 35.1, Int. Press, Somerville, MA, 2016.
    
    \bibitem{Dem18} Jean-Pierre Demailly, \textit{Extension of holomorphic functions and cohomology classes from non reduced analytic subvarieties}, in {\it Geometric complex analysis}, 97--113, Springer Proc. Math. Stat., 246, Springer, Singapore, 2018.
    
    \bibitem{DPS01} Jean-Pierre Demailly, Thomas Peternell, and Michael Schneider, \textit{Pseudo-effective line bundles on compact K\"{a}hler manifolds}, Internat. J. Math. {\bf 12} (2001), no. 6, 689--741.
    
    \bibitem{DNWZ23} Fusheng Deng, Jiafu Ning, Zhiwei Wang, and Xiangyu Zhou, \textit{Positivity of holomorphic vector bundles in terms of $L^p$-estimates of $\overline{\partial}$}, Math. Ann. {\bf 385} (2023), no.~1-2, 575--607.
    
    \bibitem{DWZZ24} Fusheng Deng, Zhiwei Wang, Liyou Zhang, and Xiangyu Zhou, \textit{New characterization of plurisubharmonic functions and positivity of direct image sheaves}, Amer. J. Math. {\bf 146} (2024), no.~3, 751--768.
    
    \bibitem{FM21} Osamu Fujino and Shin-ichi Matsumura, \textit{Injectivity theorem for pseudo-effective line bundles and its applications}, Trans. Amer. Math. Soc. Ser. B {\bf 8} (2021), 849--884.
    
    \bibitem{Fuj78} Takao Fujita, \textit{On K\"ahler fiber spaces over curves}, J. Math. Soc. Japan {\bf 30} (1978), no.~4, 779--794.
    
    \bibitem{GS17} Thomas Geiger and Georg Schumacher, \textit{Curvature of higher direct image sheaves}, Higher dimensional algebraic geometry--in honour of Professor Yujiro Kawamata's sixtieth birthday, Adv. Stud. Pure Math., vol. 74, Math. Soc. Japan, Tokyo, 2017, pp. 171--184.
    
    \bibitem{GR:Coh} Hans Grauert and Reinhold Remmert, \textit{Coherent analytic sheaves}, Grundlehren Math. Wiss., 265[Fundamental Principles of Mathematical Sciences], Springer-Verlag, Berlin, 1984.
    
    \bibitem{GR:Stein} Hans Grauert and Reinhold Remmert, \textit{Theory of Stein spaces}, Classics Math. Springer-Verlag, Berlin, 2004.
    
    \bibitem{Gri70} Phillip Griffiths, \textit{Periods of integrals on algebraic manifolds. III. Some global differential-geometric properties of the period mapping}, Inst. Hautes \'Etudes Sci. Publ. Math. No. 38 (1970), 125--180.
    
    \bibitem{GZ12} Qi'an Guan and Xiangyu Zhou, \textit{Optimal constant problem in the $L^2$ extension theorem}, C. R. Math. Acad. Sci. Paris {\bf 350} (2012), no.~15-16, 753--756.
    
    \bibitem{GZ15-a} Qi'an Guan and Xiangyu Zhou, \textit{A proof of Demailly's strong openness conjecture}, Ann. of Math. (2) {\bf 182} (2015), no. 2, 605--616.
    
    \bibitem{GZ15-b} Qi'an Guan and Xiangyu Zhou, \textit{A solution of an $L^2$ extension problem with an optimal estimate and applications}, Ann. of Math. (2) {\bf 181} (2015), no.~3, 1139--1208.
    
    \bibitem{GZ17} Qi'an Guan and Xiangyu Zhou, \textit{Strong openness of multiplier ideal sheaves and optimal $L^2$ extension}, Sci. China Math. {\bf 60} (2017), no.~6, 967--976.
    
    \bibitem{GZ20} Qi'an Guan and Xiangyu Zhou, \textit{Restriction formula and subadditivity property related to multiplier ideal sheaves}, J. Reine Angew. Math. {\bf 769} (2020), 1--33.
    
    \bibitem{GZZ11} Qi'an Guan, Xiangyu Zhou, and Langfeng Zhu, \textit{On the Ohsawa-Takegoshi $L^2$ extension theorem and the twisted Bochner-Kodaira identity}, C. R. Math. Acad. Sci. Paris {\bf 349} (2011), no.~13-14, 797--800.
    
    \bibitem{HPS18} Christopher Hacon, Mihnea Popa and Christian Schnell, \textit{Algebraic fiber spaces over abelian varieties: around a recent theorem by Cao and P\u aun}, in {\it Local and global methods in algebraic geometry}, 143--195, Contemp. Math., 712, Amer. Math. Soc., RI, 2018.
    
    \bibitem{Ina22} Takahiro Inayama, \textit{Nakano positivity of singular Hermitian metrics and vanishing theorems of Demailly-Nadel-Nakano type}, Algebr. Geom. {\bf 9} (2022), no.~1, 69--92.
    
    \bibitem{IMW24} Takahiro Inayama, Shin-ichi Matsumura, and Yuta Watanabe, \textit{Singular Nakano positivity of direct image sheaves of adjoint bundles}, Preprint, arXiv:2407.11412 (2024). To appear in Anal. PDE.
    
    \bibitem{Kol86} J\'anos Koll\'ar, \textit{Higher direct images of dualizing sheaves. I}, Ann. of Math. (2) {\bf 123} (1986), no.~1, 11--42.
    
    \bibitem{Koz11} Vincent Koziarz, \textit{Extensions with estimates of cohomology classes}, Manuscripta Math. {\bf 134} (2011), no.~1--2, 43--58.
    
    \bibitem{LXZ26} Zhi Li, Wang Xu, and Xiangyu Zhou, \textit{On the positivity of direct image bundles. II}, Izv. Ross. Akad. Nauk Ser. Mat. {\bf 90} (2026), no.~4, 51--70.
    
    \bibitem{Mat18} Shin-ichi Matsumura, \textit{An injectivity theorem with multiplier ideal sheaves of singular metrics with transcendental singularities}, J. Algebraic Geom. {\bf 27} (2018), no. 2, 305--337.
    
    \bibitem{Mat22} Shin-ichi Matsumura, \textit{Injectivity theorems with multiplier ideal sheaves for higher direct images under K\"ahler morphisms}, Algebr. Geom. {\bf 9} (2022), no. 2, 122--158.
    
    \bibitem{MZ19} Xiankui Meng and Xiangyu Zhou, \textit{Pseudo-effective line bundles over holomorphically convex manifolds}, J. Algebraic Geom. {\bf 28} (2019), no. 1, 169--200.
    
    \bibitem{MZ23} Xiankui Meng and Xiangyu Zhou, \textit{On the restriction formula}, J. Geom. Anal. {\bf 33} (2023), no.~12, Paper No. 369, 30 pp.
    
    \bibitem{MT08} Christophe Mourougane and Shigeharu Takayama, \textit{Hodge metrics and the curvature of higher direct images}, Ann. Sci. \'Ec. Norm. Sup\'er. (4) {\bf 41} (2008), no.~6, 905--924.
    
    \bibitem{MT09} Christophe Mourougane and Shigeharu Takayama, \textit{Extension of twisted Hodge metrics for K\"ahler morphisms}, J. Differential Geom. {\bf 83} (2009), no.~1, 131--161.
    
    \bibitem{Nad90} Alan Michael Nadel, \textit{Multiplier ideal sheaves and K\"ahler-Einstein metrics of positive scalar curvature}, Ann. of Math. (2) {\bf 132} (1990), no. 3, 549--596.
    
    \bibitem{Nau21} Philipp Naumann, \textit{Curvature of higher direct images}, Ann. Fac. Sci. Toulouse Math. (6) {\bf 30} (2021), no. 1, 171--201.
    
    \bibitem{Ohs01} Takeo Ohsawa, \textit{On the extension of $L^2$ holomorphic functions. V. Effects of generalization}, Nagoya Math. J. {\bf 161} (2001), 1--21.
    
    \bibitem{Ohs18} Takeo Ohsawa, \textit{$L^2$ Approaches in Several Complex Variables, Towards the Oka--Cartan Theory with Precise Bounds}, Springer Monogr. Math., Springer, Tokyo, 2018.
    
    \bibitem{OT87} Takeo Ohsawa and Kensh\={o} Takegoshi, \textit{On the extension of $L^2$ holomorphic functions}, Math. Z. {\bf 195} (1987), no.~2, 197--204.
    
    \bibitem{PT18} Mihai P\u{a}un and Shigeharu Takayama, \textit{Positivity of twisted relative pluricanonical bundles and their direct images}, J. Algebraic Geom. {\bf 27} (2018), no.~2, 211--272.
    
    \bibitem{Pri71} David Prill, \textit{The divisor class groups of some rings of holomorphic functions}, Math. Z. {\bf 121} (1971), 58--80.
    
    \bibitem{QZ26} Chenghao Qing and Xiangyu Zhou, \textit{Structure theorem, injectivity theorem and vanishing theorem for the cohomology groups of pseudo-effective line bundles}, J. Algebraic Geom. {\bf 35} (2026), no.~2, 369--408.
    
    \bibitem{QZZ-form} Chenghao Qing, Xiangyu Zhou, and Langfeng Zhu, \textit{Optimal $L^2$ extension of smooth $\bar\partial$-closed forms on weakly pseudoconvex K\"ahler manifolds}, Preprint.
    
    \bibitem{Rau15} Hossein Raufi, \textit{Singular Hermitian metrics on holomorphic vector bundles}, Ark. Mat. {\bf 53} (2015), no. 2, 359--382.
    
    \bibitem{Sch12} Georg Schumacher, \textit{Positivity of relative canonical bundles and applications}, Invent. Math. {\bf 190} (2012), no.~1, 1--56.
    
    \bibitem{Tak24} Shigeharu Takayama, \textit{Singular Griffiths semi-positivity of higher direct images}, Math. Ann. {\bf 388} (2024), no.~4, 4343--4353.
    
    \bibitem{Tak95} Kensh\={o} Takegoshi, \textit{Higher direct images of canonical sheaves tensorized with semi-positive vector bundles by proper K\"{a}hler morphisms}, Math. Ann. {\bf 303} (1995), no. 3, 389--416.
    
    \bibitem{Vie83} Eckart Viehweg, \textit{Weak positivity and the additivity of the Kodaira dimension for certain fibre spaces}, in Algebraic varieties and analytic varieties (Tokyo, 1981), 329--353, Adv. Stud. Pure Math., 1, North-Holland, Amsterdam, 1983.
    
    \bibitem{Zho15} Xiangyu Zhou, \textit{A survey on $L^2$ extension problem}, In: Complex geometry and dynamics, volume 10, Abel Symp., pp. 291--309. Springer, Cham (2015).
    
    \bibitem{ZZ18} Xiangyu Zhou and Langfeng Zhu, \textit{An optimal $L^2$ extension theorem on weakly pseudoconvex K\"ahler manifolds}, J. Differential Geom. {\bf 110} (2018), no.~1, 135--186.
    
    \bibitem{ZZ20-a} Xiangyu Zhou and Langfeng Zhu, \textit{Optimal $L^2$ extension of sections from subvarieties in weakly pseudoconvex manifolds}, Pacific J. Math.  {\bf 309} (2020), no. 2, 475--510.
    
    \bibitem{ZZ20-b} Xiangyu Zhou and Langfeng Zhu, \textit{Siu's lemma, optimal $L^2$ extension and applications to twisted pluricanonical sheaves}, Math. Ann. {\bf 377} (2020), no.~1-2, 675--722.
    
    \bibitem{ZZ22} Xiangyu Zhou and Langfeng Zhu, \textit{Extension of cohomology classes and holomorphic sections defined on subvarieties}, J. Algebraic Geom. {\bf 31} (2022), no. 1, 137--179.
    
    \bibitem{ZGZ12} Langfeng Zhu, Qi'an Guan and Xiangyu Zhou, \textit{On the Ohsawa-Takegoshi $L^2$ extension theorem and the Bochner-Kodaira identity with non-smooth twist factor}, J. Math. Pures Appl. (9) {\bf 97} (2012), no.~6, 579--601.
    
\end{thebibliography}
\end{document}